%% file: MainThesis.tex
\documentclass[final]{uqthesis} 
\usepackage{tikz}
\usetikzlibrary{hobby,math}
\usepackage{calligra}
\usepackage{tikz-cd}
\usepackage{circuitikz}
\usetikzlibrary{nfold}
\usepackage{upgreek}
\usepackage{accents}
\makeatletter
\NewCommandCopy\@@pmod\pmod
\DeclareRobustCommand{\pmod}{\@ifstar\@pmods\@@pmod}
\def\@pmods#1{\mkern4mu({\operator@font mod}\mkern 6mu#1)}
\makeatother
\usepackage[Bourbaki-arrow]{dynkin-diagrams}
\usepackage{ytableau}
\usepackage{dynkin-diagrams}
\usepackage{bbm}
\usepackage{mathtools}
\DeclareMathOperator{\aaa}{A}
\DeclareMathOperator{\cc}{C}
\DeclareMathOperator{\dd}{D}
\DeclareMathOperator{\mult}{mult}

\usetikzlibrary{arrows, automata, positioning}
\newtheorem{theorem}{Theorem}[chapter]
\newtheorem{lemma}[theorem]{Lemma}
\newtheorem{proposition}[theorem]{Proposition}

\newtheorem{conjecture}[theorem]{Conjecture}

\theoremstyle{definition}

\newcommand\node[2]{\overset{#1}{\underset{#2}{\circ}}}

\allowdisplaybreaks[3]
\newmuskip\pFqmuskip

\newcommand*\pphiq[6][8]{%
  \begingroup
  \pFqmuskip=#1mu\relax
  \begingroup\lccode`\~=`\,
  \lowercase{\endgroup\let~}\pFqcomma
  {}_{#2}\phi_{#3}{\left[\genfrac..{0pt}{}{#4}{#5};#6\right]}%
  \endgroup
}
\newcommand{\pFqcomma}{\mskip\pFqmuskip}
\newcommand{\?}{\stackrel{?}{=}}
\DeclareMathOperator{\sgn}{sgn}
\DeclareMathOperator{\ad}{ad}
\DeclareMathOperator{\orb}{orb}
\DeclareMathOperator{\End}{End}
\DeclareMathOperator{\RE}{Re}
\DeclareMathOperator{\IM}{Im}
\DeclareMathOperator{\ch}{ch}
\DeclareMathOperator{\shape}{shape}

\DeclareMathOperator{\GL}{GL}
\DeclareMathOperator{\rank}{rank}
\DeclareMathOperator{\pr}{Pr}
\DeclareMathOperator{\lev}{lev}

\renewcommand{\leq}{\leqslant}

\renewcommand{\geq}{\geqslant}
\newcommand{\z}{\mathbb{Z}}

\definecolor{gold}{RGB}{100,100,0}
\newcommand{\red}[1]{{\color{red} #1}}
\newcommand{\green}[1]{{\color{green} #1}}
\newcommand{\blue}[1]{{\color{blue} #1}}
\newcommand{\violet}[1]{{\color{violet} #1}}
\newcommand{\orange}[1]{{\color{orange} #1}}
\newcommand{\gold}[1]{{\color{gold} #1}}
\newcommand{\cyan}[1]{{\color{cyan} #1}}

\colorlet{shadedblack}{black!20!white}
\checkandfixthelayout 
\usepackage{hyperref}

\title{Partition identities and characters of affine Lie algebras}
\author{Nicholas Rohland}
\currentdegrees{BAdvSc(Hons)\;(Class I)}
\orcid{\href{https://orcid.org/0009-0000-6402-6777}{0009-0000-6402-6777}}
\date{2026}
\submittedfor{Master of Philosophy}
\school{School of Mathematics and Physics}
\begin{document}
\frontmatter
\maketitle
\clearpage
\setcounter{page}{1}

\input{./Abstract/Abstract.tex}

\clearpage

\input{./PreliminaryPages/Preliminary.tex}

\mainmatter

\input{./Chapter1/Introduction.tex}

\input{./Chapter2/Chapter2.tex}

\input{./Chapter3/Chapter3.tex}

\input{./Chapter4/Chapter4.tex}

\input{./Chapter5/Chapter5.tex}

\input{./Chapter6/Chapter6.tex}

\end{document}

%% file: Abstract/Abstract.tex
\section*{Abstract}
\normalfont

In this thesis, we study partition identities that arise in the representation theory of affine Lie algebras.
Partition identities of Rogers--Ramanujan-type are deeply connected with characters of standard modules for affine Lie algebras.
Such combinatorial identities often have analytic counterparts in the form of $q$-series identities. 
The product side is the generating function of a certain set of partitions and is an infinite product. 
Notably, the same products also manifest as specialised characters for standard modules of affine Lie algebras.

The CMPP conjecture is a striking example of this correspondence and is the main focus of this thesis. 
This conjecture originates from a paper by S. Capparelli, A. Meurman, A. Primc and M. Primc (CMPP) and a follow-up paper by M. Primc. 
These papers study three families of coloured partitions with certain restrictions.
For each family, the generating function is conjectured to be an infinite periodic product. 
These products correspond to specialised characters of standard modules for the affine Lie algebras $\mathrm{A}_{2n}^{(2)}$, $\mathrm{C}_n^{(1)}$ and $\mathrm{D}_{n+1}^{(2)}$. 
For certain families of standard modules, these generating functions may also be expressed as `Littlewood-type' sums over Hall--Littlewood polynomials, giving an analytic counterpart to the CMPP conjecture in these cases.

Primc and Trup\v{c}evi\'c have recently proved the type $\mathrm{C}_n^{(1)}$ CMPP conjecture for all standard modules of the form $L(k\Lambda_0)$. 
They also introduce a `lifted' version of the CMPP conjecture for $\mathrm{C}_n^{(1)}$ in which the coloured partitions are assigned weights. 
The resulting weighted generating function is conjectured to be equal to the full character rather than a specialised character.

Extending the work of Primc and Trup\v{c}evi\'c, this thesis presents weighting procedures for the remaining types $\mathrm{A}_{2n}^{(2)}$ and $\mathrm{D}_{n+1}^{(2)}$.
This leads to new `lifted' conjectures for types $\mathrm{A}_{2n}^{(2)}$ and $\mathrm{D}_{n+1}^{(2)}$ analogous to the type $\mathrm{C}_n^{(1)}$ case. 
The representation-theoretic objects appearing in our lifted conjectures are specialised characters that provide substantial lifts of the original CMPP conjecture for $\mathrm{A}_{2n}^{(2)}$ and $\mathrm{D}_{n+1}^{(2)}$.
Finally, for each of these lifted conjectures (including type $\mathrm{C}_n^{(1)}$), we conjecture closed-form expressions for the corresponding weighted generating functions in terms of modified Hall--Littlewood polynomials for certain families of standard modules.

%% file: PreliminaryPages/Preliminary.tex
\clearpage
\section*{Acknowledgments}
I would like to first acknowledge my adviser, Ole Warnaar.  
I am deeply indebted to you for everything you have done for me during this project, and it is hard to find words that reflect the magnitude of my appreciation.
Thank you for always being incredibly accommodating, patient, and supportive of me, especially during the difficult times I faced in the project. 
After my near-death bicycle accident at the start of the project, your mentorship helped instill the resilience and determination I needed to continue working. 
Your expertise has inspired and helped me grow not just professionally and academically, but also personally throughout the duration of this project.
It has been an absolute privilege to work with someone of your excellence, and I sincerely hope that our paths cross again in the future.

I share the same sentiments with my co-advisor, Masoud Kamgarpour. 
Additionally, your valuable career advice helped me decide to undertake this project in the first place. It has also opened many more opportunities for me to do mathematics in the future, which I am thankful for. 

I extend my gratitude to Darryn Bryant, Yang Zhang, and Jieru Zhu for serving on my progress review panel. 
I appreciate the sacrifices of your time made for my project.  
I am also grateful for your many intriguing questions and helpful suggestions. 
It was a huge honour to share the journey of my project with you.

I would also like to acknowledge my thesis examiners, Jehanne Dousse and Michael Wheeler. 
Thank you very much for taking the time to review the thesis. 
Your feedback was meticulous and extremely valuable. 
Furthermore, I hugely appreciate your suggestions and advice for pursuing proofs of the new conjectures made in the thesis.

Finally, I thank Shashank Kanade for the stimulating discussions on the CMPP conjecture at the 2025 \textit{Algebraic Combinatorics,  Special Functions, and Representation Theory} conference. 
\\
\clearpage

\begin{vplace}
		\begin{center}
        In loving memory of Aletta Jeanetta Jacoba Foxcroft \\
        (1943--2026)
		\end{center}
\end{vplace}

\clearpage
\let\cleardoublepage=\clearpage
\tableofcontents
\clearpage
\pagestyle{headings}

%% file: Chapter1/Introduction.tex
\chapter[Introduction]{Introduction}\label{Chap:Intro}
\setlength{\footskip}{25pt}

This thesis explores integer partitions and partition identities in the context of the representation theory of affine Lie algebras. 
A partition $\lambda=(\lambda_1,\dots,\lambda_r)$ of a positive integer $N$ is a weakly decreasing sequence of positive integers, called parts, whose sum equals $N$.
For example, $\lambda=(4,2,1,1)$ is a partition of $8$. 
Typically, a partition identity shows that two distinct sets of partitions of $N$ are equinumerous. 
For instance, Euler's partition identity states that the number of partitions of $N$ with odd parts equals the number of partitions of $N$ with distinct parts.  
The Rogers--Ramanujan identities are celebrated examples of partition identities.
First discovered in analytic form by Rogers in 1894~\cite{Rogers1894}, these identities would later be reformulated combinatorially as partition identities by Schur~\cite{sch17} and MacMahon~\cite{mac} in the late 1910s. 
The Rogers--Ramanujan identities were generalised to an infinite family of Rogers--Ramanujan-type identities 50 years later by Andrews~\cite{and67}, Gordon~\cite{gordon} and Bressoud~\cite{bres79,bres80a}.

Around the same time, Kac and Moody~\cite{moody67,moody68,Kac68,Kac} introduced generalisations of Lie algebras aptly named Kac--Moody algebras. 
The Kac--Moody algebras relevant to this thesis are the affine Lie algebras. 
We are concerned primarily with the representation theory of affine Lie algebras rather than with the affine Lie algebras themselves. 
The integrable highest weight modules, also called standard modules, are an important class of representations of affine Lie algebras. 
These representations are infinite-dimensional vector spaces on which the affine Lie algebra acts. 
One feature of standard modules is that they decompose into smaller finite-dimensional spaces, known as weight spaces. 
There are two important parameters that determine the complexity of standard modules.
One is the rank of the underlying affine Lie algebra, and the other is a non-negative integer parameter called the level. 
Heuristically, the higher the level or rank, the more complicated the representation tends to be.
The character of a standard module, which is a multivariate formal power series, is the multivariate generating function that encodes the dimensions of the weight spaces. 
The Weyl--Kac character formula provides a closed-form combinatorial description of the character of a standard module~\cite{Kac}.

Specialisations of characters provide a `coarser' view of standard modules. 
An important specialisation is the principal specialisation, where all the variables in the character map to a single variable (namely $q$).
Roughly speaking, the principal specialisation puts a one-dimensional grading on standard modules such that we can no longer distinguish individual weight spaces and their dimensions. 
The principally specialised character is a formal power series in $q$ where the coefficient of $q^n$ gives the sum of the dimensions of all the weight spaces at a certain `distance $n$' from the highest weight indexing the module.\footnote{For a more precise description, see \S\ref{repLie}.}
Upon principal specialisation, characters become infinite periodic products in $q$ via Lepowsky's numerator formula~\cite{lep82}. 
Many authors later showed that Rogers--Ramanujan-type partition identities manifest in this manner~\cite{LM78,LW81,LW82,LW84,LW85,cap93,nandiphd,kr14}.
The crucial point here is that the generating functions in question also admit infinite periodic product forms.  
It turns out that these products coincide with those arising from Lepowsky's numerator formula.
This was first noticed by Lepowsky and Milne \cite{LM78} in 1978. 
They found that the product sides of the Rogers--Ramanujan identities were (up to a factor) the principally specialised characters of the level-$3$ standard modules for the affine Lie algebra $\mathrm{A}_1^{(1)}$.
The subsequent literature would further highlight a deep interplay between Rogers--Ramanujan-type partition identities and standard modules of affine Lie algebras. 
New Rogers--Ramanujan-type partition identities were discovered using the representation theory of infinite-dimensional Lie algebras and related algebraic structures. 
Conversely, results in representation theory pertaining to the linear independence of bases of standard modules, or important subspaces of these, were proved using known Rogers--Ramanujan-type identities.

The main problem considered in this thesis is the CMPP conjecture. This conjecture originates from a paper by S. Capparelli, A. Meurman, A. Primc and M. Primc (CMPP)~\cite{CMPP} and a follow-up paper by M. Primc~\cite{primc24}.
In these papers, CMPP studied three families of coloured partitions (partitions where parts are assigned colours from an index set) with certain restrictions.
For each family, they conjectured that their generating functions are infinite periodic products.
Remarkably, each product is connected to the representation theory of affine Lie algebras.
CMPP would recognise the product for the first family in~\cite{CMPP} as the principally specialised character for standard modules of the affine Lie algebra $\mathrm{C}_n^{(1)}$.
The remaining products were later recognised by Kanade \emph{et al.} as non-principally specialised characters for standard modules of the affine Lie algebras $\mathrm{A}_{2n}^{(2)}$ and $\mathrm{D}_{n+1}^{(2)}$~\cite{KRTW}.
These conjectures, collectively called the CMPP conjecture, are a significant breakthrough in the study of partition identities and representations of affine Lie algebras. 
In particular, it is the first conjecture of this kind for both arbitrary rank of the associated affine Lie algebra and arbitrary level\footnote{As will be explained in detail in \S\ref{CMPPA2n2} and \S\ref{CMPPDn+12}, for $\mathrm{A}_{2n}^{(2)}$ and $\mathrm{D}_{n+1}^{(2)}$ not all standard modules arise as part of the CMPP conjecture. For instance, the CMPP conjecture for $\mathrm{A}_{2n}^{(2)}$ pertains to even-level modules only.} of the corresponding standard module.

While infinite product expressions are proposed for the generating functions in the combinatorial form of the CMPP conjecture, finding explicit analytic sum-side expressions is currently an open problem.
As mentioned earlier, Rogers--Ramanujan-type identities typically admit both an analytic form and a combinatorial form. 
However, starting from one form, it is generally difficult to determine the other.
For the CMPP conjecture, closed-form analytic sum-side expressions are known or have been conjectured only for certain one-parameter families of standard modules.
These expressions were conjectured by Kanade \emph{et al.}~\cite{KRTW} and involve the Hall--Littlewood symmetric functions.

Recently, Primc and Trup\v{c}evi\'c~\cite{pt24} gave a proof of the type $\mathrm{C}_n^{(1)}$ CMPP conjecture for all standard modules of the form $L(k\Lambda_0)$. 
Interestingly, they also present a `lifted' version of the type $\mathrm{C}_n^{(1)}$ CMPP conjecture.
In this new conjecture, Primc and Trup\v{c}evi\'c give a procedure for weighting the generating function for the coloured partitions corresponding to the case of type $\mathrm{C}_n^{(1)}$.
The product side of the now weighted generating function becomes the full character of $L(k\Lambda_0)$ as opposed to the principally specialised character. 
This lifted conjecture further highlights the underlying combinatorial nature of characters for standard modules.
However, their weighting method is exclusive to the case of type $\mathrm{C}_n^{(1)}$.
Thus, it would be interesting to seek analogous weighting procedures for the remaining types $\mathrm{A}_{2n}^{(2)}$ and $\mathrm{D}_{n+1}^{(2)}$. 

The purpose of this thesis is to provide lifted CMPP conjectures for the remaining types $\mathrm{A}_{2n}^{(2)}$ and $\mathrm{D}_{n+1}^{(2)}$. 
In doing so, we aim to give an exposition of the fascinating relationship between partition identities and characters for standard modules of affine Lie algebras. 
Our main result is a weighting procedure for CMPP partitions of both types $\mathrm{A}_{2n}^{(2)}$ and $\mathrm{D}_{n+1}^{(2)}$ that lifts the CMPP conjecture for these cases similarly to Primc and Trup\v{c}evi\'c's result for type $\mathrm{C}_n^{(1)}$. 
The corresponding representation-theoretic objects for our lifted conjectures are specialisations of the character. 
Although not the full character, these specialised characters constitute significant lifts from the principally specialised character in the ordinary CMPP conjecture for types $\mathrm{A}_{2n}^{(2)}$ and $\mathrm{D}_{n+1}^{(2)}$. 
For certain families of standard modules, we also present closed-form expressions for the weighted bivariate generating functions of each family of coloured partitions involving the modified Hall--Littlewood polynomials. 
For type $\mathrm{C}_n^{(1)}$, the univariate case follows from Primc and Trup\v{c}evi\'c~\cite[Theorem~2.1]{pt24}.
However, for all other cases these conjectures remain open.

The remainder of this thesis is divided into four chapters. 
The first three chapters survey the material necessary to discuss the CMPP conjecture and to formulate the lifted CMPP conjectures for types $\mathrm{A}_{2n}^{(2)}$ and $\mathrm{D}_{n+1}^{(2)}$. 
In Chapter~\ref{Chap:partitions}, we study partitions and partition identities through basic hypergeometric series. 
Of particular importance here are the Rogers--Ramanujan identities and their generalisations to all moduli greater than or equal to four.
Chapter~\ref{Chap:affine} introduces the affine Lie algebras and the relevant representation theory needed to understand and connect characters for standard modules with partition identities of Rogers--Ramanujan-type. 
We also review some of the influential and historic literature on this relationship. 
Chapter~\ref{Chap:HL} briefly reviews symmetric functions, and introduces the Hall--Littlewood polynomials along with their modified counterparts. 
For certain families of standard modules for the affine Lie algebras $\mathrm{A}_{2n}^{(2)}$, $\mathrm{C}_n^{(1)}$ and $\mathrm{D}_{n+1}^{(2)}$, `Littlewood-type' sum character formulas are also given. 
These formulas are essential for reaching the conjectural weighted generating functions in Chapter~\ref{Chap:CMPP}.

The final chapter, Chapter~\ref{Chap:CMPP}, is devoted to the CMPP conjecture. 
We discuss each family of coloured partitions in~\cite{CMPP,primc24} and explain their connection with specialised characters of $\mathrm{A}_{2n}^{(2)}$, $\mathrm{C}_n^{(1)}$ and $\mathrm{D}_{n+1}^{(2)}$ standard modules.
We then provide weighting procedures for each family of coloured partitions that lift the CMPP conjecture to multivariate character identities.  
For certain standard modules, we also conjecture Littlewood-type sum expressions involving modified Hall--Littlewood polynomials for the weighted bivariate generating functions associated with each family of coloured partitions.

\clearpage

%% file: Chapter2/Chapter2.tex
\chapter[Integer partitions and basic hypergeometric series]{Integer partitions and basic hypergeometric series}\label{Chap:partitions}

This chapter will build the foundational material needed to study partitions through generating functions and basic hypergeometric series. 
Several important partition identities that will appear throughout the thesis will also be discussed.
We start with an exposition of integer partitions in \S\ref{part}, following~\cite{and76}. 
We also introduce the Rogers--Ramanujan identities which are instrumental in this thesis.
Along with their many generalisations, these identities are the primary examples demonstrating the relationship between partition identities and affine Lie algebras. 
In \S\ref{BHS}, we give a brief exposition of basic hypergeometric series following~\cite{gr04}. 
These objects are the main tool for manipulating the generating functions of integer partitions with restrictions. 
In \S\ref{Bailey}, we introduce an important family of partition identities, called the Andrews--Gordon--Bressoud identities.
These generalisations of the Rogers--Ramanujan identities extend the modulus appearing on the product side from 5 to any positive integer $m\geq4$.
The CMPP conjecture discussed in Chapter~\ref{Chap:CMPP} may be viewed as a generalisation of these partition identities. 
In \S\ref{Bailey} we also discuss the analytic counterparts of the Andrews--Gordon--Bressoud identities.
Generalisations of some of these analytic counterparts will also appear in Chapter~\ref{Chap:CMPP} in the form of identities involving Hall--Littlewood symmetric functions.
In \S\ref{Baileylemma}, we will introduce Bailey's lemma in relation to the Rogers--Ramanujan identities. 
Finally, in \S\ref{AGBproof}, we apply Bailey’s lemma and a special case of the Bailey lattice in relation to the Andrews--Gordon--Bressoud identities. 

\section{Integer partitions}\label{part}

An integer partition $\lambda$ is a weakly decreasing sequence of non-negative integers $\lambda=(\lambda_1,\lambda_2,\dots)$ whose sum is finite. 
Each positive $\lambda_i$ is called a part of $\lambda$ and the total number of non-zero parts is called the length of $\lambda$, denoted $\ell(\lambda)$. 
We define the size of $\lambda$ as the sum of its parts:
\[
|\lambda|:=\sum_{i=1}^{\ell(\lambda)}\lambda_i.
\]
We say that $\lambda$ is a partition of $N$, denoted as $\lambda\vdash N$, if $|\lambda|=N$. 
It is standard practice to omit the trailing sequence of zeros of a partition so that, for example, $(4,3,2,2,1,1,1,0,\dots)$ is identified with $(4,3,2,2,1,1,1)$.
By abuse of notation, the unique partition of $0$ is written as $0$. 
The frequency (or multiplicity) $f_j$ of a partition $\lambda$ is defined as the number of times $j$ occurs as a part in $\lambda$. 
Clearly, a partition is in one-to-one correspondence with its sequence of frequencies, and alternatively we may encode the partition with frequencies $f_1,f_2,\dots$ as $(1^{f_1},2^{f_2},\dots)$.
Here the convention is to only include the parts of the partition and omit exponents equal to one.
For example, in this notation the partition $(4,3,2,2,1,1,1)$ corresponds to $(1^3,2^2,3,4)$.
A partition can be conveniently represented diagrammatically in terms of a Ferrers or Young diagram. 
Here we adopt the latter.
Given a partition $\lambda$ of length $r$, its Young diagram consists of $r$ left-aligned rows of boxes, where the $i$th row contains $\lambda_i$ boxes. 
For example, the Young diagram for the partition $(4,3,2,2,1,1,1)$ is given below:
\begin{align*}
\ytableausetup{boxsize=1.25em}
\ydiagram{4,3,2,2,1,1,1}
\end{align*}
It is clear that $|\lambda|$ is the total number of boxes in the Young diagram of $\lambda$.
Given a partition $\lambda$, we may form a new partition $\lambda'$, called the conjugate partition of $\lambda$, from the Young diagram of $\lambda$ in the following way. 
The partition $\lambda'$ is the partition whose Young diagram is given by the reflection of the Young diagram of $\lambda$ about the main diagonal. 
For instance, the conjugate partition of $\lambda=(4,3,2,2,1,1,1)$ is given by $\lambda'=(7,4,2,1)$, with the Young diagram for $\lambda'$ shown below:
\begin{align*}
\ytableausetup{boxsize=1.25em}
\ydiagram{7,4,2,1}\qquad\qquad
\end{align*}
We note several important properties of the conjugate partition. 
Firstly, the part $\lambda_j'$ of $\lambda'$ represents the number of parts of $\lambda$ greater than or equal to $j$.
Hence, it follows that $f_j=\lambda_j'-\lambda_{j+1}'$.
Furthermore, the conjugation map is an involution on the set of partitions of fixed size. 

In Chapter \ref{Chap:HL} we will utilise an extension of Young diagrams called semistandard Young tableaux. 
To prepare for this, we require some further terminology. 
For two partitions $\lambda$ and $\mu$, we say that $\mu$ is contained in $\lambda$, denoted by $\mu\subset\lambda$, if $\mu_i\leq\lambda_i$ for all $i$. 
The set theoretic difference $\theta=\lambda-\mu$ between $\lambda$ and $\mu$ is called a skew diagram. 
For example, if $\lambda=(5,3,2,2)$ and $\mu=(3,2,2,1)$, the skew diagram $\theta=\lambda-\mu$ is illustrated below:
\begin{center}
\begin{tikzpicture}[scale=0.55]
\draw[thin, shadedblack] (0,0) rectangle (1,1);
\draw[thin, shadedblack] (1,0) rectangle (2,1);
\draw[thin, shadedblack] (2,0) rectangle (3,1);
\draw[thick, black] (3,0) rectangle (4,1);
\draw[thick, black] (4,0) rectangle (5,1);
\draw[thin, shadedblack] (0,-1) rectangle (1,0);
\draw[thin, shadedblack] (1,-1) rectangle (2,0);
\draw[thick, black] (2,-1) rectangle (3,0);
\draw[thin, shadedblack] (0,-2) rectangle (1,-1);
\draw[thin, shadedblack] (1,-2) rectangle (2,-1);
\draw[thin, shadedblack] (0,-3) rectangle (1,-2);
\draw[thick, black] (1,-3) rectangle (2,-2);
\end{tikzpicture}
\end{center}
The components of $\theta$ and $\theta'$ are given by $\theta_i=\lambda_i-\mu_i$ and $\theta'_i=\lambda'_i-\mu'_i$. 
Although the $\theta_i$ alone do not completely determine the skew shape $\theta$, we will abuse notation by writing $\theta=(\theta_1,\theta_2,\dots)$ and provide a visual illustration to avoid ambiguity. 
A skew diagram $\theta$ with at most one square in each column is called a horizontal strip. 
This is equivalent to the condition that $\theta_i'\in\{0,1\}$ for all $i$. 
As an example, the previous example skew shape is a horizontal strip since $\theta'=(0,1,1,1,1,0,0,\dots)$.

Returning to the discussion of partitions, a natural question to ask is how to determine the number of partitions of $N$, denoted $p(N)$. 
To this end, one constructs the corresponding generating function $\mathcal{P}(z,q)$ for partitions, which keeps track of size and length, as a formal power series.
Due to the one-to-one correspondence between a partition and its sequence of frequencies, we have
\begin{equation}
\label{partgf}
\mathcal{P}(z,q)=\sum_{\lambda}z^{\ell(\lambda)}q^{|\lambda|}
=\sum_{f_1,f_2,\dots\geq0}\prod_{i\geq1}z^{f_i}q^{if_i}
=\prod_{i\geq1}\sum_{f_i\geq0}(zq^i)^{f_i}
=\prod_{i\geq1}\frac{1}{1-zq^i},
\end{equation}
where in the final step we have used the geometric series.
We may either view this as an identity in the ring of formal power series $\mathbb{Z}[[z,q]]$ or $\mathbb{Z}[z][[q]]$, in which case $1/(1-zq^i)$ is just shorthand for $\sum_{j\geq0}(zq^i)^j$, or as an analytic identity, for complex $z$ and $q$ such that $|zq|,|q|<1$.
Infinite products similar to the above appear often in the theory of partitions, and it is convenient to introduce some shorthand notation when dealing with such products. 
We define the infinite $q$-shifted factorial $(a;q)_{\infty}$ as
\begin{equation}
\label{infq}
(a;q)_{\infty}=\prod_{i\geq0}(1-aq^i).
\end{equation}
The $q$-shifted factorial of finite index $n\in\mathbb{Z}$ is then defined from \eqref{infq} by
\[
(a;q)_n=\frac{(a;q)_{\infty}}{(aq^n;q)_{\infty}}.
\]
It is also convenient to employ the condensed notation
\begin{equation*}
(a_1,a_2,\dots,a_r;q)_n=(a_1;q)_n(a_2;q)_n\cdots(a_r;q)_n,
\end{equation*}
for $n\in\mathbb{Z}\cup\{\infty\}$.
These products can again be viewed purely formally, or analytically under certain conditions on $a$ and $q$ such as $a\in\mathbb{C}$, $|q|<1$.
The computation of $\mathcal{P}(z,q)$ in \eqref{partgf} can be extended to partitions with restrictions on their parts.
For $S=(m_1,m_2,\dots)$ a sequence with entries in $\z_{\geq 0}\cup\{\infty\}$, let
\begin{equation}
\label{adpartgf}
\mathcal{P}(z,q;S):=\prod_{i\geq 1}\sum_{f_i=0}^{m_i}z^{f_i}q^{if_i}=\prod_{i\geq 1}\frac{1-(zq^i)^{m_i+1}}{1-zq^i}.
\end{equation}
Then $\mathcal{P}(z,q;S)$ is the bivariate generating function of partitions such that parts of size $i$ may occur at most $m_i$ times.
For example, if $m_i=\infty$ for $1\leq i\leq n$ and zero otherwise, then $\mathcal{P}(z,q;S)$ is the generating function of the set of
partitions whose largest part is at most $n$:
\begin{equation}
\label{nbiggest}
\mathcal{P}\big(z,q;(\underbrace{\infty,\dots,\infty}_{n \text{ times}},0,0,\dots)\big)=\prod_{i=1}^n\frac{1}{1-zq^i}=\frac{1}{(zq;q)_n}.
\end{equation}
By conjugation, this is also the generating function of the set of partitions of length at most $n$. 
Another important example is the generating function of the set of partitions into odd parts:
\begin{equation}
\label{oddparts}
\mathcal{P}\big(z,q;(\infty,0,\infty,0,\dots)\big)=\prod_{\substack{i\geq 1 \\[1pt] i\text{ odd}}}\frac{1}{1-zq^i}=\frac{1}{(zq;q^2)_{\infty}}.
\end{equation}
Our third example corresponds to partitions with distinct parts:
\begin{equation}
\label{disparts}
\mathcal{P}\big(z,q,(1,1,\dots)\big)=\prod_{i\geq 1}\frac{1-(zq^i)^2}{1-zq^i}=\prod_{i\geq 1}(1+zq^i)=(-zq;q)_{\infty}.
\end{equation}
For $z=1$, we observe the generating functions in \eqref{oddparts} and \eqref{disparts} are equal since
\begin{equation*}
\frac{1}{(q;q^2)_{\infty}}=\frac{(q^2;q^2)_{\infty}}{(q;q)_{\infty}}=(-q;q)_{\infty}.
\end{equation*}
This implies Euler's well-known partition theorem already mentioned in Chapter~\ref{Chap:Intro}. 
We remark that this equivalence may also be shown combinatorially through, for example, Sylvester's bijection \cite{SylvesterACT}. 
Closed-form formulas for partition generating functions are useful both for studying their asymptotic behaviour and for finding partition identities involving distinct sets of partitions. 
Analytically, one may aim to find closed formulas for partition counting functions such as $p(N)$.
The asymptotic growth of these functions may also be investigated using, for example, the circle method \cite[p.~97]{and76}.
However, this is beyond the scope of this thesis. 
Instead, we are more interested in partition identities along the lines of Euler's partition theorem. 
Ideally, one would like to prove partition identities using bijections.
In general, however, this is extremely difficult, and one typically has to resort to working with generating functions. 

Two of the most famous partition identities, and a key topic of this thesis, are the Rogers--Ramanujan identities.
Although first discovered as analytic identities, we introduce both from a combinatorial perspective before discussing their analytic form. 
The partition version of the Rogers--Ramanujan identities was given independently by Schur~\cite{sch17} and MacMahon~\cite{mac}. 

\begin{theorem}[Combinatorial version of the Rogers--Ramanujan identities]\label{rrcom}
\mbox{ }

\begin{enumerate}
\item {The number of partitions of $N$ such that consecutive parts differ by at least $2$ is equal to the number of partitions of $N$ into parts congruent to $1$ or $4$ modulo $5$.}
\item {The number of partitions of $N$ with smallest part at least $2$ where consecutive parts differ by at least $2$ is equal to the number of partitions of $N$ into parts congruent to $2$ or $3$ modulo $5$.}
\end{enumerate}
\end{theorem}

These identities were first proved in analytic form by Rogers in 1894 \cite{Rogers1894}, who showed that
\begin{subequations}\label{rr}
\begin{align}\label{rr1}
\sum_{n\geq0}\frac{q^{n^2}}{(q;q)_n}=\frac{1}{(q,q^4;q^5)_{\infty}},
\intertext{and}
\label{rr2}
\sum_{n\geq0}\frac{q^{n^2+n}}{(q;q)_n}=\frac{1}{(q^2,q^3;q^5)_{\infty}},
\end{align}
\end{subequations}
where $|q|<1$.
His work, however, went unnoticed and the identities were lost in the literature. 
They later rose to prominence when Ramanujan rediscovered them without proof and mentioned them in his famous first letter to Hardy \cite[p.~21--30]{hardyletter}. 
Ramanujan would later find Rogers' original paper and a new joint proof was published in 1919 \cite{RR1919}. 
We will now describe the combinatorial reasoning of Schur~\cite{sch17} and MacMahon~\cite{mac} showing that \eqref{rr1} and \eqref{rr2} are equivalent to the two combinatorial statements in Theorem~\ref{rrcom}.
Beginning with the identity \eqref{rr1}, observe that the right-hand side is precisely $P(z,q,S)$ in \eqref{adpartgf} with $z=1$ and $S=(m_1,m_2,\dots)$, where $m_i=\infty$ if $i$ is congruent to 1 or 4 modulo 5 and zero otherwise.
Hence, the right-hand side gives the generating function for the number of partitions whose parts are congruent to $1$ or $4$ modulo $5$.
For the left-hand side of \eqref{rr1}, we recall that $n^2$ is the sum of the first $n$ odd positive integers. 
The factor $q^{n^2}$ in the summand thus corresponds to a partition $\lambda=(2n-1,\dots,3,1)$ of size $n^2$. 
Recall from \eqref{nbiggest} that $1/(q;q)_n$ is the generating function for partitions of length at most $n$. 
We now take any arbitrary partition $\mu$ of length at most $n$ and attach it to the Young diagram of $\lambda$. 
This forms a larger partition of size $n^2+|\mu|$, such that consecutive parts differ by at least two. 
For example, if $n=4$ we have $\lambda=(7,5,3,1)$ and may add the partition $\mu=(3,1,1)$ to $\lambda$ to obtain the following partition of size 21.
$$\ydiagram{7,5,3,1}\quad\mapsto\quad\ydiagram[*(white)]{7,5,3,1}*[*(green)]{10,6,4}.$$
The summand on the left-hand side of \eqref{rr1} thus enumerates partitions of length at most $n$, where consecutive parts differ by at least two. 
Similarly, for the identity \eqref{rr2} the right-hand side is $P(z,q,S)$ in \eqref{adpartgf} with $z=1$ and $S=(m_1,m_2,\dots)$, where $m_i=\infty$ if $i$ is congruent to 2 or 3 modulo 5 and zero otherwise.
Hence, the right-hand side gives the generating function for the number of partitions whose parts are congruent to $2$ or $3$ modulo $5$.
For the left-hand side of \eqref{rr2}, we follow the same procedure as for \eqref{rr1}. However, we instead start with the observation that $n^2+n$ is the sum of the first $n$ even positive integers. 
In this case, the summand on the left-hand side enumerates partitions of length at most $n$ with smallest part at least 2 where consecutive parts differ by at least 2.

\section{Basic hypergeometric series}\label{BHS}

Often when manipulating the generating functions for partitions with restrictions, expressions involving basic hypergeometric series arise. 
While not the main subject of this thesis, such series are a highly effective tool for proving partition identities.
As examples, the partition theorems due to Sylvester \cite[p.~293]{SylvesterACT} and G\"ollnitz \cite[p.~167]{goll} can be proved using basic hypergeometric series.
Watson's transformation formula for terminating very-well-poised $_{8}\phi_7$ series \cite[p.~6]{wat29} also provides a simple proof of the famous Rogers--Ramanujan identities, which we will explore later in this section. 
Thus, we will briefly review some basic concepts and definitions from the theory of basic hypergeometric series.

For completeness and context, before introducing basic hypergeometric series, we will define ordinary hypergeometric series.
A series $\sum_{i\geq0}c_i$ is an ordinary hypergeometric series if $c_{i+1}/c_i$ is a rational function of $i$.
Two familiar examples of ordinary hypergeometric series are the geometric series $\sum_{i\geq 0}x^i$ and the exponential series $\sum_{i\geq 0}\frac{x^i}{i!}$, for which we have $c_{i+1}/c_i=x$ (which is independent of $i$) and $c_{i+1}/c_i=x/(i+1)$, respectively.
A basic hypergeometric series of base $q$ is then defined as a series $\sum_{i\geq0}c_i$ where $c_{i+1}/c_i$ is a rational function of $q^i$. 
For example, the $q$-exponential function
\begin{equation*}
\sum_{i\geq 0}\frac{z^i}{(q;q)_i}
\end{equation*}
is a basic hypergeometric series, where now $c_{i+1}/c_i=f(z,q,q^i)$ for $f(z,q,t)=z/(1-qt)$.
The fundamental theorem of algebra allows us to factor a basic hypergeometric series as a ratio of products of $q$-shifted factorials.
This in particular implies that, up to an overall normalisation, any basic hypergeometric series may be written in the canonical form \cite[Equation~1.2.22]{gr04}
\begin{equation}
\label{canon}
\pphiq{r}{s}{a_1,a_2,\dots,a_r}{b_1,b_2,\dots,b_s}{q,z}=\sum_{i\geq 0}\frac{(a_1,a_2,\dots,a_r;q)_i}{(q,b_1,\dots,b_s;q)_i}\Big((-1)^iq^{\binom{i}{2}}\Big)^{1+s-r}z^i.
\end{equation}
Note that if $c_i$ denotes the summand, then
\[
\frac{c_{i+1}}{c_i}=
 \frac{(1-a_1q^i)\cdots(1-a_rq^i)}
{(1-q^{i+1})(1-b_1q^i)\cdots(1-b_sq^i)}(-q^i)^{1+s-r}z,
\]
which is a rational function of $q^i$. 
The presence of the denominator factor $(q;q)_i$ and the numerator factor $\big((-1)^iq^{\binom{i}{2}}\big)^{1+s-r}$ in the summand of \eqref{canon} are both conventions.
The latter ensures the series has good limiting properties \cite[p.~5]{gr04}. 

In the following we will introduce some further key terminology associated with basic hypergeometric series. 
If one of the numerator variables $a_i$ of a basic hypergeometric series is of the form $q^{-n}$, where $n$ is a non-negative integer and $q\neq0$, then the summand vanishes for all $i>n$.
Such basic hypergeometric series are said to be terminating.
Throughout this thesis, if a basic hypergeometric series is not terminating, it will be assumed that $|q|<1$.
This is not, generally, enough to ensure convergence of the series, and if $r=s+1$ one would need $|z|<1$, for example \cite[p.~5]{gr04}.
A $_{r+1}\phi_r$ series is said to be balanced if 
\[
z=q,\quad b_1b_2\cdots b_r=qa_1a_2\cdots a_{r+1},
\]
well-poised if
\[
qa_1=a_2b_1=a_3b_2=\dots=a_{r+1}b_r,
\]
and very-well-poised if additionally $a_2=qa_1^{\frac{1}{2}}$ and $a_3=-qa_1^{\frac{1}{2}}$ \cite[p.~39]{gr04}. 
For very-well-poised basic hypergeometric series, we will use the shortened notation
\begin{equation*}
\pphiq{r+1}{r}{a_1,qa_1^{\frac{1}{2}},-qa_1^{\frac{1}{2}},a_4,\dots,a_{r+1}}{a_1^{\frac{1}{2}},-a_1^{\frac{1}{2}},qa_1/a_4,\dots,qa_1/a_{r+1}}{q,z}=\;_{r+1}W_r(a_1;a_4,a_5,\dots,a_{r+1};q,z).   
\end{equation*}

The following basic hypergeometric series summation and transformation formulas will be useful in the remainder of this chapter:
\begin{equation}\label{qsaal}
\pphiq{3}{2}{a,b,q^{-n}}{c,abc^{-1}q^{1-n}}{q,q}=\frac{(c/a,c/b;q)_n}{(c,c/ab;q)_n},
\end{equation}
known as the $q$-Pfaff--Saalsch\"utz summation \cite[Equation II.12]{gr04},
\begin{equation}
\label{6phi5}
{_{6}W_{5}}(a;b,c,q^{-n};q,aq^{n+1}/bc)=\frac{(aq,aq/bc;q)_n}{(aq/b,aq/c;q)_n},
\end{equation}
known as Jackson's ${_6W_5}$ summation \cite[Equation II.21]{gr04}, and
\begin{equation}
\label{watson}
{_8W_7}(a;b,c,d,e,q^{-n};q,a^2q^{n+2}/bcde)=\frac{(aq,aq/de;q)_n}{(aq/d,aq/e;q)_n}\;\pphiq{4}{3}{q^{-n},d,e,aq/bc}{aq/b,aq/c,deq^{-n}/a}{q,q},
\end{equation}
known as Watson's transformation \cite[Equation 4]{wat29}.
Note here that \eqref{6phi5} arises from \eqref{watson} by taking $bc=aq$ and then renaming $d,e$ as $b,c$.
Furthermore, \eqref{qsaal} follows from \eqref{watson} by taking $b=1$ and then renaming $d,e,a$ as $a,b,c/q$.

One further, particularly useful identity in relation to partition identities is the Jacobi triple product identity
\[
1+\sum_{i=1}^{\infty}(-1)^i \big( z^i + (q/z)^i  \big) q^{\binom{i}{2}}=
(z,q/z,q;q)_{\infty},
\]
which more commonly is written as a bilateral basic hypergeometric series as follows:
\begin{equation}
\label{jacobi}
\sum_{i=-\infty}^{\infty}(-z)^i q^{\binom{i}{2}}=(z,q/z,q;q)_{\infty}.
\end{equation}
In both forms, $z\neq 0$ and $|q|<1$.
The reader is referred to \cite[p.~15--16]{gr04} for a proof of this identity.

To demonstrate the relevance and power of these summation formulas in relation to partition theory, we provide a simple and elegant proof of the analytic form of Theorem~\ref{rrcom} using \eqref{watson}, first discovered by Watson~\cite{wat29}.
As we will work analytically with these identities, we assume $|q|<1$ in both \eqref{rr1} and \eqref{rr2}. 
First, taking $b,c,d,e\to\infty$ in \eqref{watson} yields the equality
\[
\sum_{i=0}^n\frac{(1-aq^{2i})(a,q^{-n};q)_i \, a^{2i} q^{2i^2+ni}}{(1-a)(q,aq^{n+1};q)_i}=(aq;q)_n\sum_{i=0}^n\frac{(q^{-n};q)_i(-aq^{n+1})^iq^{\binom{i}{2}}}{(q;q)_i}.
\]
Letting $n\to\infty$ on both sides, which is justified by the dominated convergence theorem, we obtain
\[
1+\sum_{i=1}^{\infty}\frac{(1-aq^{2i})(aq;q)_{i-1}(-1)^ia^{2i}q^{i(5i-1)/2}}{(q;q)_i}=(aq;q)_{\infty}\sum_{i=0}^{\infty}\frac{a^iq^{i^2}}{(q;q)_i}.
\]
Then, setting $a=1$ and $a=q$, respectively, and applying the Jacobi triple product identity \eqref{jacobi} to the left-hand side, one obtains \eqref{rr1} and \eqref{rr2}.

\section{The Andrews--Gordon--Bressoud identities}\label{Bailey}

This thesis is concerned with generalisations of infinite families of partition identities for arbitrary moduli due to Andrews, Bressoud and Gordon.
The odd modulus case was discovered by Gordon \cite{gordon} in 1961 and includes the Rogers--Ramanujan identities as special cases.
The even modulus case was subsequently found by Andrews \cite{and67} and Bressoud \cite{bres79}, \cite{bres80a}. 
In this section, we describe both partition identities as well as their analytic counterparts.

In 1961, Gordon \cite{gordon} gave the following combinatorial generalisation of Theorem~\ref{rrcom}.

\begin{theorem}[Gordon's partition theorem]
\label{gorcom}
Let $k$ and $i$ be integers such that $0\leq i\leq k$. Denote by $A_{k,i}(N)$ the set of partitions of $N$ into parts \emph{not} congruent to $0$ or $\pm(i+1)$ modulo $(2k+3)$. Furthermore, let $B_{k,i}(N)$ be the set of partitions of $N$ such that $f_1\leq i$ and $f_j+f_{j+1}\leq k$ for all $j\geq 1$.
Then, $|A_{k,i}(N)|=|B_{k,i}(N)|$ for all $N$.
\end{theorem}

Note that by choosing $k=1$ and $i=0,1$, Gordon's partition theorem precisely becomes the combinatorial statement of the Rogers--Ramanujan identities. 
In 1974, Andrews \cite{and74} found the analytic counterpart of Gordon's partition theorem, thereby also embedding the analytic form of the Rogers--Ramanujan identities \eqref{rr} in an infinite family.

\begin{theorem}[Andrews--Gordon identities]
Let $k$ and $i$ be integers such that $0\leq i\leq k$.
Then,
\begin{equation}
\label{ag}
\sum_{n_1\geq\cdots\geq n_k\geq 0}
\frac{q^{n_1^2+\dots+n_k^2+n_{i+1}+\dots+n_k}}{(q;q)_{n_1-n_2}\cdots(q;q)_{n_{k-1}-n_k}(q;q)_{n_k}}
=\frac{(q^{i+1},q^{2k-i+2},q^{2k+3};q^{2k+3})_{\infty}}{(q;q)_{\infty}}.
\end{equation}
\end{theorem}

We note that, trivially,
\[
\sum_{n=0}^{\infty} |A_{k,i}(n)|q^n
\]
is given by the product on the right of \eqref{ag}.
Showing that the sum side of the Andrews--Gordon identities is the generating function of partitions in $B_{k,i}(N)$ is, however, highly non-trivial for all $k\geq 2$. We refer the reader to \cite{and74} and \cite{ole97} for details; the author of the latter paper gives a bijective proof.
In 1967, Andrews \cite[Theorem~2]{and67} found the following generalisation of the Rogers--Ramanujan identities to all even moduli of the form $4k+2$.

\begin{theorem}\label{thm_andrews}
Let $k$ and $i$ be even integers such that $0\leq i<k$.
Denote by $\mathcal{A}_{k,i}(N)$ the set of partitions of $N$ into parts \emph{not} congruent to $0$ or $\pm(i+1)$ modulo $2k+2$, and by  
$\mathcal{B}_{k,i}(N)$ the set of partitions of $N$ such that $f_1\leq i$ and $2\lfloor\frac{1}{2}(f_j+1)\rfloor+2\lfloor\frac{1}{2}(f_{j+1}+1)\rfloor\leq k$. 
Then, $|\mathcal{A}_{k,i}(N)|=|\mathcal{B}_{k,i}(N)|$ for all $N$.
\end{theorem}

Bressoud \cite[p.~64]{bres79} (see also \cite[p.~387]{bres80a}) would later remove the parity restrictions on $i$ and $k$.

\begin{theorem}\label{bressoudcomb}
Let $k$ and $i$ be integers such that $0\leq i<k$.
Denote by $\mathcal{A}_{k,i}(N)$ the set of partitions of $N$ into parts \emph{not} congruent to $0$ or $\pm(i+1)$ modulo $2k+2$.
Furthermore, denote by $\mathcal{B}_{k,i}(N)$ the set of partitions of $N$ such that $f_1\leq i$ and $f_j+f_{j+1}\leq k$ for all $j\geq 1$ with the additional condition that $jf_j+(j+1)f_{j+1}-i$ is even if $f_j+f_{j+1}=k$.
Then, $|\mathcal{A}_{k,i}(N)|=|\mathcal{B}_{k,i}(N)|$ for all $N$.
\end{theorem}

We remark that if $i$ and $k$ are even in Bressoud's theorem, then the condition that $jf_j+(j+1)f_{j+1}-i$ is even if $f_j+f_{j+1}=k$ simplifies to the condition that $f_j$ and $f_{j+1}$ are both even if $f_j+f_{j+1}=k$. 
Combining this with $f_j+f_{j+1}\leq k$ (for $k$ even) yields
$2\lfloor\frac{1}{2}(f_j+1)\rfloor+2\lfloor\frac{1}{2}(f_{j+1}+1)\rfloor\leq k$
of Theorem~\ref{thm_andrews}.

The analytic form of Theorem~\ref{bressoudcomb} was subsequently discovered by Bressoud in \cite{bres80a}, which also allows for $i=k$.

\begin{theorem}[Andrews--Bressoud identities]
For integers $k$ and $i$ with $0\leq i\leq k$,
\begin{equation}
\label{ab}
\sum_{n_1\geq\cdots\geq n_k\geq 0}
\frac{q^{n_1^2+\dots+n_k^2+n_{i+1}+\dots+n_k}}{(q;q)_{n_1-n_2}\cdots(q;q)_{n_{k-1}-n_k}(q^2;q^2)_{n_k}}
=\frac{(q^{i+1},q^{2k-i+1},q^{2k+2};q^{2k+2})_{\infty}}{(q;q)_{\infty}}.
\end{equation}
\end{theorem}

Once again, it is clear that
\[
\sum_{n=0}^{\infty} |\mathcal{A}_{k,i}(n)|q^n=\frac{(q^{i+1},q^{2k-i+1},q^{2k+2};q^{2k+2})_{\infty}}{(q;q)_{\infty}}.
\]
However, for $k\geq2$, showing the left-hand side of \eqref{ab} is the generating function of partitions in $\mathcal{B}_{k,i}(N)$ is far more involved. 
Dousse \emph{et al.} \cite{DJK24} give a bijective proof of this, which generalises the methods used in \cite{ole97}.
Together with \eqref{ag}, the combined Andrews--Gordon--Bressoud identities below extend the Rogers--Ramanujan identities to all moduli greater than or equal to four:
\begin{align*}
\sum_{n_1\geq\cdots\geq n_k\geq 0}
&\frac{q^{n_1^2+\dots+n_k^2+n_{i+1}+\dots+n_k}}{(q;q)_{n_1-n_2}\cdots(q;q)_{n_{k-1}-n_k}(q^{2-\delta};q^{2-\delta})_{n_k}}\\[2mm]
&=\frac{(q^{i+1},q^{2k-i+1+\delta},q^{2k+2+\delta};q^{2k+2+\delta})_{\infty}}{(q;q)_{\infty}}.
\end{align*}
Setting $\delta=0$ and $1$ yields \eqref{ab} and \eqref{ag} respectively. 
Bressoud's proof of the Andrews--Bressoud analytic identities \eqref{ab} mimicked Andrews' proof of the Andrews--Gordon identities \eqref{ag} in \cite[p.~106--111]{and76}. 
This involved constructing a system of well-poised hypergeometric series and using recurrences to match coefficients. 

\section{Bailey's lemma}\label{Baileylemma}

The Andrews--Gordon--Bressoud identities can be efficiently proved using what is known as Bailey's lemma.
This lemma first emerged in the work of Bailey \cite{bailey47,bailey49}, which aimed to systematise and simplify Rogers' proofs of the Rogers--Ramanujan identities in \cite{Rogers1894} and \cite{Rogers1917}.
In this section, we review some of the early literature on Bailey's lemma. 
We will also introduce the required Bailey machinery to prove the Andrews--Gordon--Bressoud identities from the previous section.

In 1949, Bailey made the following key observation in \cite{bailey49}.

\begin{proposition}[Bailey transform]\label{bailtransstate}
Let $(\alpha_n)_{n\geq0}$, $(\delta_n)_{n\geq0}$, $(u_n)_{n\geq0}$ and $(v_n)_{n\geq0}$ be sequences. If
\begin{equation}
\label{bailtrans}
\beta_n=\sum_{i=0}^n\alpha_iu_{n-i}v_{n+i},
\quad\text{and}\quad\gamma_n=\sum_{i=n}^{\infty}\delta_iu_{i-n}v_{i+n}
\end{equation}
and both double sums converge absolutely, then
\begin{align}
\label{baildecom}
\sum_{i=0}^{\infty}\alpha_i\gamma_i=\sum_{i=0}^{\infty}\beta_i\delta_i.
\end{align}
\end{proposition}

\begin{proof}
Assuming all relevant series converge and the interchange of the order of summation is justified, we have
\[
\sum_{i=0}^{\infty}\alpha_i\gamma_i=\sum_{i=0}^{\infty}\sum_{j=i}^{\infty}\alpha_i\delta_ju_{j-i}v_{j+i}=\sum_{j=0}^{\infty}\sum_{i=0}^{j}\alpha_iu_{j-i}v_{j+i}\delta_j=\sum_{j=0}^{\infty}\beta_j\delta_j.
\qedhere
\]
\end{proof}

Bailey chose the sequences $(u_n)_{n\geq0}$ and $(v_n)_{n\geq0}$ given by
\begin{equation*}
u_n=\frac{1}{(q;q)_n},\quad v_n=\frac{1}{(aq;q)_n},
\end{equation*}
where $a$ is an indeterminate.
Then, the two equations in \eqref{bailtrans} become
\begin{align}
\label{pair1}
\beta_n&=\sum_{i=0}^n\frac{\alpha_i}{(q;q)_{n-i}(aq;q)_{n+i}},\\
\label{pair2}
\gamma_n&=\sum_{i=n}^{\infty}\frac{\delta_i}{(q;q)_{i-n}(aq;q)_{i+n}}.
\end{align}
The pairs of sequences $(\alpha_n,\beta_n)$ and $(\gamma_n,\delta_n)$ satisfying \eqref{pair1} and \eqref{pair2} are respectively called a Bailey pair and a conjugate Bailey pair relative to $a$.
One important conjugate Bailey pair corresponds to the choice of $(\delta_n)_{n\geq0}$ given by
\[
\delta_n=\frac{(\rho_1,\rho_2,q^{-M};q)_n\;q^n}{(\rho_1\rho_2q^{-M}/a;q)_n}.
\]
As noted by Bailey, this choice of $\delta_n$ allows $\gamma_n$ to be expressed in closed form.
Indeed, substituting the above expression for $\delta_n$ into \eqref{pair2} gives
\[
\gamma_n=\sum_{i=n}^{\infty}\frac{(\rho_1,\rho_2,q^{-M};q)_i\;q^i}{(q;q)_{i-n}(aq;q)_{i+n}(\rho_1\rho_2q^{-M}/a;q)_i}.
\]
Expressing this in terms of basic hypergeometric series yields
\[
\gamma_n=
\frac{(\rho_1,\rho_2,q^{-M};q)_n}{(\rho_1\rho_2q^{-M}/a;q)_n(aq;q)_{2n}}\, q^n\;
\pphiq{3}{2}{\rho_1q^n,\rho_2q^n,q^{-(M-n)}}{\rho_1\rho_2q^{n-M}/a,aq^{2n+1}}{q,q}.
\]
The $_3\phi_2$ series on the right may now be evaluated by the $q$-Pfaff--Saalsch\"utz summation \eqref{qsaal}.
As a result, the following pair of sequences forms a conjugate Bailey pair relative to $a$:
\begin{subequations}\label{conjpair}
\begin{align}\label{conjpairdelta}
\delta_n&=\frac{(\rho_1,\rho_2,q^{-M};q)_n\;q^n}{(\rho_1\rho_2q^{-M}/a;q)_n},\\
\label{conjpairgamma}
\gamma_n&=
\frac{(aq/\rho_1,aq/\rho_2;q)_M}{(aq,aq/\rho_1\rho_2;q)_M}\,
\frac{(\rho_1,\rho_2,q^{-M};q)_n}{(aq/\rho_1,aq/\rho_2,aq^{M+1};q)_n}\Big({-}\frac{aq}{\rho_1\rho_2}\Big)^n q^{nM-\binom{n}{2}}.
\end{align}
\end{subequations}
At this point, Bailey takes $M\to\infty$, remarking that ``the most general formulae for basic series (apart from those already given) are too involved to be of any great interest" \cite[p.~4]{bailey49}.
For the proof of the Rogers--Ramanujan identities Bailey further simplified his conjugate Bailey pair by letting $\rho_1,\rho_2\to\infty$, which then becomes
\[
\delta_n=a^nq^{n^2} \quad\text{and}\quad\gamma_n=\frac{a^nq^{n^2}}{(aq;q)_{\infty}}.
\]
When substituted into \eqref{baildecom}, this gives the relation
\begin{equation}
\label{corollary10.1mclaugh}
\sum_{i=0}^{\infty}a^iq^{i^2}\beta_i=\frac{1}{(aq;q)_{\infty}}\sum_{i=0}^{\infty}a^iq^{i^2}\alpha_i,
\end{equation}
sometimes referred to as the weak form of Bailey's lemma.
Bailey now completed his proof of the Rogers--Ramanujan identities by choosing appropriate Bailey pairs $(\alpha_n,\beta_n)$ and applying \eqref{corollary10.1mclaugh}. 
The two pairs Bailey used to achieve this first appeared in \cite{Rogers1894}, but can be derived more simply using the basic hypergeometric series identity \eqref{6phi5}. 
To prove \eqref{rr1}, we choose the Bailey pair relative to $1$ 
\[
\alpha_0=1,\quad\alpha_n=(-1)^nq^{n(3n-1)/2}(1+q^n),\quad\beta_n=\frac{1}{(q;q)_n}
\]
which originates from \eqref{6phi5} with $a=1$, $b,c\to\infty$. By \eqref{corollary10.1mclaugh}, we have that
\[
\frac{1}{(q;q)_{\infty}}\sum_{i=-\infty}^{\infty}(-1)^iq^{i(5i-1)/2}=\sum_{i=0}^{\infty}\frac{q^{i^2}}{(q;q)_i}.  
\]
Applying the Jacobi triple product identity \eqref{jacobi} to the left-hand side with $(z,q)\mapsto(q^{2},q^5)$ yields~\eqref{rr1}. 
The second Rogers--Ramanujan identity is obtained analogously by starting with the Bailey pair relative to $q$ 
\begin{equation}
\label{agpair}
\alpha_n=\frac{(-1)^n(1-q^{2n+1})q^{n(3n+1)/2}}{1-q},\quad\beta_n=\frac{1}{(q;q)_n}
\end{equation}
which also follows from \eqref{6phi5} with $a=q$ and $b,c\to\infty$. 
By starting with different Bailey pairs from those above, similar identities to the Rogers--Ramanujan identities may also be derived from \eqref{corollary10.1mclaugh}. 
Bailey's interest in these Rogers--Ramanujan type identities led him to suggest compiling a complete list of such identities to his graduate student Slater. 
A few years after Bailey's paper, Slater used the foundations of Bailey's work in \cite{slater51} and \cite{slater52} to compile a list of 130 identities of Rogers--Ramanujan type. 
While other identities of Rogers--Ramanujan type were known prior to these works, such as the Rogers--Selberg identities due to \cite{Rogers1894} and \cite{selberg1936}, Slater's works were the first systematic approach to finding identities of Rogers--Ramanujan type. 

Andrews later noticed in \cite{and84} that, by immediately restricting $M\to\infty$ in the conjugate Bailey pair in \eqref{conjpair}, Bailey missed a powerful method for generating new Bailey pairs from existing ones. 
By taking $(\gamma_n,\delta_n)$ as in \eqref{conjpair} with $M$ finite and applying the Bailey transform in Proposition  \ref{bailtransstate}, Andrews obtained an expression satisfying the definition of a Bailey pair in \eqref{pair1}. 
The details are given in the following result, which we call Bailey's lemma.

\begin{lemma}[Bailey's lemma]
\label{baileyprime}
Let $(\alpha_n,\beta_n)$ be a Bailey pair relative to $a$.
Then the pair of sequences $(\alpha_n',\beta_n')$ given by
\begin{align*}
\alpha'_n&=\frac{(\rho_1,\rho_2;q)_n(aq/\rho_1\rho_2)^n}{(aq/\rho_1,aq/\rho_2;q)_n}\alpha_n,\\
\beta'_n&=\sum_{i=0}^n\frac{(\rho_1,\rho_2;q)_i(aq/\rho_1\rho_2;q)_{n-i}(aq/\rho_1\rho_2)^i}{(q;q)_{n-i}(aq/\rho_1,aq/\rho_2;q)_n}\beta_i
\end{align*}
is also a Bailey pair relative to $a$.
\end{lemma}

\begin{proof}
Take $u_n=1/(q;q)_n$, $v_n=1/(aq;q)_n$ and the conjugate Bailey pair $(\delta_n,\gamma_n)$ given in \eqref{conjpairdelta} and \eqref{conjpairgamma}.
Substituting the expression for $\alpha_i'$ in terms of $\alpha_i$ into the right-hand side of \eqref{pair1} yields
\[
\sum_{i=0}^M\frac{\alpha_i'}{(q;q)_{M-i}(aq;q)_{M+i}}=\sum_{i=0}^M\frac{(\rho_1,\rho_2;q)_i(aq/\rho_1\rho_2)^i\alpha_i}{(q;q)_{M-i}(aq;q)_{M+i}(aq/\rho_1,aq/\rho_2;q)_i}.
\]
By rewriting some of the $q$-shifted factorials on the right-hand side, we recognise the summand as $\alpha_i\gamma_i$ up to a factor of $(aq/\rho_1\rho_2;q)_M/(q,aq/\rho_1,aq/\rho_2;q)_M$. 
Thus,
\[
\sum_{i=0}^M\frac{\alpha_i'}{(q;q)_{M-i}(aq;q)_{M+i}}=\frac{(aq/\rho_1\rho_2;q)_M}{(q,aq/\rho_1,aq/\rho_2;q)_M}\sum_{i=0}^M\alpha_i\gamma_i.
\]
By the terminating form of \eqref{baildecom}, and upon substituting the expression for $\delta_i$, the right-hand side becomes
\[
\frac{(aq/\rho_1\rho_2;q)_M}{(q,aq/\rho_1,aq/\rho_2;q)_M}\sum_{i=0}^M\beta_i\delta_i=\sum_{i=0}^M\frac{(aq/\rho_1\rho_2;q)_M(\rho_1,\rho_2,q^{-M};q)_i\;q^i\beta_i}{(q,aq/\rho_1,aq/\rho_2;q)_M(\rho_1\rho_2q^{-M}/a;q)_i}.
\]
Finally, again manipulating some of the $q$-shifted factorials on the right-hand side, we conclude that
\[
\sum_{i=0}^M\frac{\alpha_i'}{(q;q)_{M-i}(aq;q)_{M+i}}=\sum_{i=0}^M\frac{(\rho_1,\rho_2;q)_i(aq/\rho_1\rho_2;q)_{M-i}(aq/\rho_1\rho_2)^i}{(q;q)_{M-i}(aq/\rho_1,aq/\rho_2;q)_M}\beta_i=\beta_M'.\qedhere
\]
\end{proof}

As previously mentioned, Bailey's lemma is iterative. 
One can apply Bailey's lemma an arbitrary number of times and construct a chain
\[
(\alpha,\beta)\to(\alpha',\beta')\to(\alpha'',\beta'')\to\cdots\to(\alpha^{(k)},\beta^{(k)})\to\cdots
\]
of Bailey pairs relative to $a$. 
The chain itself is suitably called a Bailey chain \cite[p.~586]{AAR}. 
Bailey's lemma enables one to construct multisum-to-product identities of Rogers--Ramanujan type. 
However, it alone is insufficient to prove the full set of identities in \eqref{ag} and \eqref{ab}. 
At some stage along the Bailey chain, one needs to change the parameter $a$ to $a/q$. 
In its most general form, this mechanism leads to the concept of a Bailey lattice \cite[Lemma 1.2]{AAB87}. 
Since we are only interested in giving proofs of the Andrews--Gordon--Bressoud identities, we avoid introducing Bailey lattices in full.
We instead use a special case of \cite[Lemma 1.2]{AAB87} due to McLaughlin. 
We note that this result follows from a variant of the generalised Bailey lattice in \cite[Theorem~3.2]{50bail} where $\rho_1\rho_2=bq$ and $N=1$.

\begin{lemma}[\!\cite{mclaugh}, Lemma~13.1]
\label{mclaugh}
Let $(\alpha_n,\beta_n)$ be a Bailey pair relative to $a$. 
Then, $(\alpha_n',\beta_n')$ is a Bailey pair relative to $a/q$ with
\[
\alpha_0'=\alpha_0,\quad\alpha_n'=(1-a)\bigg(\frac{\alpha_n}{1-aq^{2n}}-\frac{aq^{2n-2}\alpha_{n-1}}{1-aq^{2n-2}}\bigg),\quad\beta_n'=\beta_n.
\]
\end{lemma}

\section{Bailey's lemma and the Andrews--Gordon--Bressoud identities}\label{AGBproof}
With the necessary Bailey machinery established in \S\ref{Baileylemma}, this short section applies these techniques to the Andrews--Gordon--Bressoud identities. 
We first give a proof of the Andrews--Gordon identities \eqref{ag} using Bailey's lemma and the special Bailey lattice transformation in Lemma \ref{mclaugh}. 
We then remark that the Andrews--Bressoud identities \eqref{ab} are proved analogously by starting from a different Bailey pair. We finish by stating this Bailey pair, omitting the analogous details.

To begin, we take the starting Bailey pair relative to $q$ in \eqref{agpair}. 
Taking $\rho_1,\rho_2\to\infty$ in Bailey's lemma yields 
\begin{equation}
\label{AGbailey}
\alpha_n'=a^nq^{n^2}\alpha_n,\qquad\beta_n'=\sum_{j=0}^n\frac{a^jq^{j^2}}{(q;q)_{n-j}}\beta_j.
\end{equation}
After applying \eqref{AGbailey} consecutively $(k-i)$ times, we obtain the Bailey pair relative to $q$ given by
\begin{align*}
\alpha_n^{(k-i)}&=\frac{(1-q^{2n+1})(-1)^nq^{(k-i)(n^2+n)}q^{n(3n+1)/2}}{(1-q)},\\
\beta_n^{(k-i)}&=\sum_{n\geq n_{k-i}\geq\dots\geq n_1\geq0}\frac{q^{n_1^2+\dots+n_{k-i}^2+n_{1}+\dots+n_{k-i}}}{(q;q)_{n-n_{k-i}}(q;q)_{n_{k-i}-n_{k-i-1}}\cdots(q;q)_{n_2-n_1}(q;q)_{n_{1}}}
\end{align*}
Next, using Lemma~\ref{mclaugh} with $(\alpha_n^{(k-i)},\beta_n^{(k-i)})$ gives the following Bailey pair relative to $1$
\begin{align*}
\alpha_n^{(k-i+1)}&=(-1)^nq^{(3/2+k-i)n^2}\Big(q^{(1/2+k-i)n}+q^{-(1/2+k-i)n}\Big),\\[5pt]
\beta_n^{(k-i+1)}&=\sum_{n\geq n_{k-i}\geq\dots\geq n_1\geq0}\frac{q^{n_1^2+\dots+n_{k-i}^2+n_{1}+\dots+n_{k-i}}}{(q;q)_{n-n_{k-i}}(q;q)_{n_{k-i}-n_{k-i-1}}\cdots(q;q)_{n_2-n_1}(q;q)_{n_1}}.
\end{align*}
Applying \eqref{AGbailey} a further $(i-1)$ times yields
\begin{align*}
\alpha_n^{(k)}&=(-1)^nq^{(1/2+k)n^2}\Big(q^{(1/2+k-i)n}+q^{-(1/2+k-i)n}\Big),\\
\beta_n^{(k)}&=\sum_{n\geq n_{k-1}\geq\dots\geq n_1\geq0}\frac{q^{n_1^2+\dots+n_{k-1}^2+n_{1}+\dots+n_{k-i}}}{(q;q)_{n-n_{k-1}}(q;q)_{n_{k-1}-n_{k-2}}\cdots(q;q)_{n_2-n_1}(q;q)_{n_{1}}}.
\end{align*}
Finally, relabelling the summation index variables $n_j\mapsto n_{k-j+1}$ in $\beta_n^{(k)}$, letting $n\to\infty$ and substituting $(\alpha_n^{(k)},\beta_n^{(k)})$ into Equation~\eqref{corollary10.1mclaugh} with $a=1$, we obtain
\begin{align*}
\sum_{n_1\geq n_{2}\geq\dots\geq n_k\geq0}&\frac{q^{n_1^2+\dots+n_{k}^2+n_{i+1}+\dots+n_{k}}}{(q;q)_{n_21-n_{2}}(q;q)_{n_{2}-n_{3}}\cdots(q;q)_{n_{k-1}-n_k}(q;q)_{n_{k}}}\\&=\frac{1}{(q;q)_{\infty}}\sum_{r=0}^{\infty}(-1)^rq^{(3/2+k)r^2}\Big(q^{(1/2+k-i)r}+q^{-(1/2+k-i)r}\Big)\\
&=\frac{1}{(q;q)_{\infty}}\sum_{r=-\infty}^{\infty}(-1)^rq^{(3/2+k)r^2}q^{-(1/2+k-i)r}\\
&=\frac{(q^{i+1},q^{2k-i+2},q^{2k+3};q^{2k+3})_{\infty}}{(q;q)_{\infty}},
\end{align*}
where the final equality follows from the Jacobi triple product identity with $(z,q)\mapsto(q^{i+1},q^{2k+3})$.

The proof of \eqref{ab} using Bailey pairs and Bailey's lemma mirrors that of \eqref{ag}, apart from the starting Bailey pair. 
We thus omit a full proof of the Andrews--Bressoud identities and instead state the starting Bailey pair involved in the proof. 
This is the Bailey pair
\[
\alpha_n=\frac{(-1)^n(1-q^{2n+1})q^{n^2}}{1-q},\quad\beta_n=\frac{1}{(q^2;q^2)_n}
\]
relative to $q$, which follows from \eqref{6phi5} with $a=-b=q$ and $c\to\infty$.

%% file: Chapter3/Chapter3.tex
\chapter{Partition identities and affine Lie algebras}\label{Chap:affine}	

Affine Lie algebras play an essential role in this thesis, since their representation theory provides a natural framework for partition identities.
Following \cite{carter,hump,Kac}, in \S\ref{Lie} we recall some standard properties of complex Lie algebras, including Dynkin diagrams, generators, and relations. 
We then introduce the affine Lie algebras in an analogous fashion. 
The representation theory of affine Lie algebras required for this thesis is presented in \S\ref{repLie}. 
Key results here are the Weyl--Kac character formula and Lepowsky's numerator formula, which feature prominently in subsequent chapters. 
Important specialisations of characters for standard modules are also included for later use in \S\ref{Lieiden} and Chapter~\ref{Chap:CMPP}. 
We refer the reader to \cite{Kac} for a more comprehensive study of the representation theory of affine Lie algebras.
Lastly, in \S\ref{Lieiden} we will discuss some of the many influential papers connecting partition identities with the representation theory of affine Lie algebras. 
These developments highlight a profound relationship between partition identities of Rogers--Ramanujan type and bases of standard modules, or important subspaces thereof. 

\section{Affine Lie algebras}\label{Lie}

We begin by introducing the notion of a Lie algebra as in~\cite[p.~1]{carter}.
While any field may be chosen as the underlying field, for our purposes it suffices to consider complex Lie algebras only.
A Lie algebra $\mathfrak{g}$ over $\mathbb{C}$ is a $\mathbb{C}$-vector space equipped with a Lie bracket $[\cdot,\cdot]:\mathfrak{g}\times\mathfrak{g}\to\mathfrak{g}$ given by $(x,y)\mapsto[x,y]$ such that:
\begin{enumerate}
\item $[\cdot,\cdot]$ is bilinear,
\item $[x,x]=0$ for all $x\in \mathfrak{g}$ (anti-symmetry),
\item $[[x,y],z]+[[y,z],x]+[[z,x],y]=0$ for all $x,y,z\in \mathfrak{g}$ (Jacobi identity).
\end{enumerate}
If $H$ is a subspace of $\mathfrak{g}$, we call $H$ a Lie subalgebra of $\mathfrak{g}$ if $[H,H]\subset H$. 
Similarly, we say that a subalgebra $I\subset \mathfrak{g}$ is an ideal of $\mathfrak{g}$ if $[I,\mathfrak{g}]\subset I$.
The key building blocks of general Lie algebras are the simple Lie algebras. 
To illustrate their importance, we require several results from the structure theory of Lie algebras.
A Lie algebra $\mathfrak{g}$ is abelian if $[x,y]=0$ for all $x,y\in\mathfrak{g}$. 
For the series of ideals $\mathfrak{g}=\mathfrak{g}^1\supset\mathfrak{g}^2\supset\mathfrak{g}^3\supset\cdots$ given by
\[
\mathfrak{g}^1:=\mathfrak{g}\quad\text{and}\quad\mathfrak{g}^{n+1}:=[\mathfrak{g}^n,\mathfrak{g}]\quad 
\text{for $n\geq 1$},
\]
we say that $\mathfrak{g}$ is nilpotent if there exists an $m$ such that $\mathfrak{g}^m=\{0\}$. 
Likewise, define another series of ideals by $\mathfrak{g}=\mathfrak{g}^{(0)}\supset\mathfrak{g}^{(1)}\supset\mathfrak{g}^{(2)}\supset\cdots$ where
\[
\mathfrak{g}^{(0)}:=\mathfrak{g}\quad\text{and}\quad\mathfrak{g}^{(n+1)}:=[\mathfrak{g}^{(n)},\mathfrak{g}^{(n)}]\quad 
\text{for $n\geq 0$}.
\]
We say $\mathfrak{g}$ is solvable if $\mathfrak{g}^{(m)}=\{0\}$ for some $m$.
A standard fact about Lie algebras is that every finite-dimensional Lie algebra $\mathfrak{g}$ contains a unique maximal solvable ideal $R$ called the radical of $\mathfrak{g}$~\cite[Proposition 1.13]{carter}. 
Moreover, the quotient $\mathfrak{g}/R$ contains no non-zero solvable ideals~\cite[Proposition 1.13]{carter}. 
In the case that $R=\{0\}$, we say that $\mathfrak{g}$ is semi-simple. 
If $\mathfrak{g}$ has no proper ideals, then it is called simple.
Due to the well-known Levi decomposition theorem, any finite-dimensional Lie algebra $\mathfrak{g}$ over $\mathbb{C}$ decomposes as $\mathfrak{g}=R\ltimes S$ (i.e., $R\cap S=\{0\}$ and $\mathfrak{g}=R+S$), where $S$ is a semi-simple Lie algebra called the Levi factor. 
The Levi factor is unique up to automorphisms of $\mathfrak{g}$ and isomorphic to $\mathfrak{g}/R$.  
It is also a standard fact that $S$ is semi-simple if and only if it is isomorphic to a direct sum of non-trivial simple Lie algebras \cite[Theorem~4.11]{carter}. 
These results demonstrate that simple Lie algebras are fundamental as other finite-dimensional Lie algebras over $\mathbb{C}$ can be constructed by combinations and extensions of these.  

Another important notion in Lie theory is the Cartan subalgebra. 
A Cartan subalgebra $\mathfrak{h}$ of a Lie algebra $\mathfrak{g}$ is a nilpotent subalgebra of $\mathfrak{g}$ such that $\mathfrak{h}=N(\mathfrak{h})$, where $N(\mathfrak{h})=\{x\in\mathfrak{g}:[h,x]\in \mathfrak{h}\;\forall\;h\in \mathfrak{h}\}$ is the normaliser of $\mathfrak{h}$~\cite[p.~23]{carter}. 
The second condition is often referred to as $\mathfrak{h}$ being `self-normalising'. 
Every finite-dimensional semi-simple Lie algebra over $\mathbb{C}$ contains a Cartan subalgebra $\mathfrak{h}$ which is unique up to conjugation \cite[Theorem~3.2]{carter}. 
Its dimension $\dim(\mathfrak{h})$ is called the rank of the Lie algebra $\mathfrak{g}$, denoted by $\rank(\mathfrak{g})$ \cite[p.~35]{carter}. 
This subalgebra plays a vital role in explicitly describing the structure and decomposition of semi-simple Lie algebras as we will see shortly \cite[p.~35]{hump}. 

Finite-dimensional simple Lie algebras have been completely classified in terms of graphs called Dynkin diagrams. 
Despite their simplicity, these graphs contain enough information to completely reconstruct the corresponding Lie algebra. 
We will not explain this classification, but instead describe how, from the Dynkin diagram of $\mathfrak{g}$, we can construct $\mathfrak{g}$.
For details of this classification, see e.g., \cite[Chapter 6]{carter}. 
The Dynkin diagram associated to $\mathfrak{g}$ is isomorphic to exactly one of the following possible graphs over the page. 
From a Dynkin diagram, we define the associated Cartan matrix $A$ as follows.
If the diagram has $n$ vertices, then $A=(a_{ij})_{1\leq i,j\leq n}$ such that $a_{ii}=2$.
Moreover, for distinct vertices $i$ and $j$ not connected by an edge, $a_{ij}=a_{ji}=0$. 
If $i$ and $j$ are connected by a single edge, then $a_{ij}=a_{ji}=-1$. 
If $i$ and $j$ are connected by a double or triple edge with arrow pointing from $i$ to $j$, then $a_{ij}=-1$ in both cases, but $a_{ji}=-2$ for a double edge and $a_{ji}=-3$ for a triple edge. 
We remark that $n$ in the above will be the rank of its associated Lie algebra.\clearpage
\begin{figure}
\centering
\begin{tikzpicture}[scale=0.55]
\draw (-1,0) node {$\mathrm{A}_n$:};
\draw (0,0)--(1,0);
\draw (1, 0)--(2,0);
\draw[dotted] (2, 0)--(3,0);
\draw (3, 0)--(4,0);
\draw (4, 0)--(5,0);
\foreach \x in {0,...,5} \draw[fill=black] (\x,0) circle (0.1cm);
\draw (0,-0.5) node {$\scriptstyle 1$};
\draw (1,-0.5) node {$\scriptstyle 2$};
\draw (2,-0.5) node {$\scriptstyle 3$};
\draw (4,-0.5) node {$\scriptstyle n-1$};
\draw (5,-0.5) node {$\scriptstyle n$};
\draw (-1,-2) node {$\mathrm{B}_n$:};
\draw (0,-2)--(1,-2);
\draw (1, -2)--(2,-2);
\draw[dotted] (2, -2)--(3,-2);
\draw (3, -2)--(4,-2);
\draw (4, -1.93)--(5,-1.93);
\draw (4, -2.07)--(5,-2.07);
\draw (4.4, -2.2)--(4.6,-2)--(4.4,-1.8);
\foreach \x in {0,...,5} \draw[fill=black] (\x,-2) circle (0.1cm);
\draw (0,-2.5) node {$\scriptstyle 1$};
\draw (1,-2.5) node {$\scriptstyle 2$};
\draw (2,-2.5) node {$\scriptstyle 3$};
\draw (4,-2.5) node {$\scriptstyle n-1$};
\draw (5,-2.5) node {$\scriptstyle n$};
\draw (-1,-4) node {$\mathrm{C}_n$:};
\draw (0,-4)--(1,-4);
\draw (1, -4)--(2,-4);
\draw[dotted] (2, -4)--(3,-4);
\draw (3, -4)--(4,-4);
\draw (4, -3.93)--(5,-3.93);
\draw (4, -4.07)--(5,-4.07);
\draw (4.6, -4.2)--(4.4,-4)--(4.6,-3.8);
\foreach \x in {0,...,5} \draw[fill=black] (\x,-4) circle (0.1cm);
\draw (0,-4.5) node {$\scriptstyle 1$};
\draw (1,-4.5) node {$\scriptstyle 2$};
\draw (2,-4.5) node {$\scriptstyle 3$};
\draw (4,-4.5) node {$\scriptstyle n-1$};
\draw (5,-4.5) node {$\scriptstyle n$};
\draw (-1,-6) node {$\mathrm{D}_n$:};
\draw (0,-6)--(1,-6);
\draw (1, -6)--(2,-6);
\draw[dotted] (2, -6)--(3,-6);
\draw (3, -6)--(4,-6);
\draw (5,-6.5)--(4, -6)--(5,-5.5);
\foreach \x in {0,...,4} \draw[fill=black] (\x,-6) circle (0.1cm);
\draw[fill=black] (5,-5.5) circle (0.1cm);
\draw[fill=black] (5,-6.5) circle (0.1cm);
\draw (0,-6.5) node {$\scriptstyle 1$};
\draw (1,-6.5) node {$\scriptstyle 2$};
\draw (2,-6.5) node {$\scriptstyle 3$};
\draw (4,-6.5) node {$\scriptstyle n-2$};
\draw (5.75,-5.5) node {$\scriptstyle n-1$};
\draw (5.5,-6.5) node {$\scriptstyle n$};
\draw (-1,-8) node {$\mathrm{E}_6$:};
\foreach \x in {0,...,3}
\draw (\x,-8)--(\x+1,-8);
\draw(2,-8)--(2,-9);
\foreach \y in {0,...,4} \draw[fill=black] (\y,-8) circle (0.1cm);
\draw[fill=black] (2,-9) circle (0.1cm);
\draw (0,-7.65) node {$\scriptstyle 1$};
\draw (1,-7.65) node {$\scriptstyle 2$};
\draw (2,-7.65) node {$\scriptstyle 3$};
\draw (2,-9.35) node {$\scriptstyle 4$};
\draw (3,-7.65) node {$\scriptstyle 5$};
\draw (4,-7.65) node {$\scriptstyle 6$};
\draw (-1,-10.5) node {$\mathrm{E}_7$:};
\foreach \x in {0,...,4}
\draw (\x,-10.5)--(\x+1,-10.5);
\draw(3,-10.5)--(3,-11.5);
\foreach \y in {0,...,5} \draw[fill=black] (\y,-10.5) circle (0.1cm);
\draw[fill=black] (3,-11.5) circle (0.1cm);
\draw (0,-10.15) node {$\scriptstyle 1$};
\draw (1,-10.15) node {$\scriptstyle 2$};
\draw (2,-10.15) node {$\scriptstyle 3$};
\draw (3,-11.85) node {$\scriptstyle 5$};
\draw (3,-10.15) node {$\scriptstyle 4$};
\draw (4,-10.15) node {$\scriptstyle 6$};
\draw (5,-10.15) node {$\scriptstyle 7$};
\draw (-1,-13) node {$\mathrm{E}_8$:};
\foreach \x in {0,...,5}
\draw (\x,-13)--(\x+1,-13);
\draw(4,-13)--(4,-14);
\foreach \y in {0,...,6} \draw[fill=black] (\y,-13) circle (0.1cm);
\draw[fill=black] (4,-14) circle (0.1cm);
\draw (0,-12.65) node {$\scriptstyle 1$};
\draw (1,-12.65) node {$\scriptstyle 2$};
\draw (2,-12.65) node {$\scriptstyle 3$};
\draw (3,-12.65) node {$\scriptstyle 4$};
\draw (4,-12.65) node {$\scriptstyle 5$};
\draw (4,-14.35) node {$\scriptstyle 6$};
\draw (5,-12.65) node {$\scriptstyle 7$};
\draw (6,-12.65) node {$\scriptstyle 8$};
\draw (-1,-15.5) node {$\mathrm{F}_4$:};
\draw (0,-15.5)--(1,-15.5);
\draw (1, -15.57)--(2,-15.57);
\draw (1.4,-15.3)--(1.6,-15.5)--(1.4,-15.7);
\draw (1, -15.43)--(2,-15.43);
\draw (2, -15.5)--(3,-15.5);
\foreach \x in {0,...,3} \draw[fill=black] (\x,-15.5) circle (0.1cm);
\draw (0,-15.85) node {$\scriptstyle 1$};
\draw (1,-15.85) node {$\scriptstyle 2$};
\draw (2,-15.85) node {$\scriptstyle 3$};
\draw (3,-15.85) node {$\scriptstyle 4$};
\draw (-1,-17) node {$\mathrm{G}_2$:};
\draw (0,-16.9)--(1,-16.9);
\draw (0,-17)--(1,-17);
\draw (0,-17.1)--(1,-17.1);
\draw (0.4,-16.8)--(0.6,-17)--(0.4,-17.2);
\foreach \x in {0,...,1} \draw[fill=black] (\x,-17) circle (0.1cm);
\draw (0,-17.5) node {$\scriptstyle 1$};
\draw (1,-17.5) node {$\scriptstyle 2$};
\end{tikzpicture}
\label{fig:simdyn}
\caption{The Dynkin diagrams of the simple Lie algebras with a choice of labelling of simple roots.}
\end{figure}
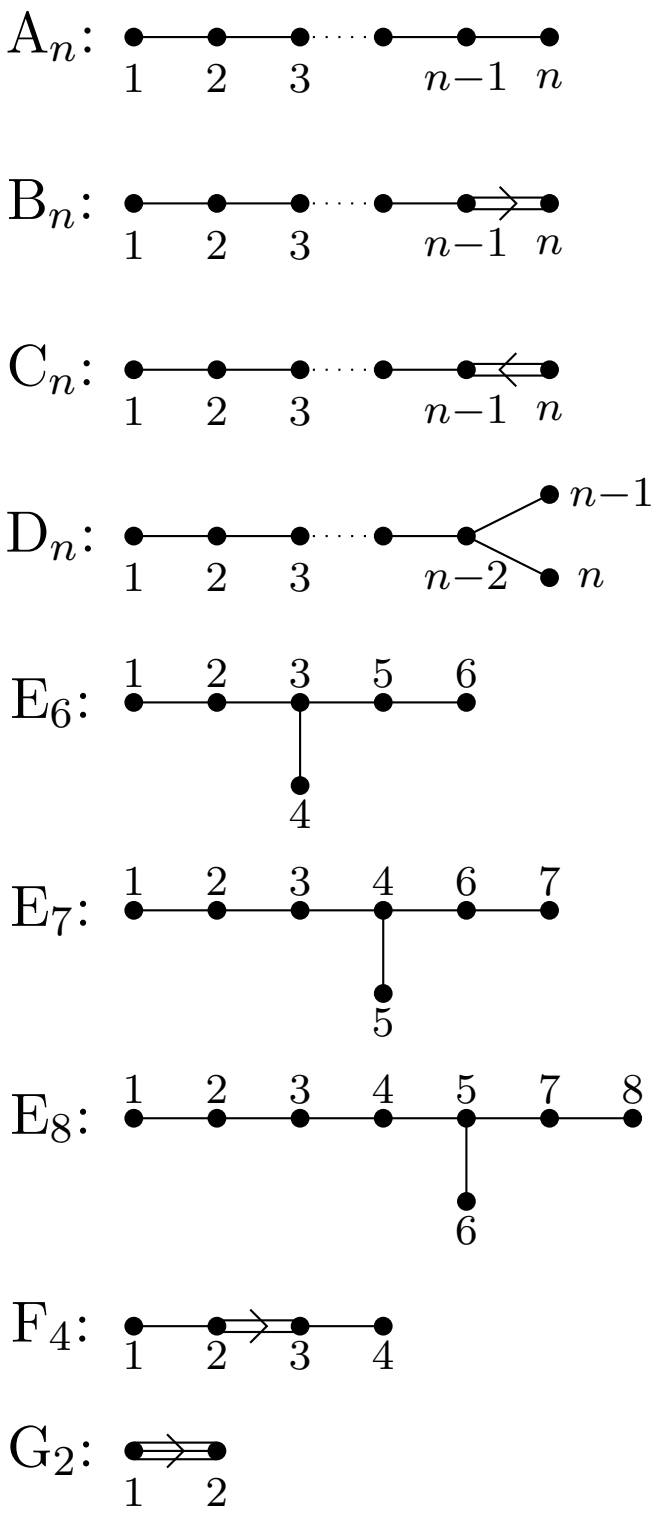
As an example, one may verify that the Dynkin diagram for $\mathrm{F}_4$ has Cartan matrix:
\[
\begin{bmatrix}
2&-1&0&0\\
-1&2&-1&0\\
0&-2&2&-1\\
0&0&-1&2
\end{bmatrix}.
\]
Note that reversing the arrows on a Dynkin diagram corresponds to transposing the matrix $A$. 
This leads to the notion of a dual Dynkin diagram. 
For instance, the Dynkin diagrams of types $\mathrm{B}_n$ and $\mathrm{C}_n$ are dual to each other and we say that $\mathrm{B}_n$ and $\mathrm{C}_n$ are dual. 
From the Cartan matrix of $\mathfrak{g}$, one constructs the Lie algebra $\mathfrak{g}$ using generators and relations \cite[p.~97]{carter}. 
\begin{theorem}[Serre]
\label{serre}
Let $\mathfrak{g}$ be one of the Lie algebras with Dynkin diagram shown in Figure~\ref{fig:simdyn}.
Let $n=\rank(\mathfrak{g})$ and let $A$ be the Cartan matrix corresponding to the Dynkin diagram of $\mathfrak{g}$.
Then $\mathfrak{g}$ is generated by $\{e_i,f_i,h_i:~1\leq i\leq n\}$ subject to the relations
\begin{enumerate}[(a)]
\item $[h_i,h_j]=0$,
\item $[h_i,e_j]=a_{ij}e_j$,
\item $[h_i,f_j]=-a_{ij}f_j$,
\item $[e_i,f_j]=\delta_{ij}h_i$,
\item $[e_i,e_j]^{1-a_{ij}}=0$, if $i\neq j$,
\item $[f_i,f_j]^{1-a_{ij}}=0$, if $i\neq j$,
\end{enumerate}
where $\delta_{ij}$ is the Kronecker delta function of $i$ and $j$.
\end{theorem}
We remark that the $h_i$ in Serre's theorem form a basis for the Cartan subalgebra $\mathfrak{h}$ of $\mathfrak{g}$. 
The Cartan matrix $A$ associated with $\mathfrak{g}$ also enables one to construct an important structure within $\mathfrak{g}$, called a root system. 
While not strictly needed to construct $\mathfrak{g}$, the root system is an essential component of the Weyl--Kac character formula that we will require later. 
Let $\mathfrak{h}$ be a Cartan subalgebra of $\mathfrak{g}$ of rank $n$ and set $I=\{1,\dots,n\}$. 
Fix a real vector space $E$ with a basis $\Delta=\{\alpha_1,\dots,\alpha_n\}\subset E$ of simple roots, and equip $E$ with the inner product $(\cdot,\cdot):E\times E\to\mathbb{R}$, such that
\begin{equation*}
\frac{2(\alpha_i,\alpha_j)}{(\alpha_i,\alpha_i)}=a_{ij} \quad \text{for all $i,j\in I$}.
\end{equation*}
Note that this fixes the inner product up to scaling. 
Next, for each $i\in I$, define the simple reflection $\sigma_{i}\in\GL(E)$ by 
\[
\sigma_i(\beta)=\beta-\frac{2(\alpha_i,\beta)}{(\alpha_i,\alpha_i)}\,\alpha_i,
\]
and define the Weyl group $\mathcal{W}$ as the (finite) group generated by the simple reflections $\sigma_i$ \cite[p.~59--60]{carter}. 
The Weyl group $\mathcal{W}$ acts on $E$, and from $\Delta$ we construct the set $\Phi$, which will be called the root system of $\mathfrak{g}$, as follows. 
All elements of $\Delta$ are in $\Phi$, and $\Phi$ is the union of all the orbits generated by the simple roots. 
The elements of $\Phi$ are called roots. 
A root $\beta=\sum_{i}k_i\alpha_i\in\Phi$ is said to be positive if all $k_i$ are non-negative integers. 
Similarly, $\beta$ is called negative if all $k_i$ are non-positive integers.
We call the sets of positive and negative roots $\Phi_{+}$ and $\Phi_{-}$ respectively. 
A non-trivial feature of a root system is that all its roots are either positive or negative \cite[Corollary 5.6]{carter}. 
We state several more features of a root system. 
If $\alpha\in\Phi$ then $c\alpha\in\Phi$ implies $c=\pm1$. 
This shows that $\Phi_{-}=-(\Phi_{+})$. Furthermore, the reflection $\sigma_{\alpha}$ leaves $\Phi$ invariant. 
Finally, $0\notin\Phi$. 

The root system also provides a useful decomposition of $\mathfrak{g}$. 
For $x\in\mathfrak{g}$, we define the linear map $\ad_{x}\in\End(\mathfrak{g})$ by $\ad_x(y)=[x,y]$. 
As $\mathfrak{h}$ is abelian by construction in Theorem~\ref{serre}, $\ad_{\mathfrak{g}}(\mathfrak{h})$ is a commuting family of semisimple endomorphisms of $\mathfrak{g}$~\cite[p.~35]{hump}. 
This implies that these are simultaneously diagonalisable and we have the decomposition 
\[
\mathfrak{g}=\bigoplus_{\bar{\alpha}\in\mathfrak{h}^{*}}\mathfrak{g}_{\bar{\alpha}},
\]
where $\mathfrak{g}_{\bar{\alpha}}=\{x\in\mathfrak{g}:[h,x]=\bar{\alpha}(h)x\;\forall\;h\in\mathfrak{h}\}$~\cite[p.~35]{hump}. 
In particular, $\mathfrak{g}_0\cong\mathfrak{h}$. 
It can be shown that the non-zero $\bar{\alpha}$ such that $\mathfrak{g}_{\bar{\alpha}}\neq\{0\}$ precisely form the same root system $\Phi$, and we may identify each $\bar{\alpha}\in\mathfrak{h}^{*}$ with a corresponding $\alpha\in\Phi$. 
Under this identification, we obtain the Cartan decomposition of $\mathfrak{g}$ given by
\begin{equation}
\label{cardec}
\mathfrak{g}=\mathfrak{h}\oplus\bigoplus_{\alpha\in\Phi}\mathfrak{g}_{\alpha},
\end{equation}
and we will call $\mathfrak{g}_{\alpha}$ the root space corresponding to $\alpha$ \cite[p.~36]{carter}.
The multiplicity of a root $\alpha$, denoted by $\mult(\alpha)$, is the dimension of $\mathfrak{g}_{\alpha}$.
It is a standard result that for semi-simple Lie algebras, $\mult(\alpha)=1$ for all $\alpha\in\Phi$. 
As an example of a root system, the simple Lie algebra of type $\mathrm{A}_2$ has the Cartan matrix
\[
\begin{bmatrix}
2&-1\\
-1&2
\end{bmatrix}.
\]
Starting with $\Delta=\{\alpha_1,\alpha_2\}$, for $\beta=c_1\alpha_1+c_2\alpha_2\in E$ arbitrary with $c_1,c_2\in\mathbb{R}$, the simple reflections are given explicitly by
\[
\sigma_1(\beta)=(c_2-c_1)\alpha_1+c_2\alpha_2,\quad\sigma_2(\beta)=c_1\alpha_1+(c_1-c_2)\alpha_2.
\]
A short calculation shows that 
\[
\orb(\alpha_1)=\{\alpha_1,-\alpha_1,\alpha_2,-\alpha_2,\alpha_1+\alpha_2,-(\alpha_1+\alpha_2)\}=\orb(\alpha_2).
\]
Thus, $\Phi=\{\pm\alpha_1,\pm\alpha_2,\pm(\alpha_1+\alpha_2)\}$ is the set of all roots in the root system of type $\mathrm{A}_2$.

Now we define an affine Lie algebra $\widehat{\mathfrak{g}}$ in an analogous fashion to the simple Lie algebras. 
We remark that this particular construction is not the only way to define an affine Lie algebra. 
For instance, one may alternatively define an affine Lie algebra via central extensions and derivations of the loop algebra of simple Lie algebras. 
Affine Lie algebras form a class of infinite-dimensional Lie algebras, and have been completely classified by Dynkin diagrams of affine type. 
The affine Dynkin diagrams are isomorphic to one of the following graphs \cite[p.~354--355]{carter}:
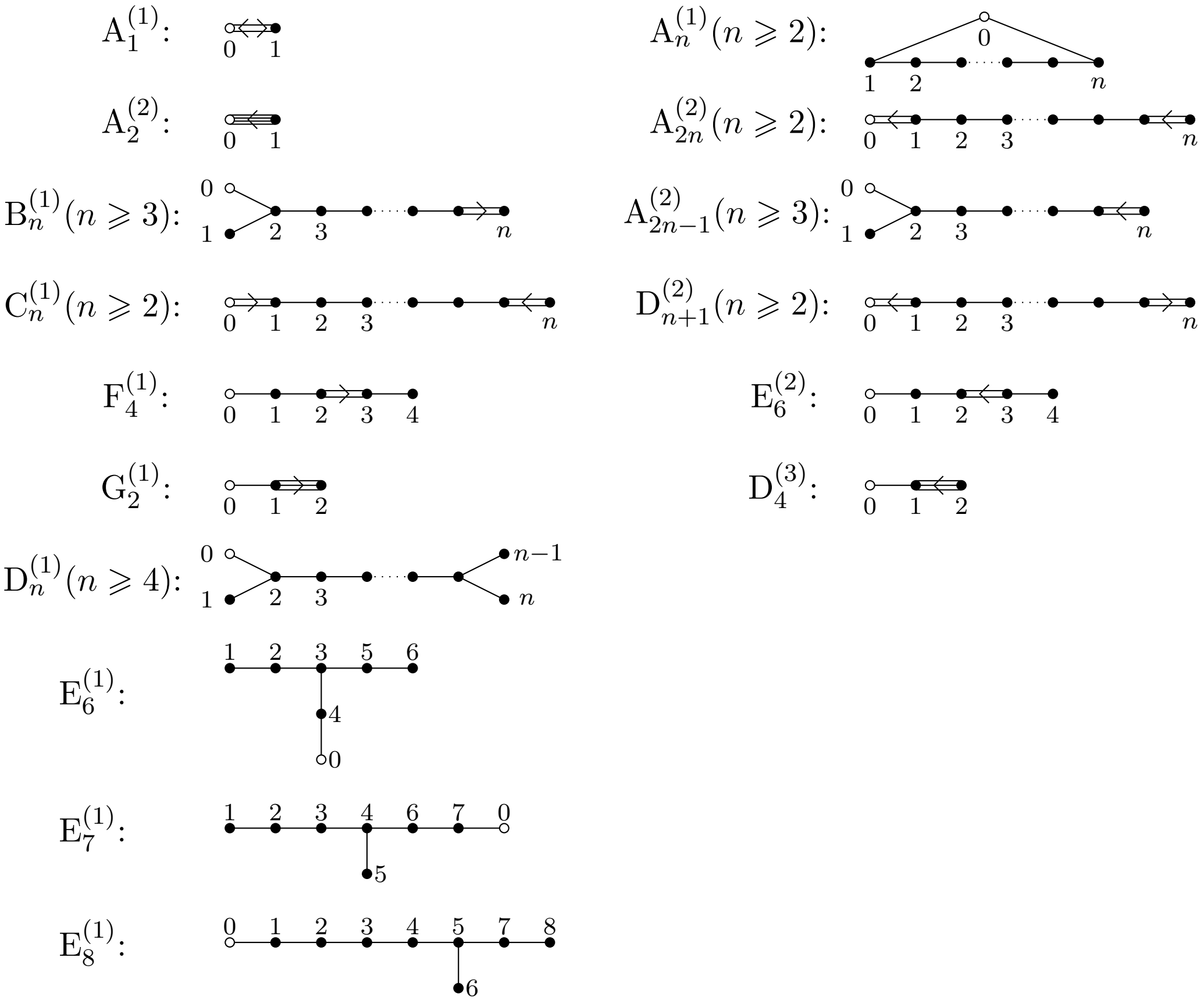
\begin{figure}[h!]
\centering
\begin{tikzpicture}[scale=0.52]
\tikzmath{\xx=0;\y=14;\zz=4;}
\draw (\xx-3,\zz-10) node {$\mathrm{C}^{(1)}_n (n\geq2)$:};
\draw (\xx+0, \zz-9.93)--(\xx+1,\zz-9.93);
\draw (\xx+0, \zz-10.07)--(\xx+1,\zz-10.07);
\draw (\xx+0.4,\zz-9.8)--(\xx+0.6,\zz-10)--(\xx+0.4,\zz-10.2);
\draw (\xx+1, \zz-10)--(\xx+2,\zz-10);
\draw (\xx+2, \zz-10)--(\xx+3,\zz-10);
\draw[dotted] (\xx+3, \zz-10)--(\xx+4,\zz-10);
\draw (\xx+4, \zz-10)--(\xx+5,\zz-10);
\draw (\xx+5, \zz-10)--(\xx+6,\zz-10);
\draw (\xx+6, \zz-9.93)--(\xx+7,\zz-9.93);
\draw (\xx+6, \zz-10.07)--(\xx+7,\zz-10.07);
\draw (\xx+6.6,\zz-9.8)--(\xx+6.4,\zz-10)--(\xx+6.6,\zz-10.2);
\draw[fill=white] (\xx+0,\zz-10)
circle (0.1cm);
\foreach \x in {0,...,6} \draw[fill=black] (\xx+\x+1,\zz-10)
circle (0.1cm);
\draw (\xx+0,\zz-10.45) node {$\scriptstyle 0$};
\draw (\xx+1,\zz-10.45) node {$\scriptstyle 1$};
\draw (\xx+2,\zz-10.45) node {$\scriptstyle 2$};
\draw (\xx+3,\zz-10.45) node {$\scriptstyle 3$};
\draw (\xx+7,\zz-10.45) node {$\scriptstyle n$};
\draw (\y-3,\zz-10) node {$\mathrm{D}^{(2)}_{n+1} (n\geq2)$:};
\draw (\y+0, \zz-9.93)--(\y+1,\zz-9.93);
\draw (\y+0, \zz-10.07)--(\y+1,\zz-10.07);
\draw (\y+0.6,\zz-10.2)--(\y+0.4,\zz-10)--(\y+0.6,\zz-9.8);
\draw (\y+1, \zz-10)--(\y+2,\zz-10);
\draw (\y+2, \zz-10)--(\y+3,\zz-10);
\draw[dotted] (\y+3, \zz-10)--(\y+4,\zz-10);
\draw (\y+4, \zz-10)--(\y+5,\zz-10);
\draw (\y+5, \zz-10)--(\y+6,\zz-10);
\draw (\y+6, \zz-9.93)--(\y+7,\zz-9.93);
\draw (\y+6, \zz-10.07)--(\y+7,\zz-10.07);
\draw (\y+6.4,\zz-9.8)--(\y+6.6,\zz-10)--(\y+6.4,\zz-10.2);
\draw[fill=white] (\y+0,\zz-10)
circle (0.1cm);
\foreach \x in {0,...,6} \draw[fill=black] (\x+\y+1,\zz-10)
circle (0.1cm);
\draw (\y+0,\zz-10.45) node {$\scriptstyle 0$};
\draw (\y+1,\zz-10.45) node {$\scriptstyle 1$};
\draw (\y+2,\zz-10.45) node {$\scriptstyle 2$};
\draw (\y+3,\zz-10.45) node {$\scriptstyle 3$};
\draw (\y+7,\zz-10.45) node {$\scriptstyle n$};
\tikzmath{\y=14;\zz=3.25;}
\draw (-2.05,0) node {$\mathrm{A}^{(1)}_1$:};
\draw (0, 0.07)--(1,0.07);
\draw (0,-0.07)--(1,-0.07);
\draw (0.4,0.2)--(0.2,0)--(0.4,-0.2);
\draw (0.6,0.2)--(0.8,0)--(0.6,-0.2);
\draw[fill=white] (0,0) circle (0.1cm);
\draw[fill=black] (1,0) circle (0.1cm);
\draw (0,-0.45) node {$\scriptstyle 0$};
\draw (1,-0.45) node {$\scriptstyle 1$};
\draw (\y-2.875,0) node {$\mathrm{A}^{(1)}_n (n\geq2)$:};
\draw (\y+0,\zz-4)--(\y+1,\zz-4);
\draw (\y+1, \zz-4)--(\y+2,\zz-4);
\draw[dotted] (\y+2, \zz-4)--(\y+3,\zz-4);
\draw (\y+3, \zz-4)--(\y+4,\zz-4);
\draw (\y+4, \zz-4)--(\y+5,\zz-4);
\draw (\y+0,\zz-4)--(\y+2.5,\zz-3)--(\y+5,\zz-4);
\draw[fill=white] (\y+2.5,\zz-3) circle (0.1cm);
\foreach \x in {0,...,5} \draw[fill=black] (\x+\y,\zz-4) circle (0.1cm);
\draw (\y+2.5,\zz-3.45) node {$\scriptstyle 0$};
\draw (\y+0,\zz-4.45) node {$\scriptstyle 1$};
\draw (\y+1,\zz-4.45) node {$\scriptstyle 2$};
\draw (\y+5,\zz-4.45) node {$\scriptstyle n$};
\tikzmath{\xx=0;}
\draw (\xx-2.05,-2) node {$\mathrm{A}^{(2)}_2$:};
\draw (\xx+0, -1.9)--(\xx+1,-1.9);
\draw (\xx+0,-1.96666666)--(\xx+1,-1.96666666);
\draw (\xx+0,-2.0333333333)--(\xx+1,-2.0333333);
\draw (\xx+0,-2.1)--(\xx+1,-2.1);
\draw (\xx+0.6,-2.2)--(\xx+0.4,-2)--(\xx+0.6,-1.8);
\draw[fill=white] (\xx+0,-2) circle (0.1cm);
\draw[fill=black] (\xx+1,-2) circle (0.1cm);
\draw (\xx+0,-2.45) node {$\scriptstyle 0$};
\draw (\xx+1,-2.45) node {$\scriptstyle 1$};
\tikzmath{\y=14;\zz=12;}
\draw (\y-2.875,\zz-14) node {$\mathrm{A}^{(2)}_{2n} (n\geq2)$:};
\draw (\y+0, \zz-13.93)--(\y+1,\zz-13.93);
\draw (\y+0, \zz-14.07)--(\y+1,\zz-14.07);
\draw (\y+0.6,\zz-13.8)--(\y+0.4,\zz-14)--(\y+0.6,\zz-14.2);
\draw (\y+1, \zz-14)--(\y+2,\zz-14);
\draw (\y+2, \zz-14)--(\y+3,\zz-14);
\draw[dotted] (\y+3, \zz-14)--(\y+4,\zz-14);
\draw (\y+4, \zz-14)--(\y+5,\zz-14);
\draw (\y+5, \zz-14)--(\y+6,\zz-14);
\draw (\y+6, \zz-13.93)--(\y+7,\zz-13.93);
\draw (\y+6, \zz-14.07)--(\y+7,\zz-14.07);
\draw (\y+6.6,\zz-13.8)--(\y+6.4,\zz-14)--(\y+6.6,\zz-14.2);
\draw[fill=white] (\y+0,\zz-14)
circle (0.1cm);
\foreach \x in {0,...,6} \draw[fill=black] (\x+\y+1,\zz-14)
circle (0.1cm);
\draw (\y+0,\zz-14.45) node {$\scriptstyle 0$};
\draw (\y+1,\zz-14.45) node {$\scriptstyle 1$};
\draw (\y+2,\zz-14.45) node {$\scriptstyle 2$};
\draw (\y+3,\zz-14.45) node {$\scriptstyle 3$};
\draw (\y+7,\zz-14.45) node {$\scriptstyle n$};
\tikzmath{\y=14;}
\draw (-3,-4) node {$\mathrm{B}^{(1)}_n (n\geq3)$:};
\draw[fill=black] (0,-4.5)
circle (0.1cm);
\foreach \x in {0,...,5} \draw[fill=black] (\x+1,-4)
circle (0.1cm);
\draw (0,-3.5)--(1,-4)--(0,-4.5);
\draw (1, -4)--(2,-4);
\draw (2, -4)--(3,-4);
\draw[dotted] (3, -4)--(4,-4);
\draw (4, -4)--(5,-4);
\draw (5, -3.93)--(6,-3.93);
\draw (5, -4.07)--(6,-4.07);
\draw (5.4,-3.8)--(5.6,-4)--(5.4,-4.2);
\draw[fill=white] (0,-3.5)
circle (0.1cm);
\draw (-0.5,-3.5) node {$\scriptstyle 0$};
\draw (-0.5,-4.5) node {$\scriptstyle 1$};
\draw (1,-4.45) node {$\scriptstyle 2$};
\draw (2,-4.45) node {$\scriptstyle 3$};
\draw (6,-4.45) node {$\scriptstyle n$};
\draw (\y-3.125,-4) node {$\mathrm{A}^{(2)}_{2n-1} (n\geq3)$:};
\draw[fill=black] (\y+0,-4.5)
circle (0.1cm);
\foreach \x in {0,...,5} \draw[fill=black] (\x+\y+1,-4)
circle (0.1cm);
\draw (\y+0,-3.5)--(\y+1,-4)--(\y+0,-4.5);
\draw (\y+1, -4)--(\y+2,-4);
\draw (\y+2, -4)--(\y+3,-4);
\draw[dotted] (\y+3, -4)--(\y+4,-4);
\draw (\y+4, -4)--(\y+5,-4);
\draw (\y+5, -3.93)--(\y+6,-3.93);
\draw (\y+5, -4.07)--(\y+6,-4.07);
\draw (\y+5.6,-3.8)--(\y+5.4,-4)--(\y+5.6,-4.2);
\draw[fill=white] (\y+0,-3.5)
circle (0.1cm);
\draw (\y-0.5,-3.5) node {$\scriptstyle 0$};
\draw (\y-0.5,-4.5) node {$\scriptstyle 1$};
\draw (\y+1,-4.45) node {$\scriptstyle 2$};
\draw (\y+2,-4.45) node {$\scriptstyle 3$};
\draw (\y+6,-4.45) node {$\scriptstyle n$};
\tikzmath{\y=14;\zz=16.5;}
\draw (-2.05,\zz-24.5) node {$\mathrm{F}^{(1)}_{4}$:};
\draw (0,\zz-24.5)--(2,\zz-24.5);
\draw (2, \zz-24.43)--(3,\zz-24.43);
\draw (2, \zz-24.57)--(3,\zz-24.57);
\draw (2.4,\zz-24.3)--(2.6,\zz-24.5)--(2.4,\zz-24.7);
\draw (3,\zz-24.5)--(4,\zz-24.5);
\draw[fill=white] (0,\zz-24.5)
circle (0.1cm);
\foreach \x in {1,...,4} \draw[fill=black] (\x,\zz-24.5)
circle (0.1cm);
\foreach \x in {0,...,4} 
\draw (\x,\zz-24.95) node {$\scriptstyle \x$};
\draw (\y-1.875,\zz-24.5) node {$\mathrm{E}^{(2)}_{6}$:};
\draw (\y+0,\zz-24.5)--(\y+2,\zz-24.5);
\draw (\y+2, \zz-24.43)--(\y+3,\zz-24.43);
\draw (\y+2, \zz-24.57)--(\y+3,\zz-24.57);
\draw (\y+2.6,\zz-24.3)--(\y+2.4,\zz-24.5)--(\y+2.6,\zz-24.7);
\draw (\y+3,\zz-24.5)--(\y+4,\zz-24.5);
\draw[fill=white] (\y+0,\zz-24.5)
circle (0.1cm);
\foreach \x in {1,...,4} \draw[fill=black] (\x+\y,\zz-24.5)
circle (0.1cm);
\foreach \x in {0,...,4} 
\draw (\x+\y,\zz-24.95) node {$\scriptstyle \x$};
\tikzmath{\y=14;}
\tikzmath{\zz=18.5;}
\draw (-2.05,\zz-28.5) node {$\mathrm{G}^{(1)}_2$:};
\draw (0, \zz-28.5)--(1,\zz-28.5);
\draw (1, \zz-28.4)--(2,\zz-28.4);
\draw (1, \zz-28.5)--(2,\zz-28.5);
\draw (1, \zz-28.6)--(2,\zz-28.6);
\draw (1.4,\zz-28.3)--(1.6,\zz-28.5)--(1.4,\zz-28.7);
\draw[fill=white] (0,\zz-28.5) circle (0.1cm);
\draw[fill=black] (1,\zz-28.5) circle (0.1cm);
\draw[fill=black] (2,\zz-28.5) circle (0.1cm);
\draw (0,\zz-28.95) node {$\scriptstyle 0$};
\draw (1,\zz-28.95) node {$\scriptstyle 1$};
\draw (2,\zz-28.95) node {$\scriptstyle 2$};
\draw (\y-1.9,\zz-28.5) node {$\mathrm{D}^{(3)}_4$:};
\draw (\y+0, \zz-28.5)--(\y+1,\zz-28.5);
\draw (\y+1, \zz-28.4)--(\y+2,\zz-28.4);
\draw (\y+1, \zz-28.5)--(\y+2,\zz-28.5);
\draw (\y+1, \zz-28.6)--(\y+2,\zz-28.6);
\draw (\y+1.6,\zz-28.3)--(\y+1.4,\zz-28.5)--(\y+1.6,\zz-28.7);
\draw[fill=white] (\y+0,\zz-28.5) circle (0.1cm);
\draw[fill=black] (\y+1,\zz-28.5) circle (0.1cm);
\draw[fill=black] (\y+2,\zz-28.5) circle (0.1cm);
\draw (\y+0,\zz-28.95) node {$\scriptstyle 0$};
\draw (\y+1,\zz-28.95) node {$\scriptstyle 1$};
\draw (\y+2,\zz-28.95) node {$\scriptstyle 2$};
\draw (-3,-12) node {$\mathrm{D}^{(1)}_{n} (n\geq4)$:};
\draw[fill=black] (6,-11.5)
circle (0.1cm);
\draw[fill=black] (6,-12.5)
circle (0.1cm);
\draw[fill=black] (0,-12.5)
circle (0.1cm);
\foreach \x in {0,...,4} \draw[fill=black] (\x+1,-12)
circle (0.1cm);
\draw (0,-11.5)--(1,-12)--(0,-12.5);
\draw (1, -12)--(2,-12);
\draw (2, -12)--(3,-12);
\draw[dotted] (3, -12)--(4,-12);
\draw (4, -12)--(5,-12);
\draw (5,-12)--(6,-11.5);
\draw (5,-12)--(6,-12.5);
\draw[fill=white] (0,-11.5)
circle (0.1cm);
\draw (-0.5,-11.5) node {$\scriptstyle 0$};
\draw (-0.5,-12.5) node {$\scriptstyle 1$};
\draw (1,-12.45) node {$\scriptstyle 2$};
\draw (2,-12.45) node {$\scriptstyle 3$};
\draw (6.75,-11.5) node {$\scriptstyle n-1$};
\draw (6.5,-12.5) node {$\scriptstyle n$};
\draw (-3,-14.5) node {$\mathrm{E}^{(1)}_{6}$:};
\draw (0,-14)--(4,-14);
\draw (2,-14)--(2,-16);
\foreach \x in {0,...,4} \draw[fill=black] (\x,-14)
circle (0.1cm);
\draw[fill=black] (2,-15)
circle (0.1cm);
\draw[fill=white] (2,-16)
circle (0.1cm);
\draw (0,-13.65) node {$\scriptstyle 1$};
\draw (1,-13.65) node {$\scriptstyle 2$};
\draw (2,-13.65) node {$\scriptstyle 3$};
\draw (2.3,-15) node {$\scriptstyle 4$};
\draw (2.3,-16) node {$\scriptstyle 0$};
\draw (3,-13.65) node {$\scriptstyle 5$};
\draw (4,-13.65) node {$\scriptstyle 6$};
\draw (-3,-17.5) node {$\mathrm{E}^{(1)}_{7}$:};
\draw (0,-17.5)--(6,-17.5);
\draw (3,-17.5)--(3,-18.5);
\foreach \x in {1,...,6} \draw[fill=black] (\x-1,-17.5)
circle (0.1cm);
\draw[fill=black] (3,-18.5)
circle (0.1cm);
\draw[fill=white] (6,-17.5)
circle (0.1cm);
\draw (0,-17.15) node {$\scriptstyle 1$};
\draw (1,-17.15) node {$\scriptstyle 2$};
\draw (2,-17.15) node {$\scriptstyle 3$};
\draw (3.3,-18.5) node {$\scriptstyle 5$};
\draw (3,-17.15) node {$\scriptstyle 4$};
\draw (4,-17.15) node {$\scriptstyle 6$};
\draw (5,-17.15) node {$\scriptstyle 7$};
\draw (6,-17.15) node {$\scriptstyle 0$};
\draw (-3,-20) node {$\mathrm{E}^{(1)}_{8}$:};
\draw (0,-20)--(7,-20);
\draw (5,-20)--(5,-21);
\foreach \x in {1,...,7} \draw[fill=black] (\x,-20)
circle (0.1cm);
\draw[fill=black] (5,-21)
circle (0.1cm);
\draw[fill=white] (0,-20)
circle (0.1cm);
\draw (0,-19.65) node {$\scriptstyle 0$};
\draw (1,-19.65) node {$\scriptstyle 1$};
\draw (2,-19.65) node {$\scriptstyle 2$};
\draw (5.3,-21) node {$\scriptstyle 6$};
\draw (3,-19.65) node {$\scriptstyle 3$};
\draw (4,-19.65) node {$\scriptstyle 4$};
\draw (5,-19.65) node {$\scriptstyle 5$};
\draw (6,-19.65) node {$\scriptstyle 7$};
\draw (7,-19.65) node {$\scriptstyle 8$};
\end{tikzpicture}
\caption{The Dynkin diagrams of the affine Lie algebras with a choice of labelling of simple roots.}
\label{fig:affdyn}
\end{figure}

We note that deleting the node labelled 0 in any affine Dynkin diagram in Figure~\ref{fig:affdyn} yields one of the Dynkin diagrams of a simple Lie algebra $\mathfrak{g}$ in Figure~\ref{fig:simdyn}. 
We may hence think of $\mathfrak{g}$ as the underlying simple Lie algebra of $\widehat{\mathfrak{g}}$. 
The Cartan matrix $A$ associated to $\widehat{\mathfrak{g}}$, which we call a generalised Cartan matrix of affine type, is an $(n+1)\times(n+1)$ matrix with entries determined as follows. 
We apply the same rules used for the Dynkin diagrams of the simple Lie algebras, with the following additional rules.
If vertices $i$ and $j$ are joined by a double edge with two arrows pointing away from $i$ and $j$, then $a_{ij}=a_{ji}=-2$. 
If a quadruple edge connects $i$ and $j$ with arrow pointing towards $j$, then $a_{ij}=-1$ and $a_{ji}=-4$.
Demonstrating this via example, the generalised Cartan matrix associated with the affine Lie algebra $\aaa_3^{(1)}$ is given by
\[
\begin{bmatrix}
2&-1&0&-1\\
-1&2&-1&0\\
0&-1&2&-1\\
-1&0&-1&2
\end{bmatrix}.
\]
Generalised Cartan matrices of affine type have corank 1.
This implies the existence of unique vectors $a=(a_0,a_1,\dots,a_n)^T$ and $b=(a_0^{\vee},a_1^{\vee},\dots,a_n^{\vee})$, with $\gcd(a_0,a_1,\dots,a_n)=1$ and $\gcd(a^{\vee}_0,a_1^{\vee},\dots,a^{\vee}_n)=1$, such that $Aa=0$ and $bA=0$ respectively \cite[p.~386--388]{carter}. 
For $i=0,\dots,n$ we call the $a_i$ and $a_i^{\vee}$ the marks and comarks respectively. 
From a generalised Cartan matrix $A$, we define an affine Lie algebra using Serre's theorem analogously as for the simple Lie algebras. 
The set of generators consists of $e_i$, $f_i$ and $h_i$, where now $i=0,\dots,n$. 
These generators, under the same Serre relations in Theorem~\ref{serre}, generate $\widehat{\mathfrak{g}}$ and define its Lie bracket.

Like the simple Lie algebras, affine Lie algebras have underlying root systems which are structurally similar. 
Affine root systems have an infinite number of roots. 
Their Weyl group $\mathcal{W}$ has the structure of a semi-direct product $\mathcal{W}_0\ltimes\mathcal{T}$, where $\mathcal{W}_0$ is the Weyl group of the underlying simple Lie algebra $\mathfrak{g}$ of $\widehat{\mathfrak{g}}$, and $\mathcal{T}$ is a lattice of translations \cite[Proposition 6.5]{Kac}.
The simple roots of $\mathfrak{g}$ appear in the set of simple roots of $\widehat{\mathfrak{g}}$, together with an additional root $\alpha_0$ corresponding to the $0$th node of the Dynkin diagram of $\widehat{\mathfrak{g}}$. 
Roots are classified as real or imaginary. 
A root $\alpha$ is real if there exists $w\in\mathcal{W}$ such that $w(\alpha)$ is a simple root~\cite[p.~59]{Kac}. 
An imaginary root is a root that is not real. 
We will use $\Phi_{\RE}$ and $\Phi_{\IM}$ to denote the set of real and imaginary roots of an affine root system respectively. 
Explicitly, $\Phi_{\IM}=\{n\delta:n\in\z\setminus\{0\}\}$ where 
\begin{equation}
\label{imroot}
\delta=\sum_{i=0}^{n}a_i\alpha_i.
\end{equation}
The Cartan decomposition in \eqref{cardec} is analogous for affine Lie algebras, and the multiplicities of both the real and imaginary roots are finite. 
For real roots $\alpha\in\Phi_{\RE}$, $\mult(\alpha)=1$. 
For imaginary roots, these multiplicities depend on the type of affine Lie algebra $\widehat{\mathfrak{g}}$ associated with the affine root system. 
For details, see e.g., \cite[Chapters 7--8]{Kac}.

\section{The representation theory of affine Lie algebras}\label{repLie}

The affine Lie algebras of types $\mathrm{A}_{2n}^{(2)}$, $\mathrm{C}_{n}^{(1)}$ and $\mathrm{D}_{n+1}^{(2)}$ are of primary interest in this thesis. 
Their representation theory is deeply connected with the Rogers--Ramanujan and Andrews--Gordon--Bressoud identities explored in Chapter~\ref{Chap:partitions}. 
The main topic of this thesis, the CMPP conjecture, further connects this representation theory to partition identities, see Chapter~\ref{Chap:CMPP}. 
To describe these connections, we must give a brief exposition of the representation theory of affine Lie algebras. 

Let $V$ be a $\widehat{\mathfrak{g}}$-module. 
For this thesis, we concentrate on $\widehat{\mathfrak{g}}$-modules which admit a decomposition 
\begin{equation}
\label{weightdecomp}
V=\bigoplus_{\lambda\in\widehat{\mathfrak{h}}^{*}}V_{\lambda}
\end{equation}
by weight spaces $V_{\lambda}=\{v\in V:h(v)=\langle\lambda,h\rangle v\hspace{0.5em}\text{for all}\hspace{0.5em} h\in\widehat{\mathfrak{h}}\}$ where $\langle\cdot,\cdot\rangle$ is the natural pairing between $\widehat{\mathfrak{h}}$ and $\widehat{\mathfrak{h}}^{*}$. 
These modules are called $\widehat{\mathfrak{h}}$-diagonalisable \cite[p.~33]{Kac}. 
We define the level of $\Lambda\in\widehat{\mathfrak{h}}^{*}$ by
\[\lev(\Lambda)=\sum_{i=0}^na_i^{\vee}\langle\Lambda, \alpha_i^{\vee}\rangle.\] 
We also need the set of dominant integral weights $P_{+}$ given by 
\[
P_{+}=\bigg\{\sum_{i=0}^nb_i\Lambda_i:b_i\in\z_{\geq0}\bigg\},
\]
where the $\Lambda_i$ are the fundamental weights satisfying $\langle\Lambda_i,\alpha_j^{\vee}\rangle=\delta_{ij}$. 
For $\Lambda\in P_+$, $\lev(\Lambda)$ is a non-negative integer.
Our interest is in a particular class of representations known as integrable highest weight modules or standard modules. 
These modules are $\widehat{\mathfrak{h}}$-diagonalisable and indexed by dominant integral weights. 
We let $L(\Lambda)$ denote the (unique) standard module of highest weight $\Lambda\in P_+$. 
Its level is the corresponding level of the dominant integrable weight $\Lambda$. 
Notice that the level of the fundamental weight $\Lambda_i$ is the comark $a_i^{\vee}$.
The deeper details of how these modules arise are beyond the scope of the thesis; see, e.g., \cite[Chapter 9]{Kac}. 

The normalised characters of standard modules are defined as follows. 
Let $L(\Lambda)$ be the standard module of highest weight $\Lambda=k_0\Lambda_0+\dots+k_n\Lambda_n\in P_+$. 
The normalised {character} of $L(\Lambda)$, denoted by $\chi_{\Lambda}$, is given by
\[\chi_{\Lambda}=e^{-\Lambda}\ch(L(\Lambda))=e^{-\Lambda}\sum_{\mu\in\widehat{\mathfrak{h}}^*}\dim(L(\Lambda)_{\mu})e^{\mu}\in\z[[e^{-\alpha_0},\dots,e^{-\alpha_n}]]
\]
where $e^{\mu}$ is a formal exponential of $\mu$ and $\dim(L(\Lambda)_{\mu})$ is the dimension of the weight space $L(\Lambda)_{\mu}$ appearing in \eqref{weightdecomp}. 
Due to Weyl and Kac \cite[Theorem~10.4]{Kac}, we have the following combinatorial closed-form expression for $\chi_{\Lambda}$ in terms of the Weyl group of a classical (or affine) Lie algebra $\mathfrak{g}$ and its positive roots. 
We remark that the classical case is due to Weyl and the affine case is due to Kac.

\begin{theorem}[Weyl--Kac]
Suppose $\mathfrak{g}$ is a classical (or affine) Lie algebra. 
Let $L(\Lambda)$ denote an irreducible highest weight module (or a standard module) of highest weight $\Lambda\in P_+$. 
Then
\begin{equation}
\label{WeylKac}
\chi_{\Lambda}=\frac{\sum_{w\in \mathcal{W}}\sgn(w)e^{w(\Lambda+\rho)-\rho}}{\prod_{\alpha\in\Phi_{+}}(1-e^{-\alpha})^{\mult(\alpha)}},
\end{equation}
where $\mathcal{W}$ is the Weyl group of $\mathfrak{g}$, $\rho=\frac{1}{2}\sum_{\alpha\in\Phi_{+}}\alpha$ in the classical case, $\rho=\sum_{i=0}^n\Lambda_i$ in the affine case, and the product is taken over the positive roots in the root system of $\mathfrak{g}$ with multiplicity $\mult(\alpha)$.
\end{theorem}

When studying the relationship between $\chi_{\Lambda}$ and partition identities, it is useful to map the set of independent variables $\{e^{-\alpha_i}:0\leq i\leq n\}$ to a smaller set of independent variables $\{X_0,\dots,X_k\}$, $0\leq k<n$. 
We call a homomorphism $\phi:\z[[e^{-\alpha_0},\dots,e^{-\alpha_n}]]\to\z[[X_0,\dots,X_k]],\;0\leq k< n$ a specialisation of $\chi_{\Lambda}$. 
One specialisation we will frequently use is the principal specialisation $\phi_{1}:\z[[e^{-\alpha_0},\dots,e^{-\alpha_n}]]\to\z[[q]]$ given by $\phi_1(e^{-\alpha_i})=q,\;0\leq i\leq n$.
This reduces $\chi_{\Lambda}$ to a formal power series in $q$. 
Lepowsky's numerator formula \cite{lep82} leads to the following explicit expression for $\phi_1(\chi_{\Lambda})$:
\begin{equation}
\label{prinlep}
\phi_1(\chi_{\Lambda})=\prod_{\alpha\in\Phi_{+}^{\vee}}\bigg(\frac{1-q^{\langle\Lambda+\rho,\alpha\rangle}}{1-q^{\langle\rho,\alpha\rangle}}\bigg)^{\mult(\alpha)}.
\end{equation}
Here, $\Phi_{+}^{\vee}$ is the set of positive roots of the root system of the affine Lie algebra dual to $\widehat{\mathfrak{g}}$. 
By parametrising $\Lambda$, one can make \eqref{prinlep} explicit for any chosen affine Lie algebra $\widehat{\mathfrak{g}}$. 
For later reference, we state the explicit expressions for the principally specialised character of $L(\Lambda)$, where $\Lambda\in P_{+}$, for $\mathfrak{g}$ of types $\mathrm{A}_{n-1}^{(1)},\mathrm{A}_{2n}^{(2)},\mathrm{C}_n^{(1)},$ and $\mathrm{D}_{n+1}^{(2)}$. 
We choose $\mathrm{A}_{n-1}^{(1)}$ over $\mathrm{A}_n^{(1)}$ as its resulting character formula is notationally simpler. 
Define the modified theta function $\theta(a,q)=(a,q/a;q)_{\infty}$ with the notation $\theta(a_1,\dots,a_r;q):=\theta(a_1;q)\theta(a_2;q)\cdots\theta(a_r;q)$. 
If $\mathfrak{g}$ is of type $\mathrm{A}_{n-1}^{(1)}$, let $\lambda=(\lambda_1,\dots,\lambda_{n})$ be a partition such that $\lambda_1-\lambda_{n}\leq k$, and parametrise $\Lambda$ by~\cite[Equation 1.4]{oleA2}
\begin{equation*}
\Lambda=(k-\lambda_1+\lambda_{n})\Lambda_0+(\lambda_1-\lambda_2)\Lambda_1+\dots+(\lambda_{n-1}-\lambda_{n})\Lambda_{n-1},
\end{equation*}
with $\lev(\Lambda)=k$. We remark that shifting all parts $\lambda_i$ above by a constant produces the same parametrisation. 
Hence, without loss of generality, one may assume that $\lambda_n=0$. 
Then we have~\cite[Equation 1.5]{oleA2}
\begin{equation}
\label{prinA1n}
\phi_1(\chi_{\Lambda})=\frac{(q^{k+n};q^{k+n})^{n-1}_{\infty}(q^{n};q^{n})_{\infty}}{(q;q)^{n}_{\infty}}\prod_{1\leq i<j\leq n}\theta(q^{\lambda_i-\lambda_j+j-i};q^{k+n}).
\end{equation}
For type $\mathrm{C}_{n}^{(1)}$, let $k$ be a non-negative integer, $n\geq1$ an integer and $\lambda=(\lambda_1,\dots,\lambda_n)$ a partition such that $\lambda_1\leq k$. 
Parametrise $\Lambda$ by~\cite[Equation 3.18]{GOW16}
\[
\Lambda=(k-\lambda_1)\Lambda_0+(\lambda_1-\lambda_2)\Lambda_1+\dots+(\lambda_{n-1}-\lambda_n)\Lambda_{n-1}+\lambda_n\Lambda_n,
\]
where $\lev(\Lambda)=k$. Then the principal specialisation of $\chi_{\Lambda}$ is given by~\cite[Equation 3.19]{GOW16}
\begin{align}
\label{prinCn1}
\phi_1(\chi_{\Lambda})&=\frac{(q^{k+n+1};q^{2k+2n+2})_{\infty}(q^{2k+2n+2};q^{2k+2n+2})^{n}_{\infty}}{(q;q^2)_{\infty}(q;q)^{n}_{\infty}}\\[2mm]
&\quad\times\prod_{i=1}^n\theta(q^{\lambda_i+n-i+1};q^{k+n+1})\prod_{1\leq i<j\leq n}\theta(q^{\lambda_i-\lambda_j-i+j},q^{\lambda_i+\lambda_j+2n-i-j+2};q^{2k+2n+2}).\nonumber
\end{align}
For type $\mathrm{A}_{2n}^{(2)}$, let $k\geq0$ be an integer or half-integer, $n\geq1$ an integer and $\lambda=(\lambda_1,\dots,\lambda_n)$ a partition such that $\lambda_1\leq\lfloor k\rfloor$ \cite[p.~31]{KRTW}. 
Parametrise $\Lambda$ by
\begin{equation}
\label{para2}
\Lambda=2(k-\lambda_1)\Lambda_0+(\lambda_1-\lambda_2)\Lambda_1+\dots+(\lambda_{n-1}-\lambda_n)\Lambda_{n-1}+\lambda_n\Lambda_n.
\end{equation}
Here, $\lev(\Lambda)=2k$. Then, according to~\cite[p.~32]{KRTW},
\begin{align}
\label{prinA2n2}
\phi_1(\chi_{\Lambda})&=\frac{(q^{2n+1};q^{4n+2})_{\infty}(q^{2k+2n+1};q^{2k+2n+1})^{n}_{\infty}}{(q;q^2)_{\infty}(q;q)^{n}_{\infty}}\\[2mm]
&\quad\times\prod_{i=1}^n\theta(q^{\lambda_i+n-i+1};q^{2k+2n+1})\theta(q^{2k-2\lambda_i+2i-1};q^{4k+4n+2})\nonumber\\[2mm]
&\quad\times\prod_{1\leq i<j\leq n}\theta(q^{\lambda_i-\lambda_j-i+j},q^{\lambda_i+\lambda_j+2n-i-j+2};q^{2k+2n+1}).\nonumber
\end{align}
For the final type $\mathrm{D}_{n+1}^{(2)}$, we will require half-partitions to describe $\phi_1(\chi_{\Lambda})$. 
A half-partition is a partition $(\lambda_1,\dots,\lambda_n)$ where for each $i=1,\dots,n$, $\lambda_i-\frac{1}{2}$ is a non-negative integer~\cite[p.~33]{KRTW}. 
Now, let $k\geq0$ be an integer or half-integer, $n\geq2$ an integer and $\lambda=(\lambda_1,\dots,\lambda_n)$ be a partition or half-partition such that $\lambda_1\leq k$~\cite[p.~33]{KRTW}. 
Parametrise $\Lambda$ by
\begin{equation}
\label{para3}
\Lambda=2(k-\lambda_1)\Lambda_0+(\lambda_1-\lambda_2)\Lambda_1+\dots+(\lambda_{n-1}-\lambda_n)\Lambda_{n-1}+2\lambda_n\Lambda_n,
\end{equation}
where $\lev(\Lambda)=2k$. Then the expression for $\phi_1(\chi_{\Lambda})$ is~\cite[p.~34]{KRTW}
\begin{align}
\label{prinDn+1}
\phi_1(\chi_{\Lambda})&=\frac{(q^{2k+2n};q^{2k+2n})^n_{\infty}}{(q;q^2)_{\infty}(q;q)^n_{\infty}}\prod_{i=1}^n\theta(q^{2\lambda_i+2n-2i+1};q^{2k+2n})\\[2mm]
&\quad\times\prod_{1\leq i<j\leq n}\theta(q^{\lambda_i-\lambda_j-i+j},q^{\lambda_i+\lambda_j+2n-i-j+1};q^{2k+2n}).\nonumber
\end{align}

Another important specialisation of $\chi_{\Lambda}$ that we will encounter in Chapter~\ref{Chap:CMPP} is the minus one specialisation for types $\mathrm{A}_{2n}^{(2)}$ and $\mathrm{D}_{n+1}^{(2)}$.
To this end, we define the minus one specialised character $\chi_{\Lambda}^{-}$ for $\mathrm{A}_{2n}^{(2)}$ and $\mathrm{D}_{n+1}^{(2)}$ respectively by
\begin{equation}\label{chiminusA}
\chi_{\Lambda}^{-}=\chi_{\Lambda}\mid_{e^{-\alpha_0}~\mapsto-1}
\end{equation}
and
\begin{equation}\label{chiminusD}
\chi_{\Lambda}^{-}=\chi_{\Lambda}\mid_{e^{-\alpha_0},~e^{-\alpha_n}~\mapsto-1}.
\end{equation}
An important property of $\chi^{-}_{\Lambda}$ for type $\mathrm{A}_{2n}^{(2)}$ is that it vanishes when $\lev(\Lambda)$ is odd. To prove this, we first require the following explicit formula for $\chi_{\Lambda}$ of the $\mathrm{A}_{2n}^{(2)}$ standard module $L(\Lambda)$, which originates from \cite[Lemma~2.2]{BW15}. 
Let $k$ be a non-negative integer or half-integer, and let $\lambda=(\lambda_1,\dots,\lambda_n)$ be a partition such that $\lambda_1\leq\lfloor k\rfloor$.
Let $\kappa=2k+2n+1$ and parametrise $\Lambda$ using~\eqref{para2}. 
This means that $\lev(\Lambda)=2k$. 
Define $q=e^{-2\alpha_0-\dots-2\alpha_{n-1}-\alpha_n}$, $y_i=-e^{-\alpha_0-\dots-\alpha_n-\alpha_i-\dots-\alpha_{n-1}}$ for $1\leq i\leq n$ and $y=(y_1,\dots,y_n)$. 
Then
\begin{equation}\label{BWfullcharA}
\chi_{\Lambda}=\frac{1}{D_y(q)} \sum_{r\in\mathbb{Z}^n} 
\det_{1\leq i,j\leq n} \bigg( (-1)^{\kappa r_i}
q^{\kappa\binom{r_i}{2}} y_i^{\kappa r_i+\lambda_i+n} 
\Big( (y_iq^{r_i})^{j-n-1-\lambda_j}
-(y_iq^{r_i-1})^{n-j+1+\lambda_j}\Big)\bigg),
\end{equation}
where
\[
D_y(q):=(q;q)_{\infty}^n
\prod_{i=1}^n \theta(-y_i;q)\theta(y_i^2/q;q^2)
\prod_{1\leq i<j\leq n} y_j\;\theta(y_i/y_j,y_iy_j/q;q).
\]
We will now proceed with the proof. 
Let $k$ be a half-integer so that $\lev(\Lambda)$ is odd. 
Denote by $a_{ij}$ the entry in the $i$th row and $j$th column of the determinant in the summand of \eqref{BWfullcharA}. 
Then
\[
a_{1j}=q^{\kappa\binom{r_1}{2}} y_1^{\kappa r_1+\lambda_1+n} 
\Big( (y_1q^{r_1})^{j-n-1-\lambda_j}-(y_1q^{r_1-1})^{n-j+1+\lambda_j}\Big).
\]
Replacing $r_1\mapsto-r_1-1$, we obtain 
\[
a_{1j}|_{r_1\mapsto -r_1-1}=-q^{\kappa\binom{r_1}{2}} y_1^{\kappa r_1+\lambda_1+n} 
u^{(2r_1+1)\kappa}
\Big( (u^2 y_1q^{r_1})^{j-n-1-\lambda_j}-
(u^2y_1q^{r_1-1})^{n-j+1+\lambda_j}\Big)
\]
where $u:=q/y_1$. 
Since $e^{-\alpha_0}\mapsto-1$, we have that $u=1$ and
\[
a_{1j}|_{r_1\mapsto -r_1-1}=-q^{\kappa\binom{r_1}{2}} y_1^{\kappa r_1+\lambda_1+n} 
\Big( (y_1q^{r_1})^{j-n-1-\lambda_j}-
(y_1q^{r_1-1})^{n-j+1+\lambda_j}\Big)=-a_{1j}.
\]
Summing over all $r_1\in\z$, the determinant terms in the summand cancel pairwise and so the summand vanishes. 
This implies that $\chi^{-}_{\Lambda}=0$ as required. For type $\mathrm{D}_{n+1}^{(2)}$, $\chi^{-}_{\Lambda}$ has a similar vanishing property. In this case, $\chi^{-}_{\Lambda}$ vanishes when $\lev(\Lambda)$ is odd and when $\lambda$ is a half-partition in the parametrisation of $\Lambda$ (which is given by \eqref{para3}). The proof here is analogous to the $\mathrm{A}_{2n}^{(2)}$ case, and hence we omit it. 

The principal specialisation is not the only specialisation that yields interesting infinite products related to partitions. 
In the remainder of this section we will introduce two non-standard specialisations of $\chi_{\Lambda}$ for later use in Chapter~\ref{Chap:CMPP} due to \cite{GOW16}.
These consist of one for type $\mathrm{A}_{2n}^{(2)}$ and one for type $\mathrm{D}_{n+1}^{(2)}$.
There are many other useful non-standard specialisations beyond these two which are outside the scope of this thesis (see e.g.,~\cite{RW21}). 
The two non-standard specialisations of $\chi_{\Lambda}$ needed for this thesis are defined as follows. 
For type $\mathrm{A}_{2n}^{(2)}$ let $\phi_{\aaa}$ be the map from $\z[[e^{-\alpha_0},\dots,e^{-\alpha_n}]]$ to $\z[[q]]$ given by
\[
\phi_{\aaa}(e^{-\alpha_i})=\begin{cases}
	q&\text{if $1\leq i\leq n$,}\\
		-1 &\text{if $i=0$.}
		\end{cases}
\]
Let $k$, $n$ and $\lambda$ be as defined for \eqref{prinA2n2}, and parametrise $\Lambda$ using \eqref{para2}. 
Then the $\phi_{\aaa}$ specialisation of $\chi_{\Lambda}$ is~\cite[p.~31]{KRTW}
\begin{align}
\label{phiA}
\phi_{\mathrm{A}}(\chi_{\Lambda})&=\frac{(q^{2k+2n+1};q^{2k+2n+1})^{n}_{\infty}}{(q;q)^{n}_{\infty}}\prod_{i=1}^n\theta(q^{\lambda_i+n-i+1};q^{2k+2n+1})\nonumber\\[2mm]
&\quad\times\prod_{1\leq i<j\leq n}\theta(q^{\lambda_i-\lambda_j-i+j},q^{\lambda_i+\lambda_j+2n-i-j+2};q^{2k+2n+1}),
\end{align}
if $k$ is an integer, and $\phi_{\aaa}(\chi_{\Lambda})=0$ if $k$ is a half-integer.
For type $\mathrm{D}_{n+1}^{(2)}$, let $\phi_{\dd}:\z[[e^{-\alpha_0},\dots,e^{-\alpha_n}]]\to\z[[q]]$ be the map 
\[
\phi_{\dd}(e^{-\alpha_i})=\begin{cases}
	q&\text{if $1\leq i\leq n-1$,}\\
		-1 &\text{if $i=0$ or $n$.}
		\end{cases}
\]
Take $k$, $n$ and $\lambda$ as defined for \eqref{prinDn+1}, and parametrise $\Lambda$ using \eqref{para3}. Then we have~\cite[p.~33]{KRTW}
\begin{equation}
\label{phiD}
\phi_{\mathrm{D}}(\chi_{\Lambda})=\frac{(q^{2k+2n};q^{2k+2n})^n_{\infty}}{(q^2;q^2)_{\infty}(q;q)^{n-1}_{\infty}}\prod_{1\leq i<j\leq n}\theta(q^{\lambda_i-\lambda_j-i+j},q^{\lambda_i+\lambda_j+2n-i-j+1};q^{2k+2n})
\end{equation}
if $k$ is an integer and $\lambda$ is a partition, and $\phi_{\dd}(\chi_{\Lambda})=0$ if $k$ is a half-integer or $\lambda$ is a half-partition. 
We remark that the two specialisations above follow from $\chi^{-}_{\Lambda}$ by sending $e^{-\alpha_i}\mapsto q$ where $1\leq i\leq n$ for type $\mathrm{A}_{2n}^{(2)}$ and $1\leq i\leq n-1$ for type $\mathrm{D}_{n+1}^{(2)}$.

\section{Partition identities and representation theory}\label{Lieiden}

There is a rich interplay between partition identities of Rogers--Ramanujan type and the study of bases of standard modules, or important subspaces thereof. 
On the one hand, many new partition identities of Rogers--Ramanujan type have been discovered by studying standard modules and their subspaces.
Their bases are typically constructed, at least conjecturally, using basis vectors indexed by partitions subject to restrictions. 
Linear independence combined with \eqref{prinlep} then implies a Rogers--Ramanujan type partition identity for the restricted partitions involved.
Important examples are the level-$3$ standard modules of $\mathrm{A}_1^{(1)}$, for which the above procedure led to a Lie-theoretic proof of the Rogers--Ramanujan identities \cite{LW82}. 
Capparelli's \cite{cap93} and Nandi's \cite{nandiphd} partition identities, initially posed as conjectures, are two further examples.
On the other hand, known partition identities of Rogers--Ramanujan type are instrumental in proving the linear independence of conjectural bases.
The key example here is the first proof of the linear independence of conjectural bases for level-$k$ standard modules of $\mathrm{A}_1^{(1)}$ by Meurman and Primc, using the Andrews--Gordon--Bressoud identities \cite{MP87}.
In this section, we describe some of the above developments in greater detail, focusing on the partition-theoretic part of the relationship. 
We avoid discussing the intricacies of the representation theory involved, instead briefly summarising the overarching representation-theoretic techniques used. 
In many results from these papers, the principally specialised character of $\Lambda$ appears normalised by the principally specialised character of $\Lambda_0$. 
For brevity, we introduce the notion of the principal character of a standard module $L(\Lambda)$,
\[
\pr(\chi_{\Lambda}):=\frac{\phi_1(\chi_{\Lambda})}{\phi_1(\chi_{\Lambda_0})}.
\] 
The first paper to relate the Rogers--Ramanujan identities to affine Lie algebras was by Lepowsky and Milne \cite{LM78}. 
They considered the product sides of \eqref{rr1} and \eqref{rr2} in relation to the Weyl--Kac character formula \eqref{WeylKac}, using the Lepowsky numerator formula for $\mathrm{A}_1^{(1)}$. 
Their main result was that the product sides of the Rogers--Ramanujan identities are precisely the principal characters for the level-$3$ standard modules $L(3\Lambda_0)$ and $L(2\Lambda_0+\Lambda_1)$ of $\mathrm{A}_1^{(1)}$, where
\[
\phi_1(\chi_{\Lambda_0})=\frac{1}{(q;q^2)_{\infty}}.
\]
This may be stated as follows.

\begin{theorem}[\!\cite{LM78}, Theorem 1.11,~p.~19]
\label{LM78thm1}
For $\Lambda=2\Lambda_0+\Lambda_1$ and $3\Lambda_0$, it holds that
\begin{align*}
\frac{1}{(q,q^4;q^5)_{\infty}}&=\pr(\chi_{2\Lambda_0+\Lambda_1}),
\intertext{and}
\frac{1}{(q^2,q^3;q^5)_{\infty}}&=\pr(\chi_{3\Lambda_0}).
\end{align*}
\end{theorem}

These results can be seen via short manipulations of the infinite $q$-shifted factorials appearing in \eqref{prinA1n} for $n=2$ and $k=3$. 
Indeed, we have 
\begin{align*}
\pr(\chi_{2\Lambda_0+\Lambda_1})&=\frac{(q;q^2)_{\infty}(q^2;q^2)_{\infty}(q^2,q^3,q^5;q^5)_{\infty}}{(q;q)^2_{\infty}}=\frac{1}{(q,q^4;q^5)_{\infty}}
\intertext{and}
\pr(\chi_{3\Lambda_0})&=\frac{(q;q^2)_{\infty}(q^2;q^2)_{\infty}(q,q^4,q^5;q^5)_{\infty}}{(q;q)^2_{\infty}}=\frac{1}{(q^2,q^3;q^5)_{\infty}}.
\end{align*}
The families of Andrews--Gordon--Bressoud identities in \eqref{ag} and \eqref{ab} are also connected with principal characters of standard modules of $\mathrm{A}_1^{(1)}$.

\begin{theorem}[\!\cite{LM78}, Theorem~5.16]
For the level-$k$ standard module $L(i\Lambda_0+(k-i)\Lambda_1)$ where $0\leq i\leq k$, 
\begin{equation}\label{Eq_LM78}
\frac{(q^{i+1},q^{k-i+1},q^{k+2};q^{k+2})_{\infty}}{(q;q)_{\infty}}=\pr(\chi_{i\Lambda_0+(k-i)\Lambda_1}).
\end{equation}
\end{theorem}
 
We may also derive this from \eqref{prinA1n} as
\[
\pr(\chi_{i\Lambda_0+(k-i)\Lambda_1})=\frac{(q;q^{2})_{\infty}(q^{2};q^{2})_{\infty}(q^{i+1},q^{k-i+1},q^{k+2};q^{k+2})_{\infty}}{(q;q)^2_{\infty}}=\frac{(q^{i+1},q^{k-i+1},q^{k+2};q^{k+2})_{\infty}}{(q;q)_{\infty}}.
\]
By replacing $k\mapsto2k+1$ or $k\mapsto2k$ in the above product, we obtain the product sides of identities of Andrews--Gordon \eqref{ag} and Andrews--Bressoud \eqref{ab} respectively. 
Lepowsky and Milne also studied standard modules of $\mathrm{A}_2^{(2)}$ using the Lepowsky numerator formula. 
They found analogous statements to Theorem~\ref{LM78thm1} for twenty-one Rogers--Ramanujan type identities from Slater's list \cite{slater52}. 
The details for all twenty-one identities are tabulated in \cite[Table 1]{LM78}.

At the time, Lepowsky and Milne remarked they ``do not have a Lie algebraic proof of the Rogers--Ramanujan identities"~\cite[p.~19]{LM78}. 
Such a Lie-theoretic interpretation was found several years later in a series of papers \cite{LW81,LW82,LW84,LW85} by Lepowsky and Wilson. 
They constructed $\mathrm{A}_1^{(1)}$ in terms of an algebra of vertex operators, which act on the infinite-dimensional polynomial algebra $\mathbb{C}[x_1,x_2,x_3,\dots]$, called the $\mathcal{Z}$-algebra. 
They studied the spaces of highest weight vectors, inside $L(2\Lambda_0+\Lambda_1)$ and $L(3\Lambda_0)$, of the principal Heisenberg subalgebra of $\mathrm{A}_1^{(1)}$. 
These spaces are commonly called the vacuum spaces of the corresponding modules. 
An abstraction of the sum sides of the Rogers--Ramanujan identities was made in the context of the vacuum spaces. 
This was achieved by starting with a spanning set for each vacuum space, and then reducing these to bases using vertex operator relations. 
Linear independence follows from the classical Rogers--Ramanujan identities.

The works of Lepowsky, Milne, and Wilson demonstrate that combinatorial Rogers--Ramanujan type identities can be studied through the representation theory of affine Lie algebras. 
Meurman and Primc achieved the converse in \cite{MP87}, using partition identities of Rogers--Ramanujan type to prove the linear independence of conjectural bases of arbitrary level $\mathrm{A}_1^{(1)}$ standard modules. 
The $\mathrm{A}_1^{(1)}$ standard modules $L(k_0\Lambda_0+k_1\Lambda_1)$ were studied in \cite{MP87}. 
Relations from the annihilating ideals of $L(k_0\Lambda_0+k_1\Lambda_1)$, combined with the Poincaré--Birkhoff--Witt (PBW) theorem, enabled Meurman and Primc to construct candidate bases for these standard modules. 
By applying the Andrews--Gordon--Bressoud identities, they then proved linear independence of the presumed bases~\cite[Theorem~8.8]{MP87}. 
This implied a connection between the principal characters of these modules and the generating function for partitions with restrictions similar to those in Gordon's theorem. 
We will now introduce these partitions.
Let $\Lambda=k_0\Lambda_0+k_1\Lambda_1$ be a dominant integral weight of level $k=k_0+k_1$. Define the set $C_{\Lambda}$ consisting of all partitions $\lambda=(\lambda_1,\dots,\lambda_r)$ such that the following conditions hold~\cite{MP87}:
\begin{enumerate}
\item For $p=1+\left\lceil k/2\right\rceil$ and every $i\in\{1,\dots,r-p+1\}$, $\lambda_i-\lambda_{i+p-1}\geq2$.
\item If $k$ is even, then for $p=k/2$ and $i\in\{1,\dots,r-p+1\}$,
\[
\lambda_i-\lambda_{i+p-1}<2\quad\text{implies}\quad \lambda_i+\dots+\lambda_{i+p-1}\equiv k_0\pmod*{2}.
\]
\item At most $t=\min\{k_0,k_1\}$ parts $\lambda_i$ are equal to $1$.
\end{enumerate}
We remark that Meurman and Primc gave an equivalent description of $C_{\Lambda}$ in~\cite[p.~206--210]{MP87} using sequences of non-positive integers.
Meurman and Primc showed that the generating function for $C_{\Lambda}$ is the principal character of $L(k_0\Lambda_0+k_1\Lambda_1)$ for $\mathrm{A}_1^{(1)}$.

\begin{theorem}[\!\cite{MP87},~Theorem~9.27,~p.~236]
Let $\pr(\chi_{\Lambda})$ be the principal character of the $\mathrm{A}_1^{(1)}$ standard module $L(\Lambda)$, where $\Lambda=k_0\Lambda_0+k_1\Lambda_1$. 
Then
\begin{equation}
\label{mpiden}
\sum_{\lambda\in C_{\Lambda}}q^{|\lambda|}=\pr(\chi_{\Lambda}).
\end{equation}
\end{theorem}

Meurman and Primc remark that \eqref{mpiden} recovers the Rogers--Ramanujan combinatorial identities for $k=3$ \cite[p.~236]{MP87}. 
Furthermore, we get the combinatorial identities due to Gordon \cite{gordon} for $k$ odd, Andrews \cite{and67} for $k\equiv0\pmod*{4}$ and Bressoud \cite{bres79} for $k\equiv2\pmod*{4}$ \cite[p.~236]{MP87}.

Capparelli \cite{cap93}, Nandi \cite{nandiphd}, Kanade and Russell \cite{kr14} are some of the many authors who have used Lie theory to discover new Rogers--Ramanujan type partition identities, some previously unknown to partition theorists. 
Due to the enormous amount of existing research, here we will only summarise the details of the three previously mentioned papers. 
For further reading, see e.g.,~\cite{JMS99,sil02,PS16,DHK21,CMP25}. 
Capparelli's identities for the affine Lie algebra $\mathrm{A}_2^{(2)}$ in \cite{cap93} and \cite{cap96} were among the first examples of partition identities found through Lie theory. 
In \cite{cap93}, the level-$3$ standard modules of $\mathrm{A}_2^{(2)}$ were constructed using vertex operator algebras. 
Capparelli used the PBW theorem to obtain a spanning set for the universal enveloping algebra of the subspace of $\mathrm{A}_2^{(2)}$ generated by all of the negative root spaces.
By letting these generators act on the corresponding highest weight vectors, he produced spanning sets for the standard modules $L(3\Lambda_0)$ and $L(\Lambda_0+\Lambda_1)$. 
Vertex operator relations were then applied to reduce these spanning sets to conjectural bases for each level-$3$ module. 
The assumption of linear independence implied the following partition identities \cite{cap93}.

\begin{theorem}[Capparelli's first identity]
\label{capthm1}
Let $C_1(N)$ be the set of partitions of $N$ into parts $\lambda_i$ \emph{not} equal to $1$ such that $\lambda_i-\lambda_{i+1}\geq2$ for all $i\in\z_{\geq1}$, and $\lambda_i-\lambda_{i+1}=2$ or $3$ only if $3\mid(\lambda_i+\lambda_{i+1})$. 
Let $D_1(N)$ be the set of partitions of $N$ into distinct parts \emph{not} congruent to $\pm1$ modulo $6$. 
Then, $|C_1(N)|=|D_1(N)|$ for all $N$.
\end{theorem}

\begin{theorem}[Capparelli's second identity]
\label{capthm2}
Let $C_2(N)$ be the set of partitions of $N$ into parts $\lambda_i$ \emph{not} equal to $2$ such that $\lambda_i-\lambda_{i+1}\geq2$ for all $i\in\z_{\geq1}$, and $\lambda_i-\lambda_{i+1}=2$ or $3$ only if $3\mid(\lambda_i+\lambda_{i+1})$. 
Let $D_2(N)$ be the set of partitions of $N$ into distinct parts \emph{not} congruent to $\pm2$ modulo $6$. 
Then $|C_2(N)|=|D_2(N)|$ for all $N$.
\end{theorem}
For simplicity, we will make the following choice of notation. If $\mathcal{P}(N)$ is some set of partitions of size $N$, we will denote
\[
\mathcal{P}:=\bigcup_{n\geq0}\mathcal{P}(n).
\]
The generating functions for $D_1$ and $D_2$ have the following product forms:
\begin{align*}
\sum_{\lambda\in D_1}q^{|\lambda|}&=(-q^2,-q^3,-q^4,-q^6;q^6)_{\infty},\\
\sum_{\lambda\in D_2}q^{|\lambda|}&=(-q,-q^3,-q^5,-q^6;q^6)_{\infty}.
\end{align*}
Using \eqref{prinA2n2}, these product sides coincide with the principal characters for $L(3\Lambda_0)$ and $L(\Lambda_0+\Lambda_1)$ of the affine Lie algebra $\mathrm{A}_2^{(2)}$ where now
\[
\phi_1(\chi_{\Lambda_0})=\frac{1}{(q,q^5;q^6)_{\infty}}.
\]
The sum forms of these generating functions are more involved and were only recently discovered independently in \cite{kr18} and \cite{kurcap}. 
They are the following manifestly positive sums \cite[Corollary 16]{kurcap}:
\begin{align*}
\sum_{\lambda\in C_1}q^{|\lambda|}&=\sum_{i,j\geq0}\frac{q^{2i^2+6ij+6j^2}}{(q;q)_i(q^3;q^3)_j},\\
\sum_{\lambda\in C_2}q^{|\lambda|}&=\sum_{i,j\geq0}\frac{q^{2i^2+6ij+i+3j+6j^2}(1+q^{2i+3j+1})}{(q;q)_i(q^3;q^3)_j}.
\end{align*}
Capparelli's identities were proved combinatorially by Andrews \cite{and94} using $q$-trinomial coefficients and recurrences, while Tambda and Xie \cite{tamxie93} and Capparelli himself \cite{cap96} independently gave proofs using the Lepowsky--Wilson $\mathcal{Z}$-algebra method. 
We thus have:
\begin{subequations}
\begin{align*}
\sum_{i,j\geq0}\frac{q^{2i^2+6ij+6j^2}}{(q;q)_i(q^3;q^3)_j}&=(-q^2,-q^3,-q^4,-q^6;q^6)_{\infty}=\pr(\chi_{3\Lambda_0}),\\
\sum_{i,j\geq0}\frac{q^{2i^2+6ij+i+3j+6j^2}(1+q^{2i+3j+1})}{(q;q)_i(q^3;q^3)_j}&=(-q,-q^3,-q^5,-q^6;q^6)_{\infty}=\pr(\chi_{\Lambda_0+\Lambda_1}).
\end{align*}
\end{subequations}

In 2014, Nandi used an analogous vertex operators approach for the level-$4$ case of $\mathrm{A}_2^{(2)}$ standard modules. 
This led to three partition identities all previously undiscovered by partition theorists.  
The partitions involved have very complicated restrictions.
Given an $n$-tuple $c=(c_1,\dots,c_n)$, we say that $c$ contains the
pattern $p=(p_1,\dots,p_m)$ (where $1\leq m\leq n$) if $(c_{s+1},\dots,c_{s+m})=(p_1,\dots,p_m)$ for some $0\leq s\leq n-m$~\cite[p.~2]{taktsu}.
Let $\mathcal{N}$ be the set of partitions $\lambda$ satisfying the following conditions \cite{nandiphd,taktsu}:
\begin{enumerate}
\item $\lambda_i-\lambda_{i+1}\neq 1$,
\item $\lambda_i-\lambda_{i+2}\geq 3$,
\item If $\lambda_i-\lambda_{i+2}=3$ then $\lambda_i\neq\lambda_{i+1}$,
\item If $\lambda_i-\lambda_{i+2}=3$ and $2\nmid\lambda_i$ then $\lambda_{i+1}\neq\lambda_{i+2}$,
\item If $\lambda_i-\lambda_{i+2}=4$ and $2\nmid\lambda_i$ then $\lambda_i\neq\lambda_{i+1}\neq\lambda_{i+2}$,
\item $(\lambda_1-\lambda_2,\lambda_2-\lambda_3,\dots,\lambda_{\ell(\lambda)-1}-\lambda_{\ell(\lambda)})$ does not contain a pattern of the form $(3,\underbrace{2,\dots,2}_{i~\text{times}},3,0)$ for $0\leq i\leq \ell(\lambda)-3$.
\end{enumerate}
Furthermore, let
\begin{align*}
\mathcal{N}_1&=\{\lambda\in\mathcal{N}:f_1=0\},\\
\mathcal{N}_2&=\{\lambda\in\mathcal{N}:f_i\leq1~\text{for $i=1,2,3$}\},\\
\mathcal{N}_3&=\{\lambda\in\mathcal{N}:f_1=f_3=0,~ f_2\leq1~\text{and $C(\lambda)$}\},
\end{align*}
where $C(\lambda)$ is the condition that $\lambda$ does not contain the pattern $(2k+3,2k,2k-2,\dots,4,2)$ for $k\geq1$. 
Nandi's three partition identities are the following:

\begin{theorem}[Nandi's partition identities]
For $i=1,2,3$, let $\mathcal{N}_i(N)$ be the set of partitions of $N$ of type $\mathcal{N}_i$. 
Let $Q_i(N)$ be the number of partitions of $N$ into parts congruent to $\pm(i^2-4i+5),\pm(2+i)$ or $\pm(5i-i^2)$ modulo 14. 
Then $|\mathcal{N}_i(N)|=|Q_i(N)|$ for all $N$ and $i$.
\end{theorem}

The product sides of the three identities are:
\begin{subequations}
\begin{align*}
\sum_{\lambda\in Q_1}q^{|\lambda|}&=\frac{1}{(q^2,q^3,q^4,q^{10},q^{11},q^{12};q^{14})_{\infty}},\\
\sum_{\lambda\in Q_2}q^{|\lambda|}&=\frac{1}{(q,q^4,q^6,q^8,q^{10},q^{13};q^{14})_{\infty}},\\
\sum_{\lambda\in Q_3}q^{|\lambda|}&=\frac{1}{(q^2,q^5,q^6,q^8,q^9,q^{12};q^{14})_{\infty}}.
\end{align*}
\end{subequations}
The above products correspond to the principal characters for the $\mathrm{A}_2^{(2)}$ standard modules $L(4\Lambda_0)$, $L(2\Lambda_0+\Lambda_1)$ and $L(2\Lambda_1)$ respectively. 
These identities were recently proved combinatorially in \cite{taktsu}, and explicit generating functions for $\mathcal{N}_1$, $\mathcal{N}_2$ and $\mathcal{N}_3$ were found. 
These correspond to the sum sides of Nandi's identities but are, however, not manifestly positive~\cite[Theorem~1.3]{taktsu}:
\begin{subequations}
\begin{align*}
\sum_{i,j\geq0}\frac{(-1)^jq^{\binom{i}{2}+2\binom{j}{2}+2ij+i+j}}{(q;q)_i(q^2;q^2)_j}&=\frac{1}{(q^2,q^3,q^4,q^{10},q^{11},q^{12};q^{14})_{\infty}}=\pr(\chi_{4\Lambda_0}),\\
\sum_{i,j\geq0}\frac{(-1)^jq^{\binom{i}{2}+2\binom{j}{2}+2ij+i+3j}}{(q;q)_i(q^2;q^2)_j}&=\frac{1}{(q,q^4,q^6,q^8,q^{10},q^{13};q^{14})_{\infty}}=\pr(\chi_{2\Lambda_0+\Lambda_1}),\\
\sum_{i,j\geq0}\frac{(-1)^jq^{\binom{i}{2}+2\binom{j}{2}+2ij+2i+3j}}{(q;q)_i(q^2;q^2)_j}&=\frac{1}{(q^2,q^5,q^6,q^8,q^9,q^{12};q^{14})_{\infty}}=\pr(\chi_{2\Lambda_1}).
\end{align*}
\end{subequations}

We state one more set of partition identities, due to Kanade and Russell \cite{kr14}, which are related to level-$3$ standard modules of $\mathrm{D}_4^{(3)}$. 
Unlike Capparelli \cite{cap93} and Nandi \cite{nandiphd}, who discovered their identities via the representation theory of standard modules, Kanade and Russell developed the Maple package `IdentityFinder' to search for partition identities. 
Of the many Rogers--Ramanujan type identities conjectured in \cite{kr14}, three have connections to level-$3$ standard modules of $\mathrm{D}_4^{(3)}$. 
In order to state these conjectured partition identities, we require some terminology from \cite{kr14}. 
For positive integers $m$ and $d$ and $\lambda$ a partition, if $\lambda_i-\lambda_{i+m}\geq d$ for all $i$, we say that $\lambda$ has difference at least $d$ at distance $m$~\cite[p.~4]{kr14}. 
For $i=1,2,3$, let $I_i(N)$ be the set of partitions of $N$ with smallest part at least $i$, with difference at least 3 at distance 2, such that if two consecutive parts differ by at most 1, then their sum is divisible by 3 \cite[p.~5--6]{kr14}. 
The three conjectured Kanade--Russell identities associated with $\mathrm{D}_4^{(3)}$ are as follows.

\begin{conjecture}[Kanade--Russell partition identities]
Let $I_i(N)$ be the sets of partitions described above. Let $K_i(N)$ denote the set of partitions of $N$ into parts congruent to $\pm i$ or $\pm\frac{1}{2}(i^2-3i+8)$ modulo $9$. Then $|I_i(N)|=|K_i(N)|$ for all $N$ and each $i$.
\end{conjecture}

The modulo $9$ product sides of the generating functions for the sets $K_1$, $K_2$ and $K_3$,
\begin{subequations}
\begin{align*}
\sum_{\lambda\in K_1}q^{|\lambda|}&=\frac{1}{(q,q^3,q^6,q^8;q^9)_{\infty}},\\
\sum_{\lambda\in K_2}q^{|\lambda|}&=\frac{1}{(q^2,q^3,q^6,q^7;q^9)_{\infty}},\\
\sum_{\lambda\in K_3}q^{|\lambda|}&=\frac{1}{(q^3,q^4,q^5,q^6;q^9)_{\infty}},
\end{align*}
\end{subequations}
are precisely the principal characters for the three level-$3$ $\mathrm{D}_{4}^{(3)}$ standard modules $L(3\Lambda_0)$, $L(\Lambda_0+\Lambda_1)$ and $L(\Lambda_2)$ respectively. 
Due to the work of Kur\c{s}ung\"oz \cite{kur19}, the generating functions for the sets $I_i(N)$ have manifestly positive sum forms. 
However, the Kanade--Russell partition identities currently remain conjectural.~\label{KRpart}
We thus have the following:
\begin{subequations}
\begin{align*}
\sum_{i,j\geq0}\frac{q^{i^2+3ij+3j^2}}{(q;q)_i(q^3;q^3)_j}&\?\frac{1}{(q,q^3,q^6,q^8;q^9)_{\infty}}=\pr(\chi_{3\Lambda_0}),\\
\sum_{i,j\geq0}\frac{q^{i^2+3ij+3j^2+i+3j}}{(q;q)_i(q^3;q^3)_j}&\?\frac{1}{(q^2,q^3,q^6,q^7;q^9)_{\infty}}=\pr(\chi_{\Lambda_0+\Lambda_1}),\\
\sum_{i,j\geq0}\frac{q^{i^2+3ij+3j^2+2i+3j}}{(q;q)_i(q^3;q^3)_j}&\?\frac{1}{(q^3,q^4,q^5,q^6;q^9)_{\infty}}=\pr(\chi_{\Lambda_2}).
\end{align*}
\end{subequations}

%% file: Chapter4/Chapter4.tex
\chapter{Hall--Littlewood polynomials and representation theory}\label{Chap:HL}

The Hall--Littlewood polynomials, and their modified counterparts, are ubiquitous in many areas of mathematics, including the theory of symmetric functions, algebraic combinatorics, algebraic geometry, and integrable probability \cite{macdonald,VP23,bp19,bor17,cd18,ful16,HJ25,wz16,bbssz,len11,fw09,kir00,ful00,llt97,jin91,nim90}.
These polynomials have also long been connected to the representation theory of affine Lie algebras (see e.g., \cite{BW15,GOW16,RW21,ole25,stem90,kir00,DLT94,HKKOTY99,NY97,WZ12,ole06}).
Most relevant for us here is that, for certain standard modules of affine Lie algebras, the characters are expressible as `Littlewood-type' sums over modified Hall--Littlewood polynomials \cite{BW15,GOW16,RW21,ole25}.
These character expressions play an important role in reformulating special cases of the CMPP conjecture and its lifted analogues in Chapter~\ref{Chap:CMPP}. 
In this chapter, we introduce the Hall--Littlewood polynomials and give examples of how they arise in the representation theory of affine Lie algebras. 
In \S\ref{HLIntro}, a brief exposition of symmetric functions and the Hall--Littlewood polynomials is given. 
The technical details involved are beyond the scope of this thesis, and can be found in \cite{macdonald} or \cite{stanp2}, for example. 
In \S\ref{HLchar}, we state four `Littlewood-type' sum expressions for characters of particular $\mathrm{A}_{2n}^{(2)}$, $\mathrm{C}_n^{(1)}$ and $\mathrm{D}_{n+1}^{(2)}$ standard modules. 
These expressions will be utilised in Chapter~\ref{Chap:CMPP} to restate special cases of the CMPP conjecture and lifted CMPP conjecture in the language of the Hall--Littlewood polynomials.

\section{Hall--Littlewood symmetric functions}\label{HLIntro}

Let $S_n$ denote the symmetric group on $n$ letters, acting 
on the polynomial ring $\z[x_1,\dots,x_n]$ by permuting the variables $x_i$.
Then, the ring of symmetric polynomials in $n$ variables, denoted by $\Lambda_n$, is defined as the subring 
\[
\Lambda_n=\z[x_1,\dots,x_n]^{S_n},
\]
see \cite[p.~18]{macdonald}. 
The use of $\Lambda_n$ to denote the ring of symmetric functions in $n$ variables is exclusive to this chapter. 
It is not to be confused with the $n$th fundamental weight of $\mathrm{A}_{n-1}^{(1)}$, $\mathrm{A}_{2n}^{(2)}$, $\mathrm{C}_n^{(1)}$ or $\mathrm{D}_{n+1}^{(2)}$.
Note that the ring $\Lambda_n$ is graded by degree
\[
\Lambda_n=\bigoplus_{k\geq 0}\Lambda_n^k,
\]
where $\Lambda_n^k$ consists of all degree $k$ symmetric polynomials, together with the zero polynomial \cite[p.~17]{macdonald}.
For $\lambda$ a partition of length at most $n$, two examples of symmetric polynomials in $\Lambda_n$ are the Schur functions
\[
s_{\lambda}(x_1,\dots,x_n):=\frac{\det_{1\leq i,j\leq n}(x_i^{\lambda_j+n-j})}{\det_{1\leq i,j\leq n}(x_i^{n-j})}
\]
and the monomial symmetric functions
\[
m_{\lambda}(x_1,\dots,x_n)=\sum_{\beta}x_1^{\beta_1}\cdots x_n^{\beta_n},
\]
where $\beta=(\beta_1,\dots,\beta_n)$ ranges over all distinct permutations of $\lambda$. 
These two classes of symmetric polynomials, taken over all partitions $\lambda$ with $\ell(\lambda)\leq n$, each form bases of $\Lambda_n$.
Using the stability of the basis of monomial symmetric functions of $\Lambda_n$, the ring of symmetric functions may be extended to the ring of symmetric functions in infinitely many variables. 
The detailed construction of this ring by inverse limits is beyond the scope of this thesis. 
We refer the reader to \cite[p.~17--19]{macdonald} for further details.

The Schur polynomials may be expressed combinatorially using semistandard Young tableaux. 
Let $\lambda$ be a partition.
A semistandard Young tableau $T$ of shape $\lambda$ is a filling of the Young diagram of $\lambda$ with positive integers such that rows are weakly increasing from left to right and columns are strictly increasing from top to bottom \cite{RW21,stanp2}. 
The weight of a semistandard Young tableau of shape $\lambda$ is the composition $\alpha=(\alpha_1,\alpha_2,\dots)$ where $\alpha_i$ is the number of squares of the tableau filled with the number $i$ \cite{RW21,stanp2}.
For example, a semistandard Young tableau of shape $\lambda=(6,4,3,3,1)$ and weight $\alpha=(3,4,3,1,3,2,1)$ is given below:
\[
\begin{ytableau}
1 & 1 & 1 & 2 & 2 & 3 \\
2 & 2 & 3 & 3 \\
4 & 5 & 5 \\
5 & 6 & 6 \\
7
\end{ytableau}
\]
A semistandard Young tableau $T$ is completely determined by a sequence of partitions
\[
0=\lambda^{(0)}\subset\lambda^{(1)}\subset\dots\subset\lambda^{(n)}=\lambda
\]
where each skew diagram $\theta^{(i)}=\lambda^{(i)}-\lambda^{(i-1)}$ is a horizontal strip for $1\leq i\leq n$ \cite[p.~5]{macdonald}.
In each skew diagram $\theta^{(i)}$ we number its boxes by $i$. 
The weight of $T$ is then given by the sequence $(|\theta^{(1)}|,\dots,|\theta^{(n)}|)$ \cite[p.~5]{macdonald}. 
The semistandard Young tableau shown in our example is determined by the following sequence of partitions:
\[
0\subset(3)\subset(5,2)\subset(6,4)\subset(6,4,1)\subset(6,4,3,1)\subset(6,4,3,3)\subset(6,4,3,3,1).
\]
The skew shape corresponding to the boxes filled with 2 is given by $\theta^{(2)}=(5,2)-(3)$ and is highlighted in green below:
\[
\begin{ytableau}
1 & 1 & 1 &*(green) 2 &*(green) 2 & 3 \\
*(green) 2 &*(green) 2 & 3 & 3 \\
4 & 5 & 5 \\
5 & 6 & 6 \\
7
\end{ytableau}
\]
One may verify that $(|\theta^{(1)}|,\dots,|\theta^{(7)}|)=(3,4,3,1,3,2,1)$. 
Let $\mathrm{SSYT}(\lambda,\alpha)$ be the set of all semistandard Young tableaux of shape $\lambda$ and weight $\alpha$. 
The non-negative integer $K_{\lambda\alpha}=|\mathrm{SSYT}(\lambda,\alpha)|$ is called the Kostka number. 
For $T\in\mathrm{SSYT}(\lambda,\alpha)$, we employ the notation $x^T=x^{\alpha}:=x_1^{\alpha_1}x_2^{\alpha_2}\cdots$. 
Then, the Schur function $s_{\lambda}$ is given by
\[
s_{\lambda}(x_1,x_2,\dots)=\sum_{T\in\mathrm{SSYT}(\lambda,\cdot)}x^T,
\]
where 
\[
\mathrm{SSYT}(\lambda,\cdot)=\bigcup_{\alpha}\mathrm{SSYT}(\lambda,\alpha).
\]

We are now ready to introduce the Hall--Littlewood polynomials. 
Let $\lambda$ be a partition such that $\ell(\lambda)\leq n$, and let 
\[
v_{\lambda}(t):=\prod_{i\geq0}\frac{(t;t)_{f_i}}{(1-t)^{f_i}}
\]
with $f_0:=n-\ell(\lambda)$. 
The ordinary Hall--Littlewood polynomial $P_{\lambda}$ is then defined as~\cite[p.~204]{macdonald}
\[
P_{\lambda}(x_1,\dots,x_n;t):=\frac{1}{v_{\lambda}(t)}\sum_{w\in S_n}w\bigg(x_1^{\lambda_1}\cdots x_n^{\lambda_n}\prod_{1\leq i<j\leq n}\frac{x_i-tx_j}{x_i-x_j}\bigg).
\]
This extends to the ring of symmetric functions in infinitely many variables by the stability property
\[
P_{\lambda}(x_1,\dots,x_{n-1},0;t)=\begin{cases}
P_{\lambda}(x_1,\dots,x_{n-1};t)&\text{if $\ell(\lambda)< n$,}\\
0&\text{if $\ell(\lambda)=n$.}
\end{cases}
\]
The ordinary Hall--Littlewood polynomials $Q_{\lambda}$ are scalar multiples of $P_{\lambda}$ given by $Q_{\lambda}(x_1,\dots,x_n;t)=b_{\lambda}(t)P_{\lambda}(x_1,\dots,x_n;t)$, where~\cite[p.~9]{BW15}
\[
b_{\lambda}(t)=\prod_{i\geq1}(t;t)_{\lambda_i'-\lambda_{i+1}'}.
\]
The sets $\{P_{\lambda}\}$ and $\{Q_{\lambda}\}$ indexed by partitions $\lambda$ each form bases of the ring of symmetric functions in infinitely many variables. 
These bases are dual to each other with respect to the Hall inner product. 
The $P_{\lambda}$ and $Q_{\lambda}$ are homogeneous polynomials of degree $|\lambda|$ and are symmetric in the $x_i$ with coefficients in $\z[t]$. 
The $P_{\lambda}$ interpolate between the Schur functions $s_{\lambda}$ and monomial symmetric functions $m_{\lambda}$, as $P_{\lambda}(x_1,\dots,x_n;0)=s_{\lambda}(x_1,\dots,x_n)$ and $P_{\lambda}(x_1,\dots,x_n;1)=m_{\lambda}(x_1,\dots,x_n)$.
The Hall--Littlewood polynomials $P_{\lambda}$ and $Q_{\lambda}$ also have a combinatorial definition involving semistandard Young tableaux. 
For $\nu\subset\lambda$ and $\theta=\lambda-\nu$, let $J$ be the set of integers $j\geq1$ such that $\theta_j'=0$ and $\theta_{j+1}^{'}=1$~\cite[p.~229]{macdonald}. 
Let
\[
\psi_{\lambda/\nu}(t)=\prod_{j\in J}(1-t^{\nu_j'-\nu_{j+1}'})
\]
and
\[
\psi_T(t)=\prod_{i=1}^{n}\psi_{\lambda^{(i)}/\lambda^{(i-1)}}(t).
\]
Then, the Hall--Littlewood polynomial $P_{\lambda}$ is given by~\cite[Equation 5.11']{macdonald}:
\[
P_{\lambda}(x_1,x_2,\dots;t)=\sum_{T\in\mathrm{SSYT}(\lambda,\cdot)}\psi_T(t)x^T.
\]
An analogous identity exists for $Q_{\lambda}$ (see \cite[Equation 5.11]{macdonald}).

The modified Hall--Littlewood polynomials are defined as follows.
Let $X=(x_1,x_2,\dots)$ be a (potentially infinite) alphabet. 
Then, the modified Hall--Littlewood polynomials are defined plethystically by
\[
P'_{\lambda}(X;t):=P_{\lambda}\big(X/(1-t);t\big),\quad Q'_{\lambda}(X;t):=Q_{\lambda}\big(X/(1-t);t\big)
\]
where $X/(1-t)$ is shorthand for the infinite alphabet constructed from $X$ where each $x_i$ is replaced by $x_i,x_it,x_it^2,\dots$~\cite[p.~9]{BW15}. 
An important identity relating $P'_{\lambda}$ to $P_{\lambda}$ that we will use in Chapter \ref{Chap:CMPP} is \cite[p.~12]{GOW16}
\begin{equation}
\label{PP'}
P'_{\lambda}(1,q,\dots,q^{n-1};q^n)=P_{\lambda}(1,q,q^2,\dots;q^n).
\end{equation}
The modified Hall--Littlewood polynomials may once again be described combinatorially using semistandard Young tableaux \cite{DLT94,LS78}. 
For this we require a statistic on semistandard Young tableaux introduced by Lascoux and Sch\"utzenberger \cite{LS78} called charge. 
Let $T\in\mathrm{SSYT}(\cdot,\mu)$ where $\mu$ is a partition and 
\[
\mathrm{SSYT}(\cdot,\mu)=\bigcup_{\lambda}\mathrm{SSYT}(\lambda,\mu).
\]
We begin by forming the reverse reading word $w(T)=w_1\dots w_m$ as follows. 
We read the numbers inside each box from right to left, starting at the top row and ending with the bottom row. 
For instance, the reverse reading word for the semistandard Young tableau $T$ below is $w(T)=322111143224436557$:
\[
\ytableausetup{centertableaux}
\begin{ytableau}
1 & 1 & 1 & 1 & 2 & 2 & 3\\
2 & 2 & 3 & 4 \\
3 & 4 & 4 \\
5 & 5 & 6 \\
7
\end{ytableau}
\]
Next, we wrap the letters of $w(T)$ around a circle clockwise and add a bar between the first and last letter \cite{RW21}. 
For the previous example word $w(T)$, we obtain the following:
\medskip
\begin{center}
\begin{tikzpicture}[scale=1.5,line width=0.3pt]
\draw ({cos(0)},{sin(0)}) node {$1$};
\draw ({cos(20)},{sin(20)}) node {$1$};
\draw ({cos(40)},{sin(40)}) node {$2$};
\draw ({cos(60)},{sin(60)}) node {$2$};
\draw ({cos(80)},{sin(80)}) node {$3$};
\draw ({cos(100)},{sin(100)}) node {$7$};
\draw ({cos(120)},{sin(120)}) node {$5$};
\draw ({cos(140)},{sin(140)}) node {$5$};
\draw ({cos(160)},{sin(160)}) node {$6$};
\draw ({cos(180)},{sin(180)}) node {$3$};
\draw ({cos(200)},{sin(200)}) node {$4$};
\draw ({cos(220)},{sin(220)}) node {$4$};
\draw ({cos(240)},{sin(240)}) node {$2$};
\draw ({cos(260)},{sin(260)}) node {$2$};
\draw ({cos(280)},{sin(280)}) node {$3$};
\draw ({cos(300)},{sin(300)}) node {$4$};
\draw ({cos(320)},{sin(320)}) node {$1$};
\draw ({cos(340)},{sin(340)}) node {$1$};
\draw (0,0.8)--(0,1.2);
\end{tikzpicture}
\end{center}
\smallskip
Beginning with the first letter $w_1$, read the letters of $w(T)$ clockwise and continue going round the circle repeatedly~\cite[p.~26]{RW21}. 
Label $\mu_1'$ letters in total in the following manner. 
If letter $i$ has just been labelled $j$, then the first letter $i+1$ read afterwards is labelled $j$ if it occurs before the bar and $j+1$ if it occurs after the bar \cite[p.~26]{RW21}. 
The first 1 read is labelled by 0. 
Doing this for our example gives:
\medskip
\begin{center}
\begin{tikzpicture}[scale=1.5,line width=0.3pt]
\draw ({cos(0)},{sin(0)}) node {$1$};
\draw ({cos(20)},{sin(20)}) node {$1_{\violet{0}}$};
\draw ({cos(40)},{sin(40)}) node {$2$};
\draw ({cos(60)},{sin(60)}) node {$2$};
\draw ({cos(80)},{sin(80)}) node {$3$};
\draw ({cos(100)},{sin(100)}) node {$7_{\violet{2}}$};
\draw ({cos(120)},{sin(120)}) node {$5$};
\draw ({cos(140)},{sin(140)}) node {$5_{\violet{1}}$};
\draw ({cos(160)},{sin(160)}) node {$6_{\violet{2}}$};
\draw ({cos(180)},{sin(180)}) node {$3_{\violet{0}}$};
\draw ({cos(200)},{sin(200)}) node {$4$};
\draw ({cos(220)},{sin(220)}) node {$4$};
\draw ({cos(240)},{sin(240)}) node {$2$};
\draw ({cos(260)},{sin(260)}) node {$2_{\violet{0}}$};
\draw ({cos(280)},{sin(280)}) node {$3$};
\draw ({cos(300)},{sin(300)}) node {$4_{\violet{1}}$};
\draw ({cos(320)},{sin(320)}) node {$1$};
\draw ({cos(340)},{sin(340)}) node {$1$};
\draw (0,0.8)--(0,1.2);
\end{tikzpicture}
\end{center}
\smallskip
Now, repeat this procedure with the remaining unlabelled letters until all letters are labelled, such that $\mu_i'$ letters are labelled in the $i$th step \cite[p.~27]{RW21}. 
The resulting labelling for $w(T)$ is shown below, where we use actual colours to distinguish labels:
\medskip
\begin{center}
\begin{tikzpicture}[scale=1.5,line width=0.3pt]
\draw ({cos(0)},{sin(0)}) node {$1_{\red{0}}$};
\draw ({cos(20)},{sin(20)}) node {$1_{\violet{0}}$};
\draw ({cos(40)},{sin(40)}) node {$2_{\orange{1}}$};
\draw ({cos(60)},{sin(60)}) node {$2_{\blue{1}}$};
\draw ({cos(80)},{sin(80)}) node {$3_{\red{1}}$};
\draw ({cos(100)},{sin(100)}) node {$7_{\violet{2}}$};
\draw ({cos(120)},{sin(120)}) node {$5_{\red{1}}$};
\draw ({cos(140)},{sin(140)}) node {$5_{\violet{1}}$};
\draw ({cos(160)},{sin(160)}) node {$6_{\violet{2}}$};
\draw ({cos(180)},{sin(180)}) node {$3_{\violet{0}}$};
\draw ({cos(200)},{sin(200)}) node {$4_{\blue{1}}$};
\draw ({cos(220)},{sin(220)}) node {$4_{\red{1}}$};
\draw ({cos(240)},{sin(240)}) node {$2_{\red{0}}$};
\draw ({cos(260)},{sin(260)}) node {$2_{\violet{0}}$};
\draw ({cos(280)},{sin(280)}) node {$3_{\blue{1}}$};
\draw ({cos(300)},{sin(300)}) node {$4_{\violet{1}}$};
\draw ({cos(320)},{sin(320)}) node {$1_{\orange{0}}$};
\draw ({cos(340)},{sin(340)}) node {$1_{\blue{0}}$};
\draw (0,0.8)--(0,1.2);
\end{tikzpicture}
\end{center}
\smallskip
The charge $c(T)$ of $T$ is defined as the sum of the labels of $w(T)$. 
In our example,
\[
c(T)=\red{1}+\blue{1}+\orange{1}+\violet{0}+\red{0}+\blue{0}+\orange{0}+\violet{1}+\blue{1}+\violet{0}+\red{0}+\red{1}+\blue{1}+\violet{0}+\violet{2}+\violet{1}+\red{1}+\violet{2}=13.
\]
We may now express the modified Hall--Littlewood polynomials using semistandard Young tableaux and the charge statistic. 
For partitions $\lambda$ and $\mu$,
\[
Q'_{\mu}(x_1,x_2,\dots;t)=\sum_{T\in\mathrm{SSYT}(\cdot,\mu)}t^{c(T)}s_{\shape(T)}(x_1,x_2,\dots)=\sum_{\lambda}K_{\lambda\mu}(t)s_{\lambda}(x_1,x_2,\dots)
\]
where $K_{\lambda\mu}(t)$ is the Kostka--Foulkes polynomial~\cite[p.~27]{RW21}
\[
K_{\lambda\mu}(t):=\sum_{T\in\mathrm{SSYT}(\lambda,\mu)}t^{c(T)}.
\]
Alternatively, $Q_{\mu}'$ may be expressed in terms of monomial symmetric functions. 
For $\mu$ a partition, 
\[
Q'_{\mu}(x_1,x_2,\dots;t)=\sum_{\lambda,\nu} K_{\lambda\mu}(t)K_{\lambda\nu} m_{\nu}(x_1,x_2,\dots).
\]

\section{Hall--Littlewood polynomials and character identities}\label{HLchar}

As mentioned at the start of this chapter, the characters of
certain standard modules of affine Lie algebras may be written as `Littlewood-type' sums over modified Hall--Littlewood polynomials.
In this section, we state some of these results pertaining to the affine Lie algebras $\mathrm{A}_{2n}^{(2)}$, $\mathrm{C}_n^{(1)}$ and $\mathrm{D}_{n+1}^{(2)}$.

In each of the four subsequent formulas, $\lambda$ denotes a partition, and $\delta$ the imaginary root given in \eqref{imroot}. 
We first consider the $\mathrm{C}_n^{(1)}$ standard module $L(k\Lambda_0)$.

\begin{theorem}[\!\cite{BW15},~Theorem~1.1]
\label{hlthmC}
Let $t=e^{-\delta}$ and $y_i=e^{-\alpha_i-\dots-\alpha_{n-1}-\alpha_n/2}$ for $1\leq i\leq n$. 
Then, for the $\mathrm{C}_n^{(1)}$ standard module $L(k\Lambda_0)$,
\begin{equation}
\label{BWcharC}
\chi_{k\Lambda_0}=\sum_{\substack{\lambda \\[1pt] \lambda_1\leq k}}t^{|\lambda|}P'_{2\lambda}\big(y_1,y_1^{-1},\dots,y_n,y_n^{-1};t\big).
\end{equation}
\end{theorem}

Despite the half power of $e^{-\alpha_n}$ appearing in $y_i$, the expression in the summand only depends on even powers of $e^{-\alpha_n/2}$. By the homogeneity of the modified Hall--Littlewood polynomials, we have that
\[
P'_{2\lambda}\big(y_1,y_1^{-1},\dots,y_n,y_n^{-1};t\big)=
y_n^{-2|\lambda|} 
P'_{2\lambda}\big(y_1y_n,y_1^{-1}y_n,\dots,y_{n-1}y_n,y_{n-1}^{-1}y_n,y_n^2,1;t\big).
\]
Since $y_iy_n=e^{-\alpha_i-\dots-\alpha_n}$ and $y_i^{-1}y_n=e^{\alpha_i+\dots+\alpha_{n-1}}$ for all $1\leq i\leq n-1$, this is clearly a function of $e^{-\alpha_n}$.

Next, we consider the $\mathrm{A}_{2n}^{(2)}$ standard module $L(2k\Lambda_0)$.

\begin{theorem}[\!\cite{BW15},~Theorem 1.1]
Let $t$ and $y_i$ as in Theorem~\ref{hlthmC}. 
Then, for the $\mathrm{A}_{2n}^{(2)}$ standard module $L(2k\Lambda_0)$,
\begin{equation}
\label{BWcharA1}
\chi_{2k\Lambda_0}=\sum_{\substack{\lambda \\[1pt] \lambda_1\leq 2k}}t^{|\lambda|/2}P'_{\lambda}\big(y_1,y_1^{-1},\dots,y_n,y_n^{-1};t\big).
\end{equation}
\end{theorem}

The $\mathrm{A}_{2n}^{(2)}$ standard module $L(k\Lambda_n)$ also has a Hall--Littlewood character expression. 
Before stating it, we need the following definition. 
Given a partition $\lambda$, let $\lambda_{\mathrm{o}}$ be the partition containing the odd-sized parts of $\lambda$.
For instance, if $\lambda=(5,4,4,2,1,1,1)$, then $\lambda_{\mathrm{o}}=(5,1,1,1)$.

\begin{theorem}[\!\cite{BW15},~Theorem~5.3]
Let $L(k\Lambda_n)$ be an $\mathrm{A}_{2n}^{(2)}$ standard module, and let $t=e^{-\delta}$ and $y_i=e^{-\alpha_0-\dots-\alpha_{n-i}}$ for $1\leq i\leq n$. 
Then,
\begin{equation}
\label{BWcharA2}
\chi_{k\Lambda_n}=\sum_{\substack{\lambda \\[1pt] \lambda_1\leq 2k}}t^{(|\lambda|+\ell(\lambda_{\mathrm{o}}))/2}P'_{\lambda}\big(y_1,y_1^{-1},\dots,y_n,y_n^{-1};t\big).
\end{equation}
\end{theorem}

Finally, for the $\mathrm{D}_{n+1}^{(2)}$ standard module $L(2k\Lambda_0)$ we have the following.

\begin{theorem}[\!\cite{BW15},~Theorem~5.4]
Let $L(2k\Lambda_0)$ be a $\mathrm{D}_{n+1}^{(2)}$ standard module. 
Set $t=e^{-\delta}$ and $y_i=e^{-\alpha_i-\dots-\alpha_n}$ for $1\leq i\leq n$. 
Then,
\begin{equation}
\label{BWcharD}
\chi_{2k\Lambda_0}=\sum_{\substack{\lambda \\[1pt] \lambda_1\leq 2k}}t^{|\lambda|}\bigg(\prod_{j=0}^{2k-1}(-t;t)_{\lambda'_j-\lambda'_{j+1}}\bigg)P'_{\lambda}\big(y_1,y_1^{-1},\dots,y_n,y_n^{-1};t^2\big),
\end{equation}
where $\lambda'_0:=\infty$.
\end{theorem}

In \cite{BW15}, these identities are proved using a $\mathrm{C}_n$ version of the Bailey lemma. 
In \cite{RW21}, the authors give alternative proofs based on vanishing integrals for Macdonald polynomials. 
There are numerous further theorems expressing the characters of certain standard modules in terms of modified Hall--Littlewood polynomials, including results for the affine Lie algebras $\mathrm{A}_{2n-1}^{(2)}$, $\mathrm{B}_n^{(1)}$ and $\mathrm{D}_{n}^{(1)}$, see \cite{RW21,ole25}. 
We omit these results since they have no partition-theoretic interpretation along the lines of the CMPP conjecture.
We will return to the above theorems in Chapter~\ref{Chap:CMPP} in our discussion of this conjecture.

%% file: Chapter5/Chapter5.tex
\chapter{The CMPP conjecture}\label{Chap:CMPP}

In this final chapter, we will explore some striking conjectures by Capparelli, Meurman, Primc and Primc (CMPP) involving coloured partitions. 
In Chapter~\ref{Chap:affine}, we saw several examples of principal characters for standard modules of affine Lie algebras arising as generating functions for partitions with restrictions on the parts. 
All these examples correspond to affine Lie algebras of low rank, standard modules of low level, or both.
In a recent development, CMPP \cite{CMPP} and Primc \cite{primc24} investigated three families of coloured partitions with certain frequency restrictions. 
CMPP would connect one such family to principally specialised characters of $\mathrm{C}_{n}^{(1)}$. 
The two remaining families of coloured partitions would later be connected to certain non-principally specialised characters of $\mathrm{A}_{2n}^{(2)}$ and $\mathrm{D}_{n+1}^{(2)}$ standard modules \cite{KRTW}.
These three conjectures, which we will refer to collectively as the CMPP conjecture, are the primary motive for the thesis due to their large significance and implications. 
In particular, they are the first conjectures of this kind that apply to both arbitrary rank and level. 
In \S\ref{colour}, we introduce some terminology pertaining to coloured partitions needed to describe the CMPP conjecture. 
In \S\ref{CMPPCn1}, \S\ref{CMPPA2n2} and \S\ref{CMPPDn+12} respectively, we discuss the CMPP conjecture for types $\mathrm{C}_n^{(1)}$, $\mathrm{A}_{2n}^{(2)}$ and $\mathrm{D}_{n+1}^{(2)}$. 
We also illustrate how, for certain families of standard modules, each conjecture may be reformulated in terms of the Hall--Littlewood polynomials from Chapter \ref{Chap:HL}. 
Finally, we propose that the CMPP conjecture can be `lifted' by weighting each family of partitions, and conjecture the corresponding representation-theoretic objects involved.
The main new results of this thesis are Conjectures~\ref{weightconjA} and \ref{weightconjD}, which constitute the lifted CMPP conjectures for types $\mathrm{A}_{2n}^{(2)}$ and $\mathrm{D}_{n+1}^{(2)}$. 
These conjectures are accompanied by Conjectures~\ref{hlconjweightA} and \ref{hlconjweightD}, which express the lifted CMPP conjecture for types $\mathrm{A}_{2n}^{(2)}$ and $\mathrm{D}_{n+1}^{(2)}$ in the language of Hall--Littlewood polynomials for certain families of standard modules. 
This recasting follows from the Bartlett--Warnaar character formulas from \S\ref{HLchar}.

\section{Coloured partitions and representation theory}\label{colour}

For a positive integer $m$, let $\mathcal{C}=\{c_1\succ c_2\succ\dots\succ c_m\}$ be an ordered set, the elements of which will be referred to as colours. 
Let $\lambda=(\lambda_1,\lambda_2,\dots)$ be a partition. 
A colouring (or $m$-colouring) of $\lambda$ is an assignment of a colour from $\mathcal{C}$ to each part $\lambda_i$ of $\lambda$,
denoted by $\varphi(\lambda_i)$, such that if $\lambda_i=\lambda_{i+1}>0$, then $\varphi(\lambda_i)\succ\varphi(\lambda_{i+1})$.
We say that a partition together with a colouring $\varphi$ is a coloured (or $m$-coloured) partition.
For visual clarity, we will typically identify a colour $c\in\mathcal{C}$ with an actual colour. 
As an example, for $m\geq 3$ the sequences $(\red{3},\blue{3},\green{2},\blue{2},\red{1},\green{1})$ and $(\red{3},\green{3},\green{2},\blue{2},\red{1},\green{1})$ are distinct $m$-coloured partitions with colour set
\[
\mathcal{C}=\{\cdots\succ\text{\red{red}}\succ\dots\succ\text{\green{green}}\succ\dots\succ\text{\blue{blue}}\succ\cdots\}.
\]
Assuming the same colour set, $(\blue{3},\red{3},\green{2},\blue{2},\red{1},\green{1})$ is not a coloured partition since it violates the order on $\mathcal{C}$.
Alternatively, one may omit an ordering of colours so that two coloured partitions are considered equivalent up to permutation of colours within parts of equal size.
We denote by $f_j^{(c)}$ the frequency of parts with size $j$ and colour $c$ so that
\[
\sum_{c\in\mathcal{C}}\sum_{j\geq1}jf_j^{(c)}=|\lambda|.
\]
We will describe three special families of coloured partitions which are defined by imposing additional restrictions on allowed frequencies. 
Each family has conjectural connections to the representation theory of affine Lie algebras and to Hall--Littlewood polynomials.

\section{\texorpdfstring{Coloured partitions of type $\mathrm{C}_n^{(1)}$}{Coloured partitions of type Cn(1)}}\label{CMPPCn1}

The first of two families of coloured partitions studied in \cite{CMPP} consists of $(2n+1)$-coloured partitions with restrictions on frequencies based on a frequency array. 
To introduce these, we require some prerequisite terminology. 
For this section, it will be convenient to fix the colour set $\mathcal{C}=\{2n+1\succ 2n\succ2n-1\succ\dots\succ 2\succ 1\}$ and identify it with the colours $\text{\violet{violet}}\succ\text{\blue{blue}}\succ\text{\green{green}}\succ\dots\succ\text{\orange{orange}}\succ\text{\red{red}}$.
Let $\lambda$ be a coloured partition on the colour set $\mathcal{C}$, such that parts of even size have even colour and parts of odd size have odd colour. 
For such a partition $\lambda$ we construct a frequency array of $(2n+1)$ rows, with the $i$th row (counted from top to bottom) corresponding to colour $i$.
The first column contains the frequencies of parts of size $1$ for each odd colour, the second column contains the frequencies of $2$ for each even colour, and so on. 
For example, for $n=2$ we have the following array:
\medskip
\begin{center}
\begin{tikzpicture}
\tikzstyle{every node}=[font=\large]
\node [font=\large, color=red] at (2,-0.5) {$f_1$};
\node [font=\large, color=red] at (4,-0.5) {$f_3$};
\node [font=\large, color=red] at (6,-0.5) {$f_5$};
\node [font=\large, color=red] at (8,-0.5) {$f_7$};
\node [font=\large, color=orange] at (3,-1) {$f_2$};
\node [font=\large, color=orange] at (5,-1) {$f_4$};
\node [font=\large, color=orange] at (7,-1) {$f_6$};
\node [font=\large, color=black] at (9,-1) {$\dots$};
\node [font=\large, color=green] at (2,-1.5) {$f_1$};
\node [font=\large, color=green] at (4,-1.5) {$f_3$};
\node [font=\large, color=green] at (6,-1.5) {$f_5$};
\node [font=\large, color=green] at (8,-1.5) {$f_7$};
\node [font=\large, color=blue] at (3,-2) {$f_2$};
\node [font=\large, color=blue] at (5,-2) {$f_4$};
\node [font=\large, color=blue] at (7,-2) {$f_6$};
\node [font=\large, color=black] at (9,-2) {$\dots$};
\node [font=\large, color=violet] at (2,-2.5) {$f_1$};
\node [font=\large, color=violet] at (4,-2.5) {$f_3$};
\node [font=\large, color=violet] at (6,-2.5) {$f_5$};
\node [font=\large, color=violet] at (8,-2.5) {$f_7$};
\end{tikzpicture}
\end{center}
\noindent
Each $(2n+1)$-coloured partition such that odd parts have odd colours and even parts have even colours is in one-to-one correspondence with a frequency array.
To obtain a coloured partition of type $\mathrm{C}_n^{(1)}$, additional restrictions need to be imposed on the coloured partitions, and for this we need to first add two extra columns to the left of the frequency array. These consist of zeros and non-negative integers $k_0,\dots,k_n$, as shown below. For later reference, we also include the Dynkin diagram for $\mathrm{C}_n^{(1)}$:
\medskip
\begin{center}
\begin{tikzpicture}
\tikzstyle{every node}=[font=\large]
\node [font=\large] at (0,1.5) {$k_n$};
\node [font=\large, color=red] at (2,1.5) {$f_1$};
\node [font=\large, color=red] at (4,1.5) {$f_3$};
\node [font=\large, color=red] at (6,1.5) {$f_5$};
\node [font=\large, color=red] at (8,1.5) {$f_7$};
\node [font=\large] at (1,1) {$0$};
\node [font=\large, color=orange] at (3,1) {$f_2$};
\node [font=\large, color=orange] at (5,1) {$f_4$};
\node [font=\large, color=orange] at (7,1) {$f_6$};
\node [font=\large, color=black] at (9,1) {$\dots$};
\node [font=\large] at (4,0) {$\vdots$};
\node [font=\large] at (0,-1.5) {$k_1$};
\node [font=\large, color=green] at (2,-1.5) {$f_1$};
\node [font=\large, color=green] at (4,-1.5) {$f_3$};
\node [font=\large, color=green] at (6,-1.5) {$f_5$};
\node [font=\large, color=green] at (8,-1.5) {$f_7$};
\node [font=\large] at (1,-2) {$0$};
\node [font=\large, color=blue] at (3,-2) {$f_2$};
\node [font=\large, color=blue] at (5,-2) {$f_4$};
\node [font=\large, color=blue] at (7,-2) {$f_6$};
\node [font=\large, color=black] at (9,-2) {$\dots$};
\node [font=\large] at (0,-2.5) {$k_0$};
\node [font=\large, color=violet] at (2,-2.5) {$f_1$};
\node [font=\large, color=violet] at (4,-2.5) {$f_3$};
\node [font=\large, color=violet] at (6,-2.5) {$f_5$};
\node [font=\large, color=violet] at (8,-2.5) {$f_7$};

\draw[fill=black] (-3,-2.5) circle (0.1cm);
\draw[fill=black] (-3,-1.7) circle (0.1cm);
\draw[fill=black] (-3,-0.9) circle (0.1cm);
\draw[fill=black] (-3,-0.1) circle (0.1cm);
\draw[fill=black] (-3,0.7) circle (0.1cm);
\draw[fill=black] (-3,1.5) circle (0.1cm);
\draw (-3.1,-2.5)--(-3.1,-1.7);
\draw (-2.9,-2.5)--(-2.9,-1.7);
\draw (-3,-1.7)--(-3,-0.9);
\draw[dotted] (-3, -0.9)--(-3,-0.1);
\draw (-3, -0.1)--(-3, 0.7);
\draw (-3.1, 0.7)--(-3.1,1.5);
\draw (-2.9, 0.7)--(-2.9,1.5);
\draw (-3.2, -2.2)--(-3,-2)--(-2.8,-2.2);
\draw (-3.2, 1.2)--(-3,1)--(-2.8,1.2);
\draw (-3.5,-2.5) node {$\scriptstyle 0$};
\draw (-3.5,-1.7) node {$\scriptstyle 1$};
\draw (-3.5,-0.9) node {$\scriptstyle 2$};
\draw (-3.5,1.5) node {$\scriptstyle n$};
\end{tikzpicture}
\end{center}
\noindent
A path is a collection of $(2n+1)$ adjacent vertices where exactly one vertex in each row appears. 
The set of all possible paths on a frequency array is denoted by $\Omega$. 
We show two examples of paths for $n=2$: 
\begin{center}
\begin{tikzpicture}[scale=1.3]
\tikzstyle{every node}=[font=\large]
\filldraw[black,fill=gray!25!white] (0,1.5) circle (0.3cm);
\filldraw[black,fill=gray!25!white] (1,1) circle (0.3cm);
\filldraw[black,fill=gray!25!white] (0,0.5) circle (0.3cm);
\filldraw[black,fill=gray!25!white] (1,0) circle (0.3cm);
\filldraw[black,fill=gray!25!white] (2,-0.5) circle (0.3cm);
\filldraw[black,fill=yellow!40!white] (8,1.5) circle (0.3cm);
\filldraw[black,fill=yellow!40!white] (7,1) circle (0.3cm);
\filldraw[black,fill=yellow!40!white] (6,0.5) circle (0.3cm);
\filldraw[black,fill=yellow!40!white] (5,0) circle (0.3cm);
\filldraw[black,fill=yellow!40!white] (6,-0.5) circle (0.3cm);
\node [font=\large] at (0,1.5) {$k_2$};
\node [font=\large, color=red] at (2,1.5) {$f_1$};
\node [font=\large, color=red] at (4,1.5) {$f_3$};
\node [font=\large, color=red] at (6,1.5) {$f_5$};
\node [font=\large, color=red] at (8,1.5) {$f_7$};
\node [font=\large] at (1,1) {$0$};
\node [font=\large, color=orange] at (3,1) {$f_2$};
\node [font=\large, color=orange] at (5,1) {$f_4$};
\node [font=\large, color=orange] at (7,1) {$f_6$};
\node [font=\large, color=orange] at (9,1) {$\dots$};
\node [font=\large] at (0,0.5) {$k_1$};
\node [font=\large, color=green] at (2,0.5) {$f_1$};
\node [font=\large, color=green] at (4,0.5) {$f_3$};
\node [font=\large, color=green] at (6,0.5) {$f_5$};
\node [font=\large, color=green] at (8,0.5) {$f_7$};
\node [font=\large] at (1,0) {$0$};
\node [font=\large, color=blue] at (3,0) {$f_2$};
\node [font=\large, color=blue] at (5,0) {$f_4$};
\node [font=\large, color=blue] at (7,0) {$f_6$};
\node [font=\large, color=black] at (9,0) {$\dots$};
\node [font=\large] at (0,-0.5) {$k_0$};
\node [font=\large, color=violet] at (2,-0.5) {$f_1$};
\node [font=\large, color=violet] at (4,-0.5) {$f_3$};
\node [font=\large, color=violet] at (6,-0.5) {$f_5$};
\node [font=\large, color=violet] at (8,-0.5) {$f_7$};
\end{tikzpicture}
\end{center}
We define the size of a path $\mathfrak{p}$, denoted by $|\mathfrak{p}|$, as the sum of the non-negative integers in each vertex. 
As an example, if $\mathfrak{p}$ denotes the left-most path in the above figure, then $|\mathfrak{p}|=\violet{f_1}+0+k_1+0+k_2$. 
A coloured partition is called $(k_0,\dots,k_n)$-admissible if, for all paths $\mathfrak{p}$ in $\Omega$, $|\mathfrak{p}|\leq k_0+\dots+k_n$. 
For example, the following frequency array corresponds to a $(0,3,0)$-admissible partition:
\medskip
\begin{center}
\begin{tikzpicture}
\tikzstyle{every node}=[font=\large]
\node [font=\large] at (0,1.5) {$0$};
\node [font=\large, color=red] at (2,1.5) {$0$};
\node [font=\large, color=red] at (4,1.5) {$1$};
\node [font=\large, color=red] at (6,1.5) {$0$};
\node [font=\large, color=red] at (8,1.5) {$0$};
\node [font=\large] at (1,1) {$0$};
\node [font=\large, color=orange] at (3,1) {$0$};
\node [font=\large, color=orange] at (5,1) {$1$};
\node [font=\large, color=orange] at (7,1) {$2$};
\node [font=\large, color=black] at (9,1) {$\dots$};
\node [font=\large] at (0,0.5) {$3$};
\node [font=\large, color=green] at (2,0.5) {$1$};
\node [font=\large, color=green] at (4,0.5) {$0$};
\node [font=\large, color=green] at (6,0.5) {$0$};
\node [font=\large, color=green] at (8,0.5) {$0$};
\node [font=\large] at (1,0) {$0$};
\node [font=\large, color=blue] at (3,0) {$0$};
\node [font=\large, color=blue] at (5,0) {$0$};
\node [font=\large, color=blue] at (7,0) {$1$};
\node [font=\large, color=black] at (9,0) {$\dots$};
\node [font=\large] at (0,-0.5) {$0$};
\node [font=\large, color=violet] at (2,-0.5) {$0$};
\node [font=\large, color=violet] at (4,-0.5) {$1$};
\node [font=\large, color=violet] at (6,-0.5) {$0$};
\node [font=\large, color=violet] at (8,-0.5) {$0$};
\end{tikzpicture}
\end{center}

\noindent
We may now define the first family of coloured partitions from \cite{CMPP}.
Fix non-negative integers $k_0,\dots,k_n$. 
Then, a $\mathrm{C}_n^{(1)}$ partition of type $(k_0,\dots,k_n)$ is a $(2n+1)$-coloured partition $\lambda$ such that odd parts have odd colours, even parts have even colours and such that its augmented frequency array has no paths of size exceeding $k_0+\dots+k_n$.
Let $\mathrm{C}_{(k_0,\dots,k_n)}$ be the set of all such
coloured partitions.
The choice of notation for this partition set is intentional to highlight the conjectured connection these coloured partitions have with the representation theory of $\cc_n^{(1)}$. 
The coloured partitions in $\mathrm{C}_{(k_0,\dots,k_n)}$ possess a $\z_2$-symmetry in that swapping rows $i$ and $2n+2-i$ for each $1\leq i\leq n$, and replacing $k_j$ by $k_{n-j}$ for $0\leq j\leq n$, corresponds to the frequency array of the same partition (up to recolouring).
This $\z_2$-symmetry for $\mathrm{C}_{(k_0,\dots,k_n)}$ reflects the $\z_2$-automorphism of the Dynkin diagram of $\cc_n^{(1)}$ where $\alpha_i\mapsto\alpha_{n-i}$ for $0\leq i\leq n$.

Through a computer experiment which enumerated partitions in $\mathrm{C}_{(k_0,\dots,k_n)}(N)$ for small ranks $n$ and $N\leq20$, CMPP observed that the corresponding generating function for $\mathrm{C}_{(k_0,\dots,k_n)}$ matched the principally specialised character of the $\cc_n^{(1)}$ standard module $L(k_0\Lambda_0+\dots+k_n\Lambda_n)$. 
This led them to make the following conjecture.

\begin{conjecture}[\!{\cite[Conjecture 3.3]{CMPP}}]
\label{cmppcn}
Let $k_0,\dots,k_n$ be non-negative integers, $n\geq1$ and let $\phi_1(\chi_{\Lambda})$ be the principally specialised character of the $\cc_n^{(1)}$ standard module $L(\Lambda)$ of highest weight $\Lambda=k_0\Lambda_0+\dots+k_n\Lambda_n$. 
Then
\begin{equation}
\label{cmppeq}
\sum_{\lambda\in \mathrm{C}_{(k_0,\dots,k_n)}}q^{|\lambda|}=\phi_{1}(\chi_{\Lambda}).
\end{equation}
\end{conjecture}

The right-hand side of \eqref{cmppeq} has an explicit product form given by \eqref{prinCn1}. 
However, CMPP do not state this form of $\phi_1(\chi_{\Lambda})$, instead giving a description using congruence triangles~\cite[p.~2--3]{CMPP}. 
Taking $k_0=1$, $k_j=0$ for $1\leq j\leq n$ and $n\mapsto n-1$ in \eqref{cmppcn} recovers the $i=1$ case of the product side from the Andrews--Bressoud identities in \eqref{ab}. 
For the $\mathrm{C}_n^{(1)}$ standard module $L(\Lambda_0)$ where $n\mapsto n-1$, by \eqref{prinCn1} we have that
\begin{align*}
\phi_1(\chi_{\Lambda_0})&=\frac{(q^{n+1};q^{2n+2})_{\infty}(q^{2n+2};q^{2n+2})^{n-1}_{\infty}}{(q;q^2)_{\infty}(q;q)^{n-1}_{\infty}}\prod_{i=1}^{n-1}\theta(q^{n-i};q^{n+1})\prod_{1\leq i<j\leq n-1}\theta(q^{j-i},q^{2n-i-j};q^{2n+2}).
\end{align*}
Then, after significant simplification of the theta functions, we find that
\[
\sum_{\lambda\in C_{(1,0,\dots,0)}}q^{|\lambda|}=\frac{(q^2,q^{2n},q^{2n+2};q^{2n+2})_{\infty}}{(q;q)_{\infty}},
\]
where $(k_0,k_1,\dots,k_{n-1})=(1,0,\dots,0)$.
CMPP remark that the CMPP conjecture for $n=k=1$ is an equivalent formulation to the statement of the two Capparelli identities in Theorems~\ref{capthm1} and~\ref{capthm2} respectively~\cite[Remark 3.4]{CMPP}. 
This is despite the fact that Capparelli's identities are for $\mathrm{A}_2^{(2)}$ standard modules and not $\mathrm{C}_1^{(1)}\cong\mathrm{A}_1^{(1)}$. 
The equivalence arises from the linear independence of certain spanning sets for $L(\Lambda_0)$ and $L(\Lambda_1)$, see~\cite[p.~6]{CMPP} and~\cite{MP99} for details.
We stress that the corresponding $q$-series and combinatorial identities for $C_{(1,0)}$ and $C_{(0,1)}$ are not the same as those for $C_1$ and $C_2$ in Capparelli's identities.
Dousse and Konan \cite{DK22} used perfect crystals to give a combinatorial proof of Conjecture \ref{cmppcn} for all level-$1$ $\cc_n^{(1)}$ standard modules. 
Primc and Trup\v{c}evi\'c \cite{pt24} used Lie theory to prove Conjecture \ref{cmppcn} for all standard modules of the form $L(k\Lambda_0)$ by studying bases of Feigen--Stoyanovsky subspaces of $\cc_{2n}^{(1)}$.

For $\Lambda=k\Lambda_0$, Conjecture \ref{cmppcn} may be reformulated in terms of Hall--Littlewood polynomials using \eqref{BWcharC}. 
Applying $\phi_1$ to both sides of \eqref{BWcharC} and using the symmetry and homogeneity of the Hall--Littlewood polynomials yields~\cite[p.~17]{GOW16}
\begin{align*}
\phi_1(\chi_{k\Lambda_0})&=\sum_{\substack{\lambda \\[1pt] \lambda_1\leq k}}q^{2n|\lambda|}P'_{2\lambda}\big(q^{n-1/2},q^{1/2-n},\dots,q^{1/2},q^{-1/2};q^{2n}\big)\\
&=\sum_{\substack{\lambda \\[1pt] \lambda_1\leq k}}q^{2n|\lambda|}P'_{2\lambda}\big(q^{1/2-n},q^{3/2-n},\dots,q^{n-1/2};q^{2n}\big)\\
&=\sum_{\substack{\lambda \\[1pt] \lambda_1\leq k}}q^{|\lambda|}P'_{2\lambda}\big(1,q,\dots,q^{2n-1};q^{2n}\big)\\
&=\sum_{\substack{\lambda \\[1pt] \lambda_1\leq k}}q^{|\lambda|}P_{2\lambda}\big(1,q,q^2,\dots;q^{2n}\big),
\end{align*}
where in the last step we have used \eqref{PP'}. 
Since $\phi_1(\chi_{k\Lambda_0})$ is also the right-hand side of Conjecture \ref{cmppcn}, the truth of this conjecture implies that
\begin{equation}
\label{singlehLCkl0}
\sum_{\lambda\in\mathrm
C_{(k,0,\dots,0)}}q^{|\lambda|}=\sum_{\substack{\lambda \\[1pt] \lambda_1\leq k}}q^{|\lambda|}P_{2\lambda}\big(1,q,q^2,\dots;q^{2n}\big).
\end{equation}
The work of Primc and Trup\v{c}evi\'c \cite{pt24} implies that \eqref{singlehLCkl0} is now a theorem, although the following bivariate generalisation of \eqref{singlehLCkl0}, conjectured by Kanade \emph{et al.} \cite[Conjecture 4.7]{KRTW}, is still open:
\begin{equation}
\label{bihlckl0}
\sum_{\lambda\in \mathrm{C}_{(k,0,\dots,0)}}z^{\ell(\lambda)}q^{|\lambda|}\?\sum_{\substack{\lambda \\[1pt] \lambda_1\leq k}}(zq)^{|\lambda|}P_{2\lambda}\big(1,q,q^2,\dots;q^{2n}\big).
\end{equation}
Combining the right-hand side of \eqref{singlehLCkl0} with the product form of $\phi_1(\chi_{k\Lambda_0})$ given by \eqref{prinCn1} recovers the known $\mathrm{C}_n^{(1)}$ Rogers--Ramanujan type identity
\cite[Theorem~1.2]{GOW16}
\begin{align*}
\sum_{\substack{\lambda \\[1pt] \lambda_1\leq k}}q^{|\lambda|}P_{2\lambda}\big(1,q,q^2,\dots;q^{2n}\big)&=
\frac{(q^{k+n+1};q^{k+n+1})_{\infty}(q^{2k+2n+2};q^{2k+2n+2})^{n-1}_{\infty}}{(q;q^2)_{\infty}(q;q)^n_{\infty}}\\[2mm]
&\quad\times\prod_{i=1}^n\theta(q^i;q^{k+n+1})\prod_{1\leq i<j\leq n}\theta(q^{j-i},q^{i+j};q^{2k+2n+2}).
\end{align*}

Primc and Trup\v{c}evi\'c \cite{pt24} observed that the CMPP conjecture for $\mathrm{C}_n^{(1)}$ can be lifted from the principally specialised character to the full character by weighting the partitions in $C_{(k_0,\dots,k_n)}$. 
We give an equivalent but slightly different description of how this is done in \cite{pt24}.
Let $x_i=e^{-\alpha_i}$ for $i=0,\dots,n$ and extend this to $i\in\z$ as follows: 
\begin{equation}
\label{defxiC}
x_i=\begin{cases}
x_{2n-i}&\text{if $n+1\leq i\leq 2n$,}\\  
x_j&\text{if $i\equiv j\pmod{2n}$.}
\end{cases}
\end{equation}
Let $x_{i,j}=x_ix_{i+1}\cdots x_j$ for $i\leq j$. 
Then vertex $(i,j)$ of the frequency array is assigned the weight $w_{i,j}$, where for $1\leq i\leq 2n+1$ and $i\equiv j\pmod{2}$,
\begin{equation}
\label{typeCweight}
w_{i,j}=x_{n+1-\frac{1}{2}(j+i),~n+\frac{1}{2}(j-i)}.
\end{equation}
The resulting weighted frequency array for the $\mathrm{C}_{(k_0,\dots,k_n)}$ partitions is illustrated below, with the row and column numbers of the array labelled by \cyan{cyan} and \gold{gold} respectively:

\begin{center}
\begin{tikzpicture}[scale=0.85]
\tikzstyle{every node}=[font=\large]
\node [font=\large] at (-2.75,3)
{$\textit{\cyan{Row}/\gold{Column}}$};
\draw (-4.5,2.5)--(11,2.5);
\draw (-1,3.5)--(-1,-6.5);
\node [font=\large] at (-2.75,2) {\textit{\cyan{1}}};
\node [font=\large] at (-2.75,1) {\textit{\cyan{2}}};
\node [font=\large] at (-2.75,-0.5) {\textit{\cyan{$\vdots$}}};
\node [font=\large] at (-2.75,-2) {\textit{\cyan{$2n-3$}}};
\node [font=\large] at (-2.75,-3) {\textit{\cyan{$2n-2$}}};
\node [font=\large] at (-2.75,-4) {\textit{\cyan{$2n-1$}}};
\node [font=\large] at (-2.75,-5) {\textit{\cyan{$2n$}}};
\node [font=\large] at (-2.75,-6) {\textit{\cyan{$2n+1$}}};
\node [font=\large] at (3.5,3) {\textit{\gold{$1$}}};
\node [font=\large] at (5.25,3) {\textit{\gold{$2$}}};
\node [font=\large] at (7,3) {\textit{\gold{$3$}}};
\node [font=\large] at (8.75,3) {\textit{\gold{$4$}}};
\node [font=\large] at (0,2) {$k_n$};
\node [font=\large, color=black] at (3.5,2) {$x_{n,n}$};
\node [font=\large, color=black] at (7,2) {$x_{n-1,n+1}$};
\node [font=\large, color=black] at (10.5,2) {$\dots$};
\node [font=\large] at (1.75,1) {$0$};
\node [font=\large, color=black] at (5.25,1) {$x_{n-1,n}$};
\node [font=\large, color=black] at (8.75,1) {$x_{n-2,n+1}$};
\node [font=\large] at (0,0) {$\vdots$};
\node [font=\large] at (3.5,0) {$\vdots$};
\node [font=\large] at (7,0) {$\vdots$};
\node [font=\large] at (1.75,-1) {$\vdots$};
\node [font=\large] at (5.25,-1) {$\vdots$};
\node [font=\large] at (8.75,-1) {$\vdots$};
\node [font=\large] at (0,-2) {$k_2$};
\node [font=\large, color=black] at (3.5,-2) {$x_{2,2}$};
\node [font=\large, color=black] at (7,-2) {$x_{1,3}$};
\node [font=\large, color=black] at (10.5,-2) {$\dots$};
\node [font=\large] at (1.75,-3) {$0$};
\node [font=\large, color=black] at (5.25,-3) {$x_{1,2}$};
\node [font=\large, color=black] at (8.75,-3) {$x_{0,3}$};
\node [font=\large] at (0,-4) {$k_1$};
\node [font=\large, color=black] at (3.5,-4) {$x_{1,1}$};
\node [font=\large, color=black] at (7,-4) {$x_{0,2}$};
\node [font=\large, color=black] at (10.5,-4) {$\dots$};
\node [font=\large] at (1.75,-5) {$0$};
\node [font=\large, color=black] at (5.25,-5) {$x_{0,1}$};
\node [font=\large, color=black] at (8.75,-5) {$x_{-1,2}$};
\node [font=\large] at (0,-6) {$k_0$};
\node [font=\large, color=black] at (3.5,-6) {$x_{0,0}$};
\node [font=\large, color=black] at (7,-6) {$x_{-1,1}$};
\node [font=\large, color=black] at (10.5,-6) {$\dots$};
\end{tikzpicture}
\end{center} 
Observe that each weighted vertex in column $j$ is a monomial of degree $j$, and each $\lambda\in\mathrm{C}_{(k_0,\dots,k_n)}$ now contributes
\[
\prod_{i=1}^{2n+1}\prod_{j\geq1}(w_{i,j})^{f_j^{(i)}}
\]
to the weighted generating function for $\mathrm{C}_{(k_0,\dots,k_n)}$. 
Under principal specialisation $x_i\mapsto q$ for $0\leq i\leq n$,
\[
\prod_{i=1}^{2n+1}\prod_{j\geq1}(w_{i,j})^{f_j^{(i)}}=\prod_{i=1}^{2n+1}\prod_{j\geq1}q^{jf_j^{(i)}}=q^{|\lambda|}.
\]
which matches the contribution in the unweighted case. 
As an example, for $n=2$ the $\mathrm{C}_{(0,1,1)}$ partition with frequency array below contributes $x_0^2x_1^9x_2^5=e^{-2\alpha_0-9\alpha_1-5\alpha_2}$ to the weighted generating function for $\mathrm{C}_{(0,1,1)}$:
\medskip
\begin{center}
\begin{tikzpicture}
\tikzstyle{every node}=[font=\large]
\node [font=\large] at (0,1.5) {$1$};
\node [font=\large, color=red] at (2,1.5) {$0$};
\node [font=\large, color=red] at (4,1.5) {$0$};
\node [font=\large, color=red] at (6,1.5) {$0$};
\node [font=\large, color=red] at (8,1.5) {$0$};
\node [font=\large] at (1,1) {$0$};
\node [font=\large, color=orange] at (3,1) {$2$};
\node [font=\large, color=orange] at (5,1) {$0$};
\node [font=\large, color=orange] at (7,1) {$0$};
\node [font=\large, color=black] at (9,1) {$\dots$};
\node [font=\large] at (0,0.5) {$1$};
\node [font=\large, color=green] at (2,0.5) {$0$};
\node [font=\large, color=green] at (4,0.5) {$0$};
\node [font=\large, color=green] at (6,0.5) {$1$};
\node [font=\large, color=green] at (8,0.5) {$0$};
\node [font=\large] at (1,0) {$0$};
\node [font=\large, color=blue] at (3,0) {$0$};
\node [font=\large, color=blue] at (5,0) {$0$};
\node [font=\large, color=blue] at (7,0) {$0$};
\node [font=\large, color=black] at (9,0) {$\dots$};
\node [font=\large] at (0,-0.5) {$0$};
\node [font=\large, color=violet] at (2,-0.5) {$0$};
\node [font=\large, color=violet] at (4,-0.5) {$0$};
\node [font=\large, color=violet] at (6,-0.5) {$0$};
\node [font=\large, color=violet] at (8,-0.5) {$1$};
\end{tikzpicture}
\end{center}
The lifted CMPP conjecture may be stated as follows.

\begin{conjecture}[Primc and Trup\v{c}evi\'c]
\label{weightconjc}
For non-negative integers $k_0,\dots,k_n$, let $\chi_{\Lambda}$ be the character of the $\cc_n^{(1)}$ standard module $L(\Lambda)$ of highest weight $\Lambda=k_0\Lambda_0+\dots+k_n\Lambda_n$. 
Let $x_i=e^{-\alpha_i}$ for $0\leq i\leq n$ and extend the $x_i$ to all $i\in\z$ as in \eqref{defxiC}. 
Let $x_{i,j}=x_ix_{i+1}\cdots x_j$ for $i\leq j$ and denote by $w_{i,j}$ the weight of vertex $(i,j)$ in the weighted frequency array as described in \eqref{typeCweight}. 
Then
\[
\chi_{\Lambda}=\sum_{\lambda\in\mathrm{C}_{(k_0,\dots,k_n)}}\prod_{i=1}^{2n+1}\prod_{j\geq 1}(w_{i,j})^{f_j^{(i)}}.
\]
\end{conjecture}

This is proved for $\Lambda=k\Lambda_0$ by Primc and Trup\v{c}evi\'c~\cite[Theorem~2.1]{pt24} and for all level-$1$ representations, i.e., for $\Lambda=\Lambda_i$ for $0\leq i\leq n$, by Dousse and Konan~\cite{DK22}.

Recall that by \eqref{BWcharC} the character $\chi_{k\Lambda_0}$ can be expressed as a sum over modified Hall--Littlewood polynomials. 
This implies that the left-hand side of Conjecture~\ref{weightconjc} for $\Lambda=k\Lambda_0$ can be replaced with the `Littlewood-type' sum appearing in \eqref{BWcharC}.
This leads to a weighted analogue of Equation~\eqref{singlehLCkl0} with the following conjectural bivariate generalisation.

\begin{conjecture}
\label{hlconjweightC}
Let the $x_i$ be as in Conjecture \ref{weightconjc}, and set
$t=x_0x_1^2x_2^2\cdots x^2_{n-1}x_n$ and $y_i=x_i\cdots x_{n-1}x_n^{1/2}$ for $1\leq i\leq n$.
Then
\[
\sum_{\lambda\in\mathrm{C}_{(k,0,\dots,0)}}\prod_{i=1}^{2n+1}\prod_{j\geq 1}(z \,w_{i,j})^{f_j^{(i)}}
\?\sum_{\substack{\lambda \\[1pt] \lambda_1\leq k}}(zt)^{|\lambda|}P'_{2\lambda}(y_1,y_1^{-1},\dots,y_n,y_n^{-1};t).
\]
\end{conjecture}
\noindent
By the same argument discussed under Theorem~\ref{hlthmC}, the summand expression on the right-hand side depends only on even powers of $e^{-\alpha_n/2}$. For $z=1$, Conjecture \ref{hlconjweightC} is true due to~\cite[Theorem~2.1]{pt24}.

\section{\texorpdfstring{Coloured partitions of type $\mathrm{A}_{2n}^{(2)}$}{Coloured partitions of type A2n(2)}}\label{CMPPA2n2}

The second family of coloured partitions studied in \cite{CMPP} consists of $n$-coloured partitions with frequency restrictions based on a frequency array different from that of the first family. 
In this section, we fix the colour set $\mathcal{C}=\{n\succ n-1\dots\succ 2\succ 1\}$ and identify it with the colours $\text{\violet{violet}}\succ\text{\blue{blue}}\succ\dots\succ\text{\orange{orange}}\succ\text{\red{red}}$. 
For an $n$-coloured partition $\lambda$ we define a frequency array of $2n$ rows where each pair of consecutive rows is assigned a distinct colour. 
The first two rows are assigned colour 1, the next two rows are assigned colour 2, etcetera. 
The $j$th column contains the frequencies $f_j$ for each of the $n$ colours. 
To illustrate an example, for $n=2$ we have the following array
\begin{center}
\begin{tikzpicture}
\tikzstyle{every node}=[font=\large]
\node [font=\large, color=red] at (2,-0.5) {$f_1$};
\node [font=\large, color=red] at (4,-0.5) {$f_3$};
\node [font=\large, color=red] at (6,-0.5) {$f_5$};
\node [font=\large, color=red] at (8,-0.5) {$f_7$};
\node [font=\large, color=red] at (3,-1) {$f_2$};
\node [font=\large, color=red] at (5,-1) {$f_4$};
\node [font=\large, color=red] at (7,-1) {$f_6$};
\node [font=\large, color=black] at (9,-1) {$\dots$};
\node [font=\large, color=orange] at (2,-1.5) {$f_1$};
\node [font=\large, color=orange] at (4,-1.5) {$f_3$};
\node [font=\large, color=orange] at (6,-1.5) {$f_5$};
\node [font=\large, color=orange] at (8,-1.5) {$f_7$};
\node [font=\large, color=orange] at (3,-2) {$f_2$};
\node [font=\large, color=orange] at (5,-2) {$f_4$};
\node [font=\large, color=orange] at (7,-2) {$f_6$};
\node [font=\large, color=black] at (9,-2) {$\dots$};
\end{tikzpicture}
\end{center}
Each $n$-coloured partition is in one-to-one correspondence with a frequency array of this kind.
To get a coloured partition of type $\mathrm{A}_{2n}^{(2)}$, we impose further restrictions on these $n$-coloured partitions similar to those for $\mathrm{C}_{(k_0,\dots,k_n)}$. 
We add two extra columns to the left of the frequency array consisting of zeros and non-negative integers $k_0,\dots,k_n$, as shown below. 
We include the Dynkin diagram of $\mathrm{A}_{2n}^{(2)}$ for later discussion.

\begin{center}
\begin{tikzpicture}
\tikzstyle{every node}=[font=\large]
\node [font=\large] at (0,1.5) {$k_n$};
\node [font=\large, color=red] at (2,1.5) {$f_1$};
\node [font=\large, color=red] at (4,1.5) {$f_3$};
\node [font=\large, color=red] at (6,1.5) {$f_5$};
\node [font=\large, color=red] at (8,1.5) {$f_7$};
\node [font=\large] at (1,1) {$0$};
\node [font=\large, color=red] at (3,1) {$f_2$};
\node [font=\large, color=red] at (5,1) {$f_4$};
\node [font=\large, color=red] at (7,1) {$f_6$};
\node [font=\large, color=black] at (9,1) {$\dots$};
\node [font=\large] at (4,0) {$\vdots$};
\node [font=\large] at (0,-1.5) {$k_2$};
\node [font=\large, color=blue] at (2,-1.5) {$f_1$};
\node [font=\large, color=blue] at (4,-1.5) {$f_3$};
\node [font=\large, color=blue] at (6,-1.5) {$f_5$};
\node [font=\large, color=blue] at (8,-1.5) {$f_7$};
\node [font=\large] at (1,-2) {$0$};
\node [font=\large, color=blue] at (3,-2) {$f_2$};
\node [font=\large, color=blue] at (5,-2) {$f_4$};
\node [font=\large, color=blue] at (7,-2) {$f_6$};
\node [font=\large, color=black] at (9,-2) {$\dots$};
\node [font=\large] at (0,-2.5) {$k_1$};
\node [font=\large, color=violet] at (2,-2.5) {$f_1$};
\node [font=\large, color=violet] at (4,-2.5) {$f_3$};
\node [font=\large, color=violet] at (6,-2.5) {$f_5$};
\node [font=\large, color=violet] at (8,-2.5) {$f_7$};
\node [font=\large] at (1,-3) {$k_0$};
\node [font=\large, color=violet] at (3,-3) {$f_2$};
\node [font=\large, color=violet] at (5,-3) {$f_4$};
\node [font=\large, color=violet] at (7,-3) {$f_6$};
\node [font=\large, color=black] at (9,-3) {$\dots$};
\draw[fill=black] (-3,-3) circle (0.1cm);
\draw[fill=black] (-3,-2.1) circle (0.1cm);
\draw[fill=black] (-3,-1.2) circle (0.1cm);
\draw[fill=black] (-3,-0.3) circle (0.1cm);
\draw[fill=black] (-3,0.6) circle (0.1cm);
\draw[fill=black] (-3,1.5) circle (0.1cm);
\draw (-3.1,-3)--(-3.1,-2.1);
\draw (-2.9,-3)--(-2.9,-2.1);
\draw (-3,-2.1)--(-3,-1.2);
\draw[dotted] (-3, -1.2)--(-3,-0.3);
\draw (-3, -0.3)--(-3, 0.6);
\draw (-3.1, 0.6)--(-3.1,1.5);
\draw (-2.9, 0.6)--(-2.9,1.5);
\draw (-3.2, -2.4)--(-3,-2.6)--(-2.8,-2.4);
\draw (-3.2, 1.2)--(-3,1)--(-2.8,1.2);
\draw (-3.5,-3) node {$\scriptstyle 0$};
\draw (-3.5,-2.1) node {$\scriptstyle 1$};
\draw (-3.5,-1.2) node {$\scriptstyle 2$};
\draw (-3.5,1.5) node {$\scriptstyle n$};
\end{tikzpicture}
\end{center}
The second family of coloured partitions is defined as follows. 
For non-negative integers $k_0,\dots,k_n$, an $\mathrm{A}_{2n}^{(2)}$ partition of type $(k_0,\dots,k_n)$ is an $n$-coloured partition $\lambda$ such that its augmented frequency array has no paths of size exceeding $k_0+\dots+k_n$.
Let $\mathrm{A}_{(k_0,\dots,k_n)}$ be the set of all such partitions.
Unlike the $\mathrm{C}_{(k_0,\dots,k_n)}$ partitions, the $\mathrm{A}_{(k_0,\dots,k_n)}$ partitions do not have any row symmetry. 
This reflects the asymmetry of the Dynkin diagram of $\mathrm{A}_{2n}^{(2)}$.
These partitions are conjecturally related to the representation theory of $\mathrm{A}_{2n}^{(2)}$.
We remark that CMPP at the time saw ``no obvious connection to the representation theory of affine Lie algebras" for this family of partitions when $n>1$ \cite[p.~1]{CMPP}. 
This was only later resolved by Kanade \emph{et al.} \cite{KRTW} who pointed out a connection with $\phi_{\mathrm{A}}$-specialised characters of $\mathrm{A}_{2n}^{(2)}$ standard modules.
A similar statement to Conjecture~\ref{cmppcn} thus exists for the $\mathrm{A}_{(k_0,\dots,k_n)}$ partitions. 

\begin{conjecture}[{\!\cite[Conjecture 1.3]{KRTW}}]
\label{cmppA}
For non-negative integers $k_0,\dots,k_n$ with $n\geq1$, let $L(\Lambda)$ be the $\aaa_{2n}^{(2)}$ standard module of highest weight $\Lambda=2k_0\Lambda_0+k_1\Lambda_1+\dots+k_n\Lambda_n$. 
Then
\[
\sum_{\lambda\in \aaa_{(k_0,\dots,k_n)}}q^{|\lambda|}=\phi_{\aaa}(\chi_{\Lambda}).
\]
\end{conjecture}

We stress that this is not how CMPP originally posed the conjecture.
Instead of stating the explicit product for $\phi_{\mathrm{A}}(\chi_{\Lambda})$ as given in \eqref{phiA}, they gave a recursive procedure in terms of the $k_i$ for determining the right-hand side. 
For $n=1$, however, CMPP did provide a proof and Lie-theoretic interpretation. 
They noticed that the restrictions on $\mathrm{A}_{(k_0,k_1)}$ coloured partitions of size $N$ are equivalent to those defining the set $A_{k_0+k_1,k_1}(N)$ in Gordon's partition theorem stated in Theorem~\ref{gorcom}.
This implies that the generating function for $\mathrm{A}_{(k_0,k_1)}$ admits the product form $(q^{k_1+1},q^{2k_0+k_1+2},q^{2k_0+2k_1+3};q^{2k_0+2k_1+3})_{\infty}/(q;q)_{\infty}$, which is also $\Pr((2k_0+k_1+1)\Lambda_0+k_1\Lambda_1)$ for the affine Lie algebra $\mathrm{A}_1^{(1)}$, see~\eqref{Eq_LM78}.

Conjecture~\ref{cmppA} can be rewritten in terms of Hall--Littlewood polynomials for the $\mathrm{A}_{2n}^{(2)}$ standard modules $L(2k\Lambda_0)$ and $L(k\Lambda_n)$. 
In the same manner as shown for type $\mathrm{C}_n^{(1)}$, but instead applying $\phi_{\mathrm{A}}$ to \eqref{BWcharA1} and \eqref{BWcharA2}, we obtain
\begin{subequations}
\begin{align}
\label{HLakl0}
\sum_{\lambda\in \mathrm{A}_{(k,0,\dots,0)}}q^{|\lambda|}&\?\sum_{\substack{\lambda \\[1pt] \lambda_1\leq k}}q^{2|\lambda|}P_{2\lambda}\big(1,q,q^2,\dots;q^{2n-1}\big)
\intertext{and}
\label{HLakln}
\sum_{\lambda\in \mathrm{A}_{(0,0,\dots,k)}}q^{|\lambda|}&\?\sum_{\substack{\lambda \\[1pt] \lambda_1\leq k}}q^{|\lambda|}P_{2\lambda}\big(1,q,q^2,\dots;q^{2n-1}\big).
\end{align}
\end{subequations}
Kanade \emph{et al.} \cite{KRTW} conjecture the following bivariate generalisations of \eqref{HLakl0} and \eqref{HLakln}, which are proved for $k=1$:
\begin{subequations}
\begin{align}
\label{bihlakl0}
\sum_{\lambda\in \mathrm{A}_{(k,0,\dots,0)}}z^{\ell(\lambda)}q^{|\lambda|}&\?\sum_{\substack{\lambda \\[1pt] \lambda_1\leq k}}(zq^2)^{|\lambda|}P_{2\lambda}\big(1,q,q^2,\dots;q^{2n-1}\big),\\
\label{bihlakln}
\sum_{\lambda\in \mathrm{A}_{(0,\dots,0,k)}}z^{\ell(\lambda)}q^{|\lambda|}&\?\sum_{\substack{\lambda \\[1pt] \lambda_1\leq k}}(zq)^{|\lambda|}P_{2\lambda}\big(1,q,q^2,\dots;q^{2n-1}\big).
\end{align}
\end{subequations}
Using the product forms of $\phi_{\mathrm{A}}(\chi_{2k\Lambda_0})$ and $\phi_{\mathrm{A}}(\chi_{k\Lambda_n})$ from \eqref{phiA} in \eqref{HLakl0} and \eqref{HLakln}, we recover the $\mathrm{A}_{2n}^{(2)}$ Rogers--Ramanujan type identities
\begin{align*}
\sum_{\substack{\lambda \\[1pt] \lambda_1\leq k}}q^{2|\lambda|}P_{2\lambda}\big(1,q,q^2,\dots;q^{2n-1}\big)&=\frac{(q^{2k+2n+1};q^{2k+2n+1})_{\infty}^n}{(q;q)_{\infty}^n}\prod_{i=1}^n\theta(q^i;q^{2k+2n+1})\\
&\quad\times\prod_{1\leq i<j\leq n}\theta(q^{j-i},q^{i+j};q^{2k+2n+1})
\intertext{and}
\sum_{\substack{\lambda \\[1pt] \lambda_1\leq k}}q^{|\lambda|}P_{2\lambda}\big(1,q,q^2,\dots;q^{2n-1}\big)&=\frac{(q^{2k+2n+1};q^{2k+2n+1})_{\infty}^n}{(q;q)_{\infty}^n}\prod_{i=1}^n\theta(q^{i+k};q^{2k+2n+1})\\[1mm]
&\quad\times\prod_{1\leq i<j\leq n}\theta(q^{j-i},q^{i+j-1};q^{2k+2n+1})
\end{align*}
from \cite[Theorem~1.1]{GOW16}.

In light of the lifting of the CMPP conjecture for type $\mathrm{C}_n^{(1)}$, it is natural to ask if the same may be done for type $\mathrm{A}_{2n}^{(2)}$. 
While an analogous weighting procedure does (conjecturally) exist, the corresponding representation-theoretic object is $\chi^{-}_{\Lambda}$ for $\mathrm{A}_{2n}^{(2)}$ as described in \eqref{chiminusA} and not the full character $\chi_{\Lambda}$.  
We will now describe the $\mathrm{A}_{2n}^{(2)}$ weighted frequency array. 
Define $x_i=e^{-\alpha_i}$ for $i=1,\dots,n$ and extend the definition of $x_i$ to $i\in\z$ in the following way: 
\begin{equation}
\label{defxiA}
x_i=\begin{cases}
x_{2n-i}&\text{if $n+1\leq i\leq 2n-1$,}\\
x_j&\text{if $i\equiv j\pmod{2n-1}$.}
\end{cases}
\end{equation}
Let $x_{i,j}=x_ix_{i+1}\cdots x_j$ for $i\leq j$.
Then, assign the weight $w_{i,j}$ to vertex $(i,j)$ of the frequency array for $\mathrm{A}_{(k_0,\dots,k_n)}$ as follows. 
For $1\leq i\leq 2n$ and $i\equiv j\pmod{2}$,
\begin{equation}
\label{typeAweight}
w_{i,j}=x_{n+1-\frac{1}{2}(j+i),~n+\frac{1}{2}(j-i)}.
\end{equation}
Below is the resulting weighted frequency array for the $\mathrm{A}_{(k_0,\dots,k_n)}$ partitions, with the row and column numbers again labelled by \cyan{cyan} and \gold{gold} respectively:
\begin{center}
\begin{tikzpicture}[scale=0.9]
\tikzstyle{every node}=[font=\large]
\node [font=\large] at (-2.75,3)
{$\textit{\cyan{Row}/\gold{Column}}$};
\draw (-4.5,2.5)--(11,2.5);
\draw (-1,3.5)--(-1,-5.5);
\node [font=\large] at (-2.75,2) {\textit{\cyan{1}}};
\node [font=\large] at (-2.75,1) {\textit{\cyan{2}}};
\node [font=\large] at (-2.75,-0.5) {\textit{\cyan{$\vdots$}}};
\node [font=\large] at (-2.75,-2) {\textit{\cyan{$2n-3$}}};
\node [font=\large] at (-2.75,-3) {\textit{\cyan{$2n-2$}}};
\node [font=\large] at (-2.75,-4) {\textit{\cyan{$2n-1$}}};
\node [font=\large] at (-2.75,-5) {\textit{\cyan{$2n$}}};
\node [font=\large] at (3.5,3) {\textit{\gold{$1$}}};
\node [font=\large] at (5.25,3) {\textit{\gold{$2$}}};
\node [font=\large] at (7,3) {\textit{\gold{$3$}}};
\node [font=\large] at (8.75,3) {\textit{\gold{$4$}}};
\node [font=\large] at (0,2) {$k_n$};
\node [font=\large, color=black] at (3.5,2) {$x_{n,n}$};
\node [font=\large, color=black] at (7,2) {$x_{n-1,n+1}$};
\node [font=\large, color=black] at (10.5,2) {$\dots$};
\node [font=\large] at (1.75,1) {$0$};
\node [font=\large, color=black] at (5.25,1) {$x_{n-1,n}$};
\node [font=\large, color=black] at (8.75,1) {$x_{n-2,n+1}$};
\node [font=\large] at (0,0) {$\vdots$};
\node [font=\large] at (3.5,0) {$\vdots$};
\node [font=\large] at (7,0) {$\vdots$};
\node [font=\large] at (1.75,-1) {$\vdots$};
\node [font=\large] at (5.25,-1) {$\vdots$};
\node [font=\large] at (8.75,-1) {$\vdots$};
\node [font=\large] at (0,-2) {$k_2$};
\node [font=\large, color=black] at (3.5,-2) {$x_{2,2}$};
\node [font=\large, color=black] at (7,-2) {$x_{1,3}$};
\node [font=\large, color=black] at (10.5,-2) {$\dots$};
\node [font=\large] at (1.75,-3) {$0$};
\node [font=\large, color=black] at (5.25,-3) {$x_{1,2}$};
\node [font=\large, color=black] at (8.75,-3) {$x_{0,3}$};
\node [font=\large] at (0,-4) {$k_1$};
\node [font=\large, color=black] at (3.5,-4) {$x_{1,1}$};
\node [font=\large, color=black] at (7,-4) {$x_{0,2}$};
\node [font=\large, color=black] at (10.5,-4) {$\dots$};
\node [font=\large] at (1.75,-5) {$k_0$};
\node [font=\large, color=black] at (5.25,-5) {$x_{0,1}$};
\node [font=\large, color=black] at (8.75,-5) {$x_{-1,2}$};
\end{tikzpicture}
\end{center}
 
The lifted CMPP conjecture for type $\mathrm{A}_{2n}^{(2)}$, which is the first main conjecture of this thesis, may be stated as follows.

\begin{conjecture}
\label{weightconjA}
Let $k_0,\dots,k_n$ be non-negative integers and $\chi_{\Lambda}^{-}$ be the minus one specialised character of the $\aaa_{2n}^{(2)}$ standard module $L(\Lambda)$ of highest weight $\Lambda=2k_0\Lambda_0+k_1\Lambda_1+\dots+k_n\Lambda_n$.
Define $x_i=e^{-\alpha_i}$ for $1\leq i\leq n$ and extend the $x_i$ to all $i\in\z$ as in \eqref{defxiA}. 
Let $x_{i,j}=x_ix_{i+1}\cdots x_j$ for $i\leq j$ and denote by $w_{i,j}$ the weight of vertex $(i,j)$ in the weighted frequency array as described in \eqref{typeAweight}. 
Then
\[
\chi^{-}_{\Lambda}=\sum_{\lambda\in\mathrm{A}_{(k_0,\dots,k_n)}}\prod_{i=1}^{2n}\prod_{j\geq 1}(w_{i,j})^{f_j^{(i)}}.
\]
\end{conjecture}

It is important to note that this only extends Conjecture~\ref{cmppA} when $n>1$.
Indeed, for $n=1$ there is only the single variable $x_1=e^{-\alpha_1}$. 
Renaming this as $q$, we are back to the Gordon case discussed above. 
Conjecture \ref{weightconjA} has been verified in Mathematica for rank $n\leq4$ and $k\leq2$ by enumerating all $\lambda\in\mathrm{A}_{(k_0,\dots,k_n)}$ with $|\lambda|\leq10$, applying the weighting \eqref{typeAweight} to the parts of each such $\lambda$, and comparing the resulting weighted generating function for $\mathrm{A}_{(k_0,\dots,k_n)}$ to $\chi_{\Lambda}^{-}$.

By using \eqref{BWcharA1} and \eqref{BWcharA2} respectively, the characters $\chi_{2k\Lambda_0}$ and $\chi_{k\Lambda_n}$ can be written as `Littlewood-type' sums over modified Hall--Littlewood polynomials. 
This gives rise to the following conjecture in analogy with Conjecture \ref{hlconjweightC}.

\begin{conjecture}
\label{hlconjweightA}
Let the $x_i$ be as in Conjecture~\ref{weightconjA},
$t=x_1^2\cdots x_{n-1}^2x_n$ and $y_i=(x_1\cdots x_n)(x_{i+1}\cdots x_{n-1})$ for $1\leq i\leq n-1$.
Then
\begin{align*}
\sum_{\lambda\in\mathrm{A}_{(k,0,\dots,0)}}\prod_{i=1}^{2n}\prod_{j\geq 1}(z \,w_{i,j})^{f_j^{(i)}}&\?\sum_{\substack{\lambda \\[1pt] \lambda_1\leq k}}z^{|\lambda|}P'_{2\lambda}\big(t,y_1,ty_1^{-1},\dots,y_{n-1},ty_{n-1}^{-1};t\big)
\intertext{and}
\sum_{\lambda\in\mathrm{A}_{(0,\dots,0,k)}}\prod_{i=1}^{2n}\prod_{j\geq 1}(z \,w_{i,j})^{f_j^{(i)}}&\?\sum_{\substack{\lambda \\[1pt] \lambda_1\leq k}}
(zt)^{|\lambda|}P'_{2\lambda}\big(1,y_1t^{-1},ty_1^{-1},\dots,y_{n-1}t^{-1},ty_{n-1}^{-1};t\big).
\end{align*}
\end{conjecture}

\section{\texorpdfstring{Coloured partitions of type $\mathrm{D}_{n+1}^{(2)}$}{Coloured partitions of type Dn+1(2)}}\label{CMPPDn+12}

The final family of coloured partitions involved in the CMPP conjecture was introduced by Primc in \cite{primc24}. 
These coloured partitions are defined similarly to the previous two families, with the frequency array involved here different again from the previous two.
In this section, for convenience, we fix the colour set $\mathcal{C}=\{2n-1\succ 2n-2\succ 2n-3\succ\dots\succ 2\succ 1\}$ and identify it with the colours $\text{\violet{violet}}\succ\text{\blue{blue}}\succ\text{\green{green}}\succ\dots\succ\text{\orange{orange}}\succ\text{\red{red}}$. 
Let $\lambda$ be a coloured partition on the colour set $\mathcal{C}$ such that parts of even size have odd colour and parts of odd size have even colour. 
Construct a frequency array of $(2n-1)$ rows where, counting from top to bottom, the $i$th row corresponds to colour $i$. 
The first column has the frequencies of parts of size 1 for each even colour, the second column has the frequencies of 2 for each odd colour, and so forth. 
As an example, for $n=3$ we have the frequency array given below.  
\begin{center}
\begin{tikzpicture}
\tikzstyle{every node}=[font=\large]
\node [font=\large, color=red] at (3,-1) {$f_2$};
\node [font=\large, color=red] at (5,-1) {$f_4$};
\node [font=\large, color=red] at (7,-1) {$f_6$};
\node [font=\large, color=black] at (9,-1) {$\dots$};
\node [font=\large, color=orange] at (2,-1.5) {$f_1$};
\node [font=\large, color=orange] at (4,-1.5) {$f_3$};
\node [font=\large, color=orange] at (6,-1.5) {$f_5$};
\node [font=\large, color=orange] at (8,-1.5) {$f_7$};
\node [font=\large, color=green] at (3,-2) {$f_2$};
\node [font=\large, color=green] at (5,-2) {$f_4$};
\node [font=\large, color=green] at (7,-2) {$f_6$};
\node [font=\large, color=black] at (9,-2) {$\dots$};
\node [font=\large, color=blue] at (2,-2.5) {$f_1$};
\node [font=\large, color=blue] at (4,-2.5) {$f_3$};
\node [font=\large, color=blue] at (6,-2.5) {$f_5$};
\node [font=\large, color=blue] at (8,-2.5) {$f_7$};
\node [font=\large, color=violet] at (3,-3) {$f_2$};
\node [font=\large, color=violet] at (5,-3) {$f_4$};
\node [font=\large, color=violet] at (7,-3) {$f_6$};
\node [font=\large, color=violet] at (9,-3) {$\dots$};
\end{tikzpicture}
\end{center}
Each $(2n-1)$-coloured partition such that even parts have odd colours and odd parts have even colours is in bijection with a frequency array of this type. 
To obtain a coloured partition of type $\mathrm{D}_{n+1}^{(2)}$, we place further restrictions on these coloured partitions. 
We first add two columns to the left of the frequency array consisting of zeros and non-negative integers $k_0,\dots,k_n$ as demonstrated below. 
The frequency array is accompanied by the Dynkin diagram of $\mathrm{D}_{n+1}^{(2)}$ for future reference.

\begin{center}
\begin{tikzpicture}
\tikzstyle{every node}=[font=\large]
\node [font=\large] at (1,1.5) {$k_n$};
\node [font=\large, color=red] at (3,1.5) {$f_2$};
\node [font=\large, color=red] at (5,1.5) {$f_4$};
\node [font=\large, color=red] at (7,1.5) {$f_6$};
\node [font=\large, color=black] at (9,1.5) {$\dots$};
\node [font=\large] at (0,1) {$k_{n-1}$};
\node [font=\large, color=orange] at (2,1) {$f_1$};
\node [font=\large, color=orange] at (4,1) {$f_3$};
\node [font=\large, color=orange] at (6,1) {$f_5$};
\node [font=\large, color=orange] at (8,1) {$f_7$};
\node [font=\large] at (4,0) {$\vdots$};
\node [font=\large] at (0,-1.5) {$k_2$};
\node [font=\large] at (1,-2) {$0$};
\node [font=\large, color=green] at (3,-2) {$f_2$};
\node [font=\large, color=green] at (5,-2) {$f_4$};
\node [font=\large, color=green] at (7,-2) {$f_6$};
\node [font=\large, color=black] at (9,-2) {$\dots$};
\node [font=\large] at (0,-2.5) {$k_1$};
\node [font=\large, color=blue] at (2,-2.5) {$f_1$};
\node [font=\large, color=blue] at (4,-2.5) {$f_3$};
\node [font=\large, color=blue] at (6,-2.5) {$f_5$};
\node [font=\large, color=blue] at (8,-2.5) {$f_7$};
\node [font=\large] at (1,-3) {$k_0$};
\node [font=\large, color=violet] at (3,-3) {$f_2$};
\node [font=\large, color=violet] at (5,-3) {$f_4$};
\node [font=\large, color=violet] at (7,-3) {$f_6$};
\node [font=\large, color=black] at (9,-3) {$\dots$};
\draw[fill=black] (-3,-3) circle (0.1cm);
\draw[fill=black] (-3,-2.1) circle (0.1cm);
\draw[fill=black] (-3,-1.2) circle (0.1cm);
\draw[fill=black] (-3,-0.3) circle (0.1cm);
\draw[fill=black] (-3,0.6) circle (0.1cm);
\draw[fill=black] (-3,1.5) circle (0.1cm);
\draw (-3.1,-3)--(-3.1,-2.1);
\draw (-2.9,-3)--(-2.9,-2.1);
\draw (-3,-2.1)--(-3,-1.2);
\draw[dotted] (-3, -1.2)--(-3,-0.3);
\draw (-3, -0.3)--(-3, 0.6);
\draw (-3.1, 0.6)--(-3.1,1.5);
\draw (-2.9, 0.6)--(-2.9,1.5);
\draw (-3.2, -2.4)--(-3,-2.6)--(-2.8,-2.4);
\draw (-3.2, 1)--(-3,1.2)--(-2.8,1);
\draw (-3.5,-3) node {$\scriptstyle 0$};
\draw (-3.5,-2.1) node {$\scriptstyle 1$};
\draw (-3.5,-1.2) node {$\scriptstyle 2$};
\draw (-3.5,1.5) node {$\scriptstyle n$};
\end{tikzpicture}
\end{center}
The third family of coloured partitions can now be defined.
Let $k_0,\dots,k_n$ be non-negative integers. 
A $\mathrm{D}_{n+1}^{(2)}$ partition of type $(k_0,\dots,k_n)$ is a $(2n-1)$-coloured partition $\lambda$ such that odd parts have even colours, even parts have odd colours and such that its augmented frequency array has no paths of size exceeding $k_0+\dots+k_n$.
Let $\mathrm{D}_{(k_0,\dots,k_n)}$ be the set of all such coloured partitions. 
The partitions in $\mathrm{D}_{(k_0,\dots,k_n)}$ also have a $\z_2$-symmetry similar to that of the $\mathrm{C}_{(k_0,\dots,k_n)}$ partitions. 
Interchanging row $i$ with row $2n-i$ for each $1\leq i\leq n-1$ and $k_j$ with $k_{n-j}$ for $0\leq j\leq n$ corresponds to the frequency array of the same partition up to recolouring. 
This reflects the $\z_2$-automorphism of the Dynkin diagram of $\dd_{n+1}^{(2)}$ where $\alpha_i\mapsto\alpha_{n-i}$ for $0\leq i\leq n$.

In \cite{primc24}, Primc gave no representation-theoretic interpretation of $\mathrm{D}_{(k_0,\dots,k_n)}$ for any $n$ \cite[p.~2]{primc24}. 
Numerical evidence led him to initially conjecture that the generating function for $\mathrm{D}_{(k_0,\dots,k_n)}$ is an infinite periodic product with modulus $2n+2k$, where $k=k_0+\dots+k_n$ \cite[Conjecture 2.1]{primc24}. 
These coloured partitions would later be connected to $\phi_{\mathrm{D}}$-specialised characters of $\mathrm{D}_{n+1}^{(2)}$ standard modules by Kanade \emph{et al.} \cite{KRTW}. 
With this connection established, they revised Primc's initial conjecture to a statement analogous to Conjectures \ref{cmppcn} and \ref{cmppA}, see~\cite{KRTW}.

\begin{conjecture}[{\!\cite[Conjecture 4.2]{KRTW}}]
\label{cmppD}
Let $k_0,\dots,k_n$ be non-negative integers with $n\geq2$. Denote by $L(\Lambda)$ the $\mathrm{D}_{n+1}^{(2)}$ standard module of highest weight $\Lambda=2k_0\Lambda_0+k_1\Lambda_1+\dots+k_{n-1}\Lambda_{n-1}+2k_n\Lambda_n$. 
Then
\[
\sum_{\lambda\in \dd_{(k_0,\dots,k_n)}}q^{|\lambda|}=\phi_{\dd}(\chi_{\Lambda}).
\]
\end{conjecture} 
While there is no Lie-theoretic interpretation of this conjecture for $n=1$, there is still a combinatorial one. Note that for $m\geq2$, we can construct the frequency array for $n=m$ from the frequency array for $n=m+1$ as follows. We delete the second and third rows in the frequency array for $n=m+1$, connect the first row to the remaining $2m-2$ rows and relabel $k_{m+1}\mapsto k_{m}$. We extend this procedure to the case of $n=1$ in the following manner, where we include the $n=2$ frequency array below for visual reference: 
\begin{center}
\begin{tikzpicture}
\tikzstyle{every node}=[font=\large]
\node [font=\large] at (1,-2) {$k_2$};
\node [font=\large, color=green] at (3,-2) {$f_2$};
\node [font=\large, color=green] at (5,-2) {$f_4$};
\node [font=\large, color=green] at (7,-2) {$f_6$};
\node [font=\large, color=black] at (9,-2) {$\dots$};
\node [font=\large] at (0,-2.5) {$k_1$};
\node [font=\large, color=blue] at (2,-2.5) {$f_1$};
\node [font=\large, color=blue] at (4,-2.5) {$f_3$};
\node [font=\large, color=blue] at (6,-2.5) {$f_5$};
\node [font=\large, color=blue] at (8,-2.5) {$f_7$};
\node [font=\large] at (1,-3) {$k_0$};
\node [font=\large, color=violet] at (3,-3) {$f_2$};
\node [font=\large, color=violet] at (5,-3) {$f_4$};
\node [font=\large, color=violet] at (7,-3) {$f_6$};
\node [font=\large, color=black] at (9,-3) {$\dots$};
\end{tikzpicture}
\end{center}
To obtain the $n=1$ frequency array from the $n=2$ frequency array above, we remove the second and third rows and relabel $k_2\mapsto k_0$. 
The resulting frequency array consists only of the first row where $k_2$ is now $k_0$. 
Let $\mathrm{D}_{k_0}$ be the corresponding set of partitions. 
Observe that the $\mathrm{D}_{k_0}$ partitions are just partitions with even parts $j$ such that $f_j\leq k_0$ for all $j$. 
Then, using \eqref{adpartgf} with $z=1$ and $S=(0,k_0,0,k_0,\dots)$, the generating function for $\mathrm{D}_{k_0}$ is
\[
\sum_{\lambda\in\mathrm{D}_{k_0}}q^{|\lambda|}=\frac{(q^{2k_0+2};q^{2k_0+2})_{\infty}}{(q^2;q^2)_{\infty}}.
\]
For the standard modules $L(2k\Lambda_0)$, Conjecture~\ref{cmppD} can be restated using Hall--Littlewood polynomials.
Applying $\phi_{\mathrm{D}}$ to \eqref{BWcharD} and simplifying yields
\begin{equation}
\label{HLdkl0}
\sum_{\lambda\in \mathrm{D}_{(k,0,\dots,0)}}q^{|\lambda|}\?\sum_{\substack{\lambda \\[1pt] \lambda_1\leq k}}q^{2|\lambda|}P_{2\lambda}\big(1,q,q^2,\dots;q^{2n-2}\big).
\end{equation}
We remark that the $n=1$ case of \eqref{HLdkl0} still agrees with the generating function for $\mathrm{D}_{k_0}$. Indeed, taking $n=1$ in \eqref{HLdkl0} and using the homogeneity of $P_{2\lambda}$, the summand on the right-hand side becomes $m_{2\lambda}\big(q,q^2,q^3,\dots\big)$. 
Then
\[
\sum_{\substack{\lambda \\[1pt] \lambda_1\leq k_0}}m_{2\lambda}\big(q,q^2,q^3,\dots\big)=\prod_{i\geq1}\sum_{j=0}^{k_0}q^{2ij}=\prod_{i\geq1}\frac{1-q^{(2k_0+2)i}}{1-q^{2i}}=\frac{(q^{2k_0+2};q^{2k_0+2})_{\infty}}{(q^2;q^2)_{\infty}}.
\]
The following bivariate generalisation of \eqref{HLdkl0} is conjectured in \cite{KRTW}, which is proved for all $n\geq1$ and $k=1$, as well as for all $k\geq 1$ and $n=1$:
\begin{equation}
\label{bihldkl0}
\sum_{\lambda\in \mathrm{D}_{(k,0,\dots,0)}}z^{\ell(\lambda)}q^{|\lambda|}\?\sum_{\substack{\lambda \\[1pt] \lambda_1\leq k}}(zq^2)^{|\lambda|}P_{2\lambda}\big(1,q,q^2,\dots;q^{2n-2}\big).
\end{equation}
Replacing the left-hand side of \eqref{HLdkl0} with the product form of $\phi_{\mathrm{D}}(\chi_{k\Lambda_0})$ in \eqref{phiD} gives the $\mathrm{D}_{n+1}^{(2)}$ Rogers--Ramanujan type identity
\[
\sum_{\substack{\lambda \\[1pt] \lambda_1\leq k}}q^{2|\lambda|}P_{2\lambda}\big(1,q,q^2,\dots;q^{2n-2}\big)=\frac{(q^{2k+2n};q^{2k+2n})_{\infty}^n}{(q^2;q^2)_{\infty}(q;q)_{\infty}^{n-1}}\prod_{1\leq i<j\leq n}\theta(q^{j-i},q^{i+j-1};q^{2k+2n})
\]
first stated in \cite[Theorem~1.3]{GOW16}. 

As with the cases of the previous two families of CMPP partitions, Conjecture \ref{cmppD} can be lifted (conjecturally) by weighting the frequency array associated with the $\mathrm{D}_{(k_0,\dots,k_n)}$ partitions. 
The resulting representation-theoretic object here is $\chi^{-}_{\Lambda}$ for $\mathrm{D}_{n+1}^{(2)}$ as described in \eqref{chiminusD} and not the full character $\chi_{\Lambda}$.
We now introduce the weighted frequency array for the $\mathrm{D}_{(k_0,\dots,k_n)}$ partitions.
Let $x_i=e^{-\alpha_i}$, $i=1,\dots,n-1$, and extend the definition of $x_i$ to $i\in\z$ by letting
\begin{equation}
\label{defxiD}
x_i=\begin{cases}
x_{2n-1-i}&\text{if $n\leq i\leq 2n-2$,}\\
x_j&\text{if $i\equiv j\pmod{2n-2}$.}
\end{cases}
\end{equation}
Define $x_{i,j}=x_ix_{i+1}\cdots x_j$ for $i\leq j$. 
Then the weight $w_{i,j}$ is assigned to vertex $(i,j)$ of the frequency array for $\mathrm{D}_{(k_0,\dots,k_n)}$ as follows. 
For $1\leq i\leq 2n-1$ and $i\equiv j+1\pmod{2}$,
\begin{equation}
\label{typeDweight}
w_{i,j}=x_{n+1-\frac{1}{2}(j+i+1),~n+\frac{1}{2}(j-i-1)}.
\end{equation}
The resulting weighted frequency array for $\mathrm{D}_{(k_0,\dots,k_n)}$ is illustrated below:

\begin{center}
\begin{tikzpicture}[scale=0.9]
\tikzstyle{every node}=[font=\large]
\node [font=\large] at (-2.75,3)
{$\textit{\cyan{Row}/\gold{Column}}$};
\draw (-4.5,2.5)--(11,2.5);
\draw (-1,3.5)--(-1,-6.5);
\node [font=\large] at (-2.75,2) {\textit{\cyan{1}}};
\node [font=\large] at (-2.75,1) {\textit{\cyan{2}}};
\node [font=\large] at (-2.75,-0.5) {\textit{\cyan{$\vdots$}}};
\node [font=\large] at (-2.75,-2) {\textit{\cyan{$2n-5$}}};
\node [font=\large] at (-2.75,-3) {\textit{\cyan{$2n-4$}}};
\node [font=\large] at (-2.75,-4) {\textit{\cyan{$2n-3$}}};
\node [font=\large] at (-2.75,-5) {\textit{\cyan{$2n-2$}}};
\node [font=\large] at (-2.75,-6) {\textit{\cyan{$2n-1$}}};
\node [font=\large] at (3.5,3) {\textit{\gold{$1$}}};
\node [font=\large] at (5.25,3) {\textit{\gold{$2$}}};
\node [font=\large] at (7,3) {\textit{\gold{$3$}}};
\node [font=\large] at (8.75,3) {\textit{\gold{$4$}}};
\node [font=\large] at (1.5,2) {$k_n$};
\node [font=\large, color=black] at (5.25,2) {$x_{n-1,n}$};
\node [font=\large, color=black] at (8.75,2) {$x_{n-2,n+1}$};
\node [font=\large] at (0,1) {$k_{n-1}$};
\node [font=\large, color=black] at (3.5,1) {$x_{n-1,n-1}$};
\node [font=\large, color=black] at (7,1) {$x_{n-2,n}$};
\node [font=\large, color=black] at (10.5,1) {$\dots$};
\node [font=\large] at (1.75,0) {$\vdots$};
\node [font=\large] at (5.25,0) {$\vdots$};
\node [font=\large] at (8.75,0) {$\vdots$};
\node [font=\large] at (0,-1) {$\vdots$};
\node [font=\large] at (3.5,-1) {$\vdots$};
\node [font=\large] at (7,-1) {$\vdots$};
\node [font=\large] at (1.75,-2) {$0$};
\node [font=\large, color=black] at (5.25,-2) {$x_{2,3}$};
\node [font=\large, color=black] at (8.75,-2) {$x_{1,4}$};
\node [font=\large] at (0,-3) {$k_2$};
\node [font=\large, color=black] at (3.5,-3) {$x_{2,2}$};
\node [font=\large, color=black] at (7,-3) {$x_{1,3}$};
\node [font=\large, color=black] at (10.5,-3) {$\dots$};
\node [font=\large] at (1.75,-4) {$0$};
\node [font=\large, color=black] at (5.25,-4) {$x_{1,2}$};
\node [font=\large, color=black] at (8.75,-4) {$x_{0,3}$};
\node [font=\large] at (0,-5) {$k_1$};
\node [font=\large, color=black] at (3.5,-5) {$x_{1,1}$};
\node [font=\large, color=black] at (7,-5) {$x_{0,2}$};
\node [font=\large, color=black] at (10.5,-5) {$\dots$};
\node [font=\large] at (1.75,-6) {$k_0$};
\node [font=\large, color=black] at (5.25,-6) {$x_{0,1}$};
\node [font=\large, color=black] at (8.75,-6) {$x_{-1,2}$};
\end{tikzpicture} 
\end{center}
The lifted CMPP conjecture for type $\mathrm{D}_{n+1}^{(2)}$, which is the second main conjecture of this thesis, may be stated as follows.

\begin{conjecture}
\label{weightconjD}
Let $k_0,\dots,k_n$ be non-negative integers and $\chi_{\Lambda}^{-}$ be the minus one specialised character of the $\dd_{n+1}^{(2)}$ standard module $L(\Lambda)$ of highest weight $\Lambda=2k_0\Lambda_0+k_1\Lambda_1+\dots+k_{n-1}\Lambda_{n-1}+2k_n\Lambda_n$.
Define $x_i=e^{-\alpha_i}$ for $1\leq i\leq n-1$, and extend the $x_i$ to all $i\in\z$ as in \eqref{defxiD}. 
Let $x_{i,j}=x_ix_{i+1}\cdots x_j$ for $i\leq j$ and denote by $w_{i,j}$ the weight of vertex $(i,j)$ in the weighted frequency array as described in \eqref{typeDweight}. 
Then
\begin{equation}
\label{liftedCMPPD}
\chi^{-}_{\Lambda}=\sum_{\lambda\in\mathrm{D}_{(k_0,\dots,k_n)}}\prod_{i=1}^{2n-1}\prod_{j\geq 1}(w_{i,j})^{f_j^{(i)}}.
\end{equation}
\end{conjecture}

This extends Conjecture~\ref{cmppD} when $n>2$. 
For $n=2$, $x_1=e^{-\alpha_1}$ is the only variable appearing in \eqref{liftedCMPPD}.
When this variable is renamed $q$, this reproduces the $n=2$ case of Conjecture~\ref{cmppD}.
Conjecture \ref{weightconjD} has been verified in Mathematica for rank $n\leq4$ and $k\leq2$ by enumerating all $\lambda\in\mathrm{D}_{(k_0,\dots,k_n)}$ with $|\lambda|\leq10$, applying the weighting \eqref{typeDweight} to the parts of each such $\lambda$, and comparing the resulting weighted generating function for $\mathrm{D}_{(k_0,\dots,k_n)}$ to $\chi_{\Lambda}^{-}$.

The character $\chi_{2k\Lambda_0}$ can be expressed as a sum of modified Hall--Littlewood polynomials by \eqref{BWcharD}. 
This leads to the following companion to Conjectures \ref{hlconjweightC} and \ref{hlconjweightA}.

\begin{conjecture}
\label{hlconjweightD}
For the $x_i$ as in Conjecture~\ref{weightconjD}, let $t=x_1^2\cdots x_{n-1}^2$ and $y_i=x_{n-i}\cdots x_{n-1}$ for $1\leq i\leq n-2$. Then
\[
\sum_{\lambda\in\mathrm{D}_{(k,0,\dots,0)}}\prod_{i=1}^{2n-1}\prod_{j\geq 1}(z \,w_{i,j})^{f_j^{(i)}}\?\sum_{\substack{\lambda \\[1pt] \lambda_1\leq k}}(zt)^{|\lambda|}P'_{2\lambda}
\big(1,t^{1/2},y_1,y_1^{-1},\dots,y_{n-2},y_{n-2}^{-1};t\big).
\]
\end{conjecture}

%% file: Chapter6/Chapter6.tex
\chapter{Postscript}\label{Chap:Postscript}

This thesis was submitted in April of 2026 with conferral taking place in September of 2026. 
Since then, there have been a number of major developments on the CMPP conjecture.
In~\cite{bartholdi}, Bartholdi developed a computer-aided approach for proving partition identities. 
In this approach, partitions subject to restrictions are turned into finite-state automata and the corresponding generating functions become rational functions in the quantum plane. 
As an application, Bartholdi succeeded in proving the $k=2$ case of the CMPP conjecture for $\mathrm{D}_3^{(2)}$. 
Subsequently, Ding~\cite{dingCMPP} gave a Lie-theoretic proof of the type $\mathrm{C}_n^{(1)}$ CMPP conjecture for arbitrary rank and level, corresponding to Conjecture~\ref{cmppcn} of this thesis. 
He achieved this result by constructing an explicit PBW-type basis for all $\mathrm{C}_n^{(1)}$ standard modules. 
The defining PBW monomial restrictions are shown to coincide with the corresponding path admissibility conditions on the associated frequency arrays.
Ding's work should also imply the weighted CMPP conjecture for type $\mathrm{C}_n^{(1)}$, see Conjecture~\ref{weightconjc}. 
Shortly following Ding's work, Yao showed that the CMPP frequency arrays are in correspondence with multisets of integer intervals~\cite{yao26}.
Via what she refers to as a finite transfer-matrix method, the CMPP conjectures for $\mathrm{A}_{2n}^{(2)}$, $\mathrm{C}_n^{(1)}$ and $\mathrm{D}_{n+1}^{(2)}$ all follow. 
Yao's method also shows that the bivariate generating functions in \eqref{bihlckl0}, \eqref{bihlakl0}, \eqref{bihlakln}, and \eqref{bihldkl0} admit the respective `Littlewood-type' sums over modified Hall--Littlewood polynomials conjectured in~\cite{KRTW}.
In a second paper, Ding~\cite{dinghl} proved the same four identities using an alternative method involving Robinson--Schensted--Knuth correspondence techniques.
Finally, in~\cite{dingsun}, Ding and Sun utilise a novel $\mathrm{B}_2$ analogue of the Bailey lemma to prove several Rogers--Ramanujan type identities pertaining to the $\mathrm{D}_3^{(2)}$ CMPP conjecture, conjectured in~\cite{KRTW}.

As a final remark, we note that the claim made on page~\pageref{KRpart} that the three Kanade--Russell partition identities are still open is now obsolete. 
Two independent proofs of these identities have recently been found by Xia~\cite{xia26} and Mizuno~\cite{miz26}.

%% file: MainThesis.bbl
\begin{thebibliography}{99}

\bibitem{AAB87}
A.~K.~Agarwal, G.~E.~Andrews and D.~M.~Bressoud,
\textit{The Bailey lattice},
J. Ind. Math. Soc. \textbf{51} (1987), 57--73.

\bibitem{and67}
G.~E.~Andrews,
\textit{Some new partition theorems},
J. Combin.\ Theory \textbf{2} (1967), 431--436.

\bibitem{and74}
G. E. Andrews, 
\textit{An analytic generalization of the Rogers--Ramanujan identities 
for odd moduli}, 
Proc. Nat. Acad. Sci. USA \textbf{71} (1974), 4082--4085.

\bibitem{and76}
G. E. Andrews,
\textit{The Theory of Partitions},
Encyclopedia of Mathematics and its Applications, Vol.~2,
Addison-Wesley, Reading, Massachusetts, 1976.

\bibitem{and84}
G.~E.~Andrews,
\textit{Multiple series Rogers--Ramanujan type identities},
Pacific J. Math. \textbf{114} (1984), 267--283.

\bibitem{and94} 
G. E. Andrews, 
\textit{Schur's theorem, Capparelli's conjecture and the $q$-trinomial coefficients}, 
in ``Proc. Rademacher Centenary Conf. 1992'', pp.~141--154, Contemp. Math. \textbf{166}, Amer. Math. Soc., Providence, 1994.

\bibitem{AAR}
G. E. Andrews, R. Askey and R. Roy,
\textit{Special Functions}, 
Encyclopedia of Math. Appl.
\textbf{71}, Cambridge Univ. Press, Cambridge, 1999.

\bibitem{bailey47}
W. N. Bailey,
\textit{Some identities in combinatory analysis},
Proc. London Math. Soc. (2) \textbf{49} (1947), 421--435.

\bibitem{bailey49}
W. N. Bailey,
\textit{Identities of the Rogers--Ramanujan type},
Proc. London Math. Soc. (2) \textbf{50} (1949), 1--10.

\bibitem{bartholdi}
L. Bartholdi,
\textit{Automatic partition identities},
\href{https://arxiv.org/abs/2611.04020}{arXiv:2611.04020}.

\bibitem{BW15}
N. Bartlett and S. O. Warnaar,
\textit{Hall--Littlewood polynomials and characters of affine Lie algebras},
Adv. Math. \textbf{285} (2015), 1066--1105.

\bibitem{bbssz}
C. Berg, N. Bergeron, F. Saliola, L. Serrano and M. Zabrocki, 
\textit{A lift of the Schur and Hall--Littlewood bases to non-commutative symmetric functions},
Canad. J. Math. \textbf{66} (2014), 525--565.  

\bibitem{hardyletter}
B. C. Berndt and R. A. Rankin,
\textit{Ramanujan Letters and Commentary},
History of Mathematics, Vol.~9, American Mathematical Society, 1995.

\bibitem{bor17}
A. Borodin, 
\textit{On a family of symmetric rational functions},
Adv. Math. \textbf{306} (2017), 973--1018.

\bibitem{bres79}
D. M. Bressoud,
\textit{A generalization of the Rogers--Ramanujan identities for all moduli},
J. Combin. Theory Ser. A \textbf{27} (1979), 64--68.

\bibitem{bres80a}
D. M. Bressoud,
\textit{Analytic and combinatorial generalizations of the Rogers--Ramanujan 
identities}, 
Memoirs Amer. Math. Soc. \textbf{24} (1980), 1--54.

\bibitem{bp19}
A. Bufetov and L. Petrov, 
\textit{Yang--Baxter field for spin Hall--Littlewood symmetric functions},
Forum Math. Sigma \textbf{7} (2019), Paper No.~e39, 70~pp.

\bibitem{cap93}   
S. Capparelli,
\textit{On some representations of twisted affine Lie algebras and combinatorial identities}, 
J. Algebra \textbf{154} (1993), 335--355.

\bibitem{cap96}
S. Capparelli, 
\textit{A construction of the level $3$ modules for the affine Lie algebra $\mathrm{A}_2^{(2)}$ and a new combinatorial identity of the Rogers--Ramanujan type},
Trans. Amer. Math. Soc. \textbf{348} (1996), 481--501.

\bibitem{CMP25}
S. Capparelli, A. Meurman and M. Primc,
\textit{Leading terms of relations on a level $5$ module over the twisted affine Lie algebra $\mathrm{A}_2^{(2)}$},
SIGMA Symmetry Integrability Geom. Methods Appl. \textbf{22} (2026), Paper No.~055,~15~pp.

\bibitem{CMPP}
S. Capparelli, A. Meurman, A. Primc and M. Primc,
\textit{New partition identities from  $\mathrm{C}^{(1)}_{\ell}$-modules},
Glas. Mat. Ser. III \textbf{57(77)} (2022), 161--184.

\bibitem{carter}
R. Carter,
\textit{Lie Algebras of Finite and Affine Type},
Cambridge Studies in Advanced Mathematics, Vol~96,
Cambridge University Press, Cambridge, 2005. 

\bibitem{cd18}
I. Corwin and E. Dimitrov,
\textit{Transversal fluctuations of the ASEP, stochastic six vertex model, and Hall--Littlewood Gibbsian line ensembles},
Comm. Math. Phys. \textbf{363} (2018), 435--501.

\bibitem{DLT94}
J. D\'esarm\'enien, B. Leclerc and J.-Y. Thibon,
\textit{Hall--Littlewood functions and Kostka--Foulkes polynomials in representation theory},
S\'em. Lothar. Combin. \textbf{32} (1994), Art.~B32c, 3~pp.

\bibitem{dingCMPP}
X. Ding,
\textit{A Lie-theoretic approach to the type $\mathrm{C}_n^{(1)}$ partitions of Capparelli, Meurman, Primc and Primc},
\href{https://arxiv.org/abs/2611.10654}{arXiv:2611.10654}.

\bibitem{dinghl}
X. Ding,
\textit{Hall--Littlewood functions for CMPP partitions},
\href{https://arxiv.org/abs/2612.04804}{arXiv:2612.04804}.

\bibitem{dingsun}
X. Ding and L. Sun,
\textit{A $\mathrm{B}_2$ Bailey Lemma and expansions for $\mathrm{D}_3^{(2)}$ CMPP partitions},
\href{https://arxiv.org/abs/2612.12391}{arXiv:2612.12391}.

\bibitem{DHK21}
J. Dousse, L. Hardiman and I. Konan,
\textit{Partition identities from higher level crystals of {$\mathrm{A}_1^{(1)}$}},
Proc. Amer. Math. Soc., \textbf{153} (2025), 1363--1382.

\bibitem{DJK24}
J. Dousse, F. Jouhet and I. Konan,
\textit{Combinatorial approach to Andrews--Gordon and Bressoud type identities},
\href{https://arxiv.org/abs/2403.05414}{arXiv:2403.05414}.

\bibitem{DK22}
J. Dousse and I. Konan,
\textit{Characters of level $1$ standard modules of $\mathrm{C}_n^{(1)}$ as
generating functions for generalised partitions},
\href{http://arxiv.org/abs/2212.12728}{arXiv:2212.12728}.

\bibitem{fw09}
O. Foda and M. Wheeler,
\textit{Hall--Littlewood plane partitions and KP},
Int. Math. Res. Not. IMRN \textbf{2009} (2009), 2597--2619.

\bibitem{ful00}
J. Fulman, 
\textit{The Rogers--Ramanujan identities, the finite general linear groups, and the Hall--Littlewood polynomials},
Proc. Amer. Math. Soc. \textbf{128} (2000), 17--25.

\bibitem{ful16}
J. Fulman,
\textit{Hall--Littlewood polynomials and Cohen--Lenstra heuristics for Jacobians of random graphs},
Ann. Comb. \textbf{20} (2016), 115--124.  

\bibitem{gr04}
G. Gasper and M. Rahman,
\textit{Basic Hypergeometric Series}, second edition,
Encyclopedia of Mathematics and its Applications, Vol.~96,
Cambridge University Press, Cambridge, 2004.

\bibitem{goll}
H. G\"ollnitz, 
\textit{Partitionen mit Differenzenbedingungen}, 
J. Reine Angew. Math., \textbf{225} (1967), 154--190.

\bibitem{gordon}
B. Gordon,
\textit{A combinatorial generalization of the Rogers--Ramanujan identities},
Amer. J.  Math. \textbf{83} (1961), 393--399.

\bibitem{GOW16}
M. J. Griffin, K. Ono and S. O. Warnaar,
\textit{A framework of Rogers--Ramanujan identities and their 
arithmetic properties},
Duke Math. J. \textbf{165} (2016), 1475--1527.

\bibitem{HKKOTY99}
G. Hatayama, A. N. Kirillov, A. Kuniba, M. Okado, T. Takagi and Y. Yamada,
\textit{Character formulae of $\widehat{sl}_n$-modules and 
inhomogeneous paths},
Nucl. Phys. B \textbf{536} (1999), 575--616.

\bibitem{HJ25}
Y. Huang and R. Jiang,
\textit{Motivic Coh and Quot zeta functions of singular curves},
\href{https://arxiv.org/abs/arXiv:2312.12528}{arXiv:2312.12528}.

\bibitem{hump}
J. E. Humphreys,
\textit{Introduction to Lie Algebras and Representation Theory},
Graduate Texts in Mathematics, Vol.~9, Springer, New York, 1978.

\bibitem{jin91}
N. H. Jing, 
\textit{Vertex operators and Hall--Littlewood symmetric functions},
Adv. Math. \textbf{87} (1991), 226--248.

\bibitem{JMS99}
N. Jing, K. C. Misra and C. D. Savage,
\textit{On multi-color partitions and the generalized Rogers--Ramanujan identities},
Commun. Contemp. Math. \textbf{3} (2001), 533--548.

\bibitem{Kac68} 
V. G. Kac, 
\textit{Simple irreducible graded Lie algebras of finite growth}, 
Math. USSR-Izvestija \textbf{2} (1968), 1271--1311.

\bibitem{Kac}
V. G. Kac,
\textit{Infinite-dimensional Lie Algebras}, 3rd Edition, 
Cambridge University Press, Cambridge, 1990.

\bibitem{kr14} 
S. Kanade and M. C. Russell,  \textit{\texttt{ IdentityFinder} and some new identities of Rogers--Ramanujan type}, 
Exp. Math. \textbf{24} (2015), 419--423.

\bibitem{kr18}
S. Kanade and M. C. Russell,
\textit{Staircases to analytic sum-sides for many new integer partition identities of Rogers--Ramanujan type},
Electron. J. Combin. \textbf{26} (2019), 1--6.

\bibitem{KRTW}
S. Kanade, M. C. Russell, S. Tsuchioka and S. O. Warnaar,
\textit{Remarks on the conjectures of Capparelli, Meurman, Primc and Primc},
Selecta Math. \textbf{32}
(2026), no.~5, Paper No.~100.

\bibitem{kir00}
A. N. Kirillov,
\textit{New combinatorial formula for modified Hall--Littlewood polynomials},
in \textit{$q$-Series from a Contemporary Perspective}, pp.~283--333,
Contemp. Math. 254, Amer. Math. Soc., Providence, RI, 2000.

\bibitem{kurcap} 
K. Kur\c{s}ung\"{o}z, 
\textit{Andrews--Gordon type series for Capparelli's and G\"ollnitz--Gordon identities}, 
Journal of Combinatorial Theory, Series A, \textbf{165} (2019), 117--138. 

\bibitem{kur19} 
K. Kur\c{s}ung\"{o}z, 
\textit{Andrews--Gordon type series for Kanade--Russell conjectures}, 
Annals of Combinatorics, \textbf{23} (2019), 835--888.

\bibitem{llt97}
A. Lascoux, B. Leclerc and J.-Y. Thibon, 
\textit{Ribbon tableaux, Hall--Littlewood functions, quantum affine algebras, and unipotent varieties},
J. Math. Phys. \textbf{38} (1997), 1041--1068.

\bibitem{LS78}
A. Lascoux and M. P. Sch\"utzenberger,
\textit{Sur une conjecture de H.~O.~Foulkes},
C. R. Acad. Sci. Paris S\'er. A-B \textbf{286} (1978), A323--A324.

\bibitem{len11}
C. Lenart, 
\textit{Hall--Littlewood polynomials, alcove walks, and fillings of Young diagrams},
Discrete Math. \textbf{311} (2011), 258--275.

\bibitem{lep82}
J. Lepowsky, 
\textit{Affine Lie algebras and combinatorial identities}
in \textit{Lie Algebras and Related Topics}, pp.~130--156,
Lecture Notes in Mathematics No.~933, Springer, Berlin--New York, 1982. 

\bibitem{LM78}
J. Lepowsky and S. Milne,
\textit{Lie algebraic approaches to classical partition identities},
Adv. in Math. \textbf{29} (1978), 15--59.

\bibitem{LW81} 
J. Lepowsky and R. L. Wilson,
\textit{The Rogers--Ramanujan identities: 
Lie theoretic interpretation and proof},
Proc. Nat. Acad. Sci. U.S.A. \textbf{78} (1981), 699--701. 

\bibitem{LW82} 
J. Lepowsky and R. L. Wilson, 
\textit{A Lie theoretic interpretation and proof of the Rogers--Ramanujan identities}, 
Advances in Math. \textbf{45} (1982), 21--72.

\bibitem{LW84}
J. Lepowsky and R. L. Wilson,
\textit{The structure of standard modules. I. 
Universal algebras and the Rogers--Ramanujan identities},
Invent. Math. \textbf{77} (1984), 199--290.

\bibitem{LW85}
J. Lepowsky and R. L. Wilson,
\textit{The structure of standard modules. II. 
The case $\mathrm{A}_1^{(1)}$, principal gradation},
Invent. Math. \textbf{79} (1985), 417--442.

\bibitem{macdonald}
I. G. Macdonald,
\textit{Symmetric Functions and Hall Polynomials},
2nd edition, Oxford Univ. Press, New York, 1995.

\bibitem{mac}
P. A. MacMahon,
\textit{Combinatory Analysis, Vol.~I \& II},
Dover Publications, Inc., Mineola, NY, 2004.

\bibitem{mclaugh}
J. McLaughlin,
\textit{Topics and Methods in $q$-Series},
Monogr. Number Theory, Vol.~8,
World Scientific Publishing Co. Pte. Ltd., Hackensack, NJ, 2018.

\bibitem{miz26}
Y. Mizuno,
\textit{The three Kanade--Russell identities modulo nine},
\href{https://arxiv.org/abs/2609.09653}{arXiv:2609.09653}.

\bibitem{moody67}
R. V. Moody,  
\textit{Lie algebras associated with generalized Cartan matrices},
Bull. Amer. Math. Soc. \textbf{73} (1967), 217--221.

\bibitem{moody68}
R. V. Moody,
\textit{A new class of Lie algebras},
J. Algebra \textbf{10} (1968), 211--230.

\bibitem{MP87}
A. Meurman and M. Primc,
\textit{Annihilating ideals of standard modules of 
$sl(2,\mathbb{C})^{\sim}$ and combinatorial identities},
Adv. in Math. \textbf{64} (1987), 177--240.

\bibitem{MP99}
A. Meurman and M. Primc,
\textit{Annihilating fields of standard modules of
$\mathfrak{sl}(2,\mathbb{C})^\sim$ and combinatorial identities},
Mem. Amer. Math. Soc. \textbf{137} (1999), no.~652, viii+89~pp.

\bibitem{NY97}
A. Nakayashiki and Y. Yamada, 
\textit{Kostka polynomials and energy functions in solvable lattice models}, Selecta Math. \textbf{3} (1997), 547--599.

\bibitem{nandiphd}
D. Nandi, 
\textit{Partition identities arising from the standard $\mathrm{A}_2^{(2)}$-modules of level $4$}, 
PhD Thesis, Rutgers University, 2014.

\bibitem{nim90}
J. J. C. Nimmo, 
\textit{Hall--Littlewood symmetric functions and the BKP equation},
J. Phys. A \textbf{23} (1990), 751--760.

\bibitem{primc24}
M. Primc,
\textit{New partition identities for odd $w$ odd},
Rad Hrvat. Akad. Znan. Umjet. Mat. Znan. \textbf{28} (2024), 49--56.

\bibitem{PS16}
M. Primc and T. \v{S}iki\'c,
\textit{Combinatorial bases of basic modules for affine Lie algebras $\mathrm{C}^{(1)}_n$},
J. Math. Phys. \textbf{57} (2016), 1--19.

\bibitem{pt24}
M. Primc and G. Trup\v{c}evi\'c,
\textit{Linear independence for $\mathrm{C}_{\ell}^{(1)}$ by using $\mathrm{C}_{2\ell}^{(1)}$},
J. Algebra \textbf{661} (2025), 341--356.

\bibitem{RW21}
E. M. Rains and S. O. Warnaar,
\textit{Bounded Littlewood identities},
Mem. Amer. Math. Soc. \textbf{270} (2021), no.~1317, vii+115~pp.

\bibitem{Rogers1894}
L. J. Rogers, 
\textit{Second memoir on the expansion of certain infinite products},
Proc. London Math. Soc. \textbf{25} (1894), 318--343.

\bibitem{Rogers1917}
L. J. Rogers, 
\textit{On two theorems of combinatory analysis and some allied identities},
Proc. London Math. Soc. (2) \textbf{16} (1917), 315--336.

\bibitem{RR1919}
L. J. Rogers and S. Ramanujan,
\textit{Proof of certain identities in combinatory analysis},
Proc. Cambridge Phil. Soc. \textbf{19} (1919), 211--216.

\bibitem{sch17}
I. J. Schur,
\textit{Ein Beitrag zur additiven Zahlentheorie und zur Theorie 
der Kettenbr\"uche}, 
S.-B. Preuss. Akad. Wiss. Phys.-Math. Kl. (1917), 302--321.

\bibitem{selberg1936}
A. Selberg,
\textit{\"Uber einige arithmetische Identit\"aten},
Avh. Norske Vidensk.-Akad. Oslo Mat.-Naturvidensk. Klasse: Avh. 
\textbf{8} (1936), 1--23.

\bibitem{sil02}
I. Siladi\'c, 
\textit{Twisted {$\mathfrak{sl}(3,\mathbb{C})^{\sim}$}-modules and combinatorial identities},
Glas. Mat. (1) \textbf{52} (2017), 53--77.

\bibitem{slater51}
L. J. Slater,
\textit{A new proof of Rogers's transformations of infinite series},
Proc. London Math. Soc. (2) \textbf{53} (1951), 460--475.

\bibitem{slater52}
L. J. Slater,
\textit{Further identities of the Rogers--Ramanujan type},
Proc. London Math. Soc. (2) \textbf{54} (1952), 147--167.

\bibitem{stanp2}
R. P. Stanley, 
\textit{Enumerative Combinatorics Vol. 2},
Cambridge Studies in Advanced Mathematics, Vol. 62, Cambridge University Press, Cambridge, 1999.

\bibitem{stem90}
J. R. Stembridge,
\textit{Hall--Littlewood functions, plane partitions, and the Rogers--Ramanujan identities},
Trans. Amer. Math. Soc. \textbf{319} (1990), 469--498.

\bibitem{SylvesterACT}
J. J. Sylvester and F. Franklin, 
\textit{A constructive theory of partitions, arranged in three acts, an interact and an exodion}, 
Amer. J. Math. \textbf{5} (1882), 251--330. 

\bibitem{taktsu} 
M. Takigiku and S. Tsuchioka,
\textit{A proof of conjectured partition identities of Nandi}, 
Amer. J. Math. \textbf{146} (2024), 405--433.

\bibitem{tamxie93}
M. Tamba and C. Xie, 
\textit{Level three standard modules for $\mathrm{A}_2^{(2)}$ and combinatorial identities}, 
J. Pure Appl. Algebra \textbf{105} (1995), 53--92.

\bibitem{VP23}
R. Van Peski, 
\textit{Hall--Littlewood polynomials, boundaries, and $p$-adic random matrices},
Int. Math. Res. Not. IMRN \textbf{2023} (2022), 11217--11275.

\bibitem{ole97}
S. O. Warnaar,
\textit{The Andrews--Gordon identities and $q$-multinomial coefficients},
Commun. Math. Phys. \textbf{184} (1997), 203--232.

\bibitem{50bail}
S. O. Warnaar,
\textit{50 Years of Bailey's lemma},
in \textit{Algebraic Combinatorics and Applications}, pp.~333--347, 
A. Betten et al.\ eds., Springer, Berlin, 2001.

\bibitem{ole06}
S. O. Warnaar, 
\textit{Hall--Littlewood functions and the $A_2$ Rogers--Ramanujan identities}, 
Adv. Math. \textbf{200} (2006), 403--434.

\bibitem{oleA2}
S. O. Warnaar,
\textit{The $A_2$ Andrews--Gordon identities and cylindric partitions},
Trans. Amer. Math. Soc., Ser. B \textbf{10} (2023), 715--765.

\bibitem{ole25}
S. O. Warnaar,
\textit{Affine Jacobi--Trudi formulas and $q,t$-Rogers--Ramanujan identities},
SIGMA Symmetry Integrability Geom. Methods Appl. \textbf{22} (2026), Paper No.~062,~50~pp.

\bibitem{WZ12}
S. O. Warnaar and W. Zudilin,
\textit{Dedekind's eta-function and Rogers--Ramanujan identities},
Bull. London Math. Soc. \textbf{44} (2012), 1--11.

\bibitem{wz16}
M. Wheeler and P. Zinn-Justin,
\textit{Refined Cauchy/Littlewood identities and six-vertex model partition functions: III. Deformed bosons},
Adv. Math. \textbf{299} (2016), 543--600.

\bibitem{wat29}
G. N. Watson, 
\textit{A new proof of the Rogers--Ramanujan identities},
J. London Math. Soc. \textbf{4} (1929), 4--9.

\bibitem{xia26}
E. Xia,
\textit{The modulo 9 Kanade--Russell identities and their Nahm-sum duals},
\href{https://arxiv.org/abs/2609.08816}{arXiv:2609.08816}.

\bibitem{yao26}
O. X. M. Yao,
\textit{Proofs of eight conjectures of CMPP and KRTW on coloured partitions},
\href{https://arxiv.org/abs/2612.01028}{arXiv:2612.01028}.

\end{thebibliography}
